\documentclass[reqno,12pt]{amsart}
\usepackage[margin=1.1in, footskip=1cm]{geometry}
\usepackage{amsmath, amsthm, amssymb, booktabs}
\usepackage{mathrsfs}
\usepackage{url}
\usepackage[usenames,dvipsnames]{color}
\pdfpagewidth=\paperwidth
\pdfpageheight=\paperheight

\newtheorem{theorem}{Theorem}[section]
\newtheorem{lemma}[theorem]{Lemma}
\newtheorem{corollary}[theorem]{Corollary}

\theoremstyle{definition}

\newtheorem{example}[theorem]{Example}

\theoremstyle{remark}
\newtheorem{remark}[theorem]{Remark}

\numberwithin{equation}{section}

\theoremstyle{plain}
\newtheorem{proposition}[theorem]{Proposition}

\begin{document}
\relpenalty=10000
\binoppenalty=10000
\title[Systems of cubic forms]{Systems of cubic forms: semistability, minimal models and local solubility}
\author[R. Dietmann]{Rainer Dietmann}
\address{Department of Computing, Security and Mathematics, Royal Holloway, University of London, Egham TW20 0EX, United Kingdom}
\author[T. D. Wooley]{Trevor D. Wooley}
\address{Dept.~of Mathematics, Purdue University, 150 N. University Street, West
Lafayette, IN 47907-2067, USA}
\email{twooley@purdue.edu}
\date{}
\dedicatory{In memoriam Wolfgang M.~Schmidt, a gentle giant of number theory}

\begin{abstract}
We show that every system of $r$ cubic forms with rational coefficients in more than $30r^2$ variables has a non-trivial rational zero, so that $121$ variables suffice for pairs of cubic forms. The best previous explicit bounds were of order $r^4$ in general, and $627$ for pairs. We also show that, for every prime $p$, every system of $r$ cubic forms over $\mathbb{Q}_p$ in more than $30r^2$ variables has a non-trivial zero over $\mathbb{Q}_p$, and that more than $26r^2$ variables suffice when $p$ is odd. The arguments rest on semistability in the sense of geometric invariant theory. A theorem of Kempf reduces the problem to semistable systems, which have minimal models at every prime and whose real linear combinations degenerate only on subspaces of large codimension. Locally, we count zeros modulo $p$ by means of the analytic rank when $p$ is odd, and zeros modulo $4$ together with a weighted count of singular points when $p=2$. Globally, we apply the repulsion principle of Rydin Myerson with two exponents.
\end{abstract}

\maketitle

\section{Introduction}

Let $F_1,\dots,F_r\in \mathbb{Q}[x_1,\dots,x_n]$ be cubic forms. Schmidt \cite{Sch1982b} showed that these forms have a common non-trivial rational zero whenever $n\geqslant (10r)^5$, and the first author \cite{Die2017} reduced this condition to $n>400000r^4$. Lampert, Snowden and Ziegler \cite{LSZ2025} have recently shown that, for systems of forms of fixed odd degree over a number field, a number of variables bounded by a polynomial in the number of forms suffices, although their bounds are not explicit. When the forms define a smooth complete intersection, Rydin Myerson \cite{RM2019} has established the Hasse principle whenever $n\geqslant 25r$. For a single form, Heath-Brown \cite{HB2007} showed that $14$ variables suffice, and Bonolis, Browning, Glas and Wang \cite{BBGW2026} have recently shown that $10$ variables suffice, which is best possible. For pairs of forms, the bound $5140$ of Schmidt \cite{Sch1982b} was reduced by the second author \cite{Woo1997}, by the present authors \cite{DW2003}, and by Bernert and Hochfilzer \cite{BH2025}, who showed that $627$ variables suffice. Their method would give $349$ variables if the theorem of Bonolis, Browning, Glas and Wang were used in place of that of Heath-Brown, since by \cite[Theorem~1.3]{BH2025} one form of the pair vanishes on a rational linear space of projective dimension $9$ when $n>348$. Our main result is as follows.

\begin{theorem}\label{thm:cubicR3}
Let $r\geqslant 1$. Every system of $r$ cubic forms in $n$ variables with rational coefficients has a non-trivial rational zero provided that
\[
n>30r^2.
\]
\end{theorem}

In particular, every pair of cubic forms with rational coefficients in at least $121$ variables has a non-trivial rational zero.

For each prime $p$ and each natural number $r$ we write $V_p(r)$ for the least integer $V$ with the property that every system of $r$ cubic forms with coefficients in $\mathbb{Q}_p$ in more than $V$ variables has a non-trivial common zero over $\mathbb{Q}_p$, and we put $V(r)=\sup_pV_p(r)$. The work of Lewis \cite{Lew1952} and Dem'yanov \cite{Dem1950}, together with examples going back to Mordell \cite{Mor1937}, shows that $V(1)=9$. A conjecture attributed to Artin would imply that $V_p(r)\leqslant 9r$ for every prime $p$, and Ax and Kochen \cite{AK1965} showed that this inequality holds for all primes $p$ exceeding a bound depending on $r$. It fails at the prime $2$, however, since Li \cite{Li2026} has found three cubic forms over $\mathbb{Q}_2$ in $28$ variables with no non-trivial common zero, whence $V_2(r)\geqslant 9r+\lfloor r/3\rfloor$ for every $r\geqslant 3$ (see \S\ref{sec:Li}). In the opposite direction, Schmidt \cite{Sch1982a} showed that $V_p(r)\leqslant 5300r(3r+1)^2$, and bounds of order $r^4$ that are sharper for small $r$ were obtained by Leep and Schmidt \cite{LS1983} and by the second author \cite{Woo1998}. For pairs, Dumke \cite{Dum2014} has shown that $V(2)\leqslant 131$. For odd primes $p$ the first author \cite{Die2008} obtained a bound for $V_p(r)$ of order $r^3$, and he has recently shown \cite{Die2026} that $V_p(r)<127r^2$ when $p\geqslant 5$. At the primes $2$ and $3$ the best previous bounds for large $r$ were cubic in $r$.

Our results, both local and global, are best stated in terms of semistability in the sense of geometric invariant theory. The group $\mathrm{SL}_r\times\mathrm{SL}_N$ acts on the systems of $r$ cubic forms in $N$ variables, the first factor by linear combinations of the forms and the second by linear substitutions of the variables. A system over a field of characteristic zero is \emph{semistable} if some invariant of this action with integer coefficients does not vanish at it, and \emph{unstable} otherwise (see \S\ref{sec:ss}). For example, when $N>r$ every system defining a smooth complete intersection is semistable.

\begin{theorem}\label{thm:local}
Let $p$ be a prime, and let $\mathbf{G}$ be a semistable system of $r$ cubic forms in $N$ variables with coefficients in $\mathbb{Q}_p$. Suppose that $N>30r^2$ when $p=2$, and that $N>26r^2$ when $p$ is odd. Then $\mathbf{G}$ has a non-singular zero over $\mathbb{Q}_p$, that is, a non-trivial zero at which the Jacobian matrix of $\mathbf{G}$ has rank $r$. Consequently, for every $r\geqslant 1$ one has
\[
V_2(r)\leqslant 30r^2,
\]
while $V_p(r)\leqslant 26r^2$ for every odd prime $p$. In particular, one has $V(r)\leqslant 30r^2$ for every $r\geqslant 1$.
\end{theorem}

\begin{theorem}\label{thm:main}
Let $\mathbf{G}$ be a semistable system of $r$ cubic forms in $N$ variables with rational coefficients, where $N>24r^2+12r$. Suppose that $\mathbf{G}$ has a non-singular zero over $\mathbb{Q}_p$ for every prime $p$. Then $\mathbf{G}$ has a non-trivial rational zero.
\end{theorem}

No condition at the real place is needed in Theorem~\ref{thm:main}, since the hypothesis on $N$ ensures that $\mathbf{G}$ has a non-singular real zero (see \S\ref{sec:global}).

When $r\geqslant 2$, Theorem~\ref{thm:cubicR3} follows from Theorems~\ref{thm:local} and \ref{thm:main} by a regularisation argument, and when $r=1$ it is contained in the theorem of Heath-Brown \cite{HB2007}. If a system with rational coefficients is unstable, then a theorem of Kempf \cite{Kem1978} provides a destabilising one-parameter subgroup defined over $\mathbb{Q}$, and hence a rational subspace on which so many combinations of the forms vanish identically that the ratio of the number of variables to the number of forms does not decrease (Proposition~\ref{prop:regularise}). When $r=1$ this reduces to the observation that a cubic form without a non-trivial rational zero is semistable, which plays a role in the work of Bonolis, Browning, Glas and Wang \cite[Lemma~3.6]{BBGW2026}.

Comparing our new line of attack to previous approaches, we observe that
for the local problem at a fixed prime $p$ one may follow
Schmidt \cite{Sch1982a} and first treat systems admitting a reduced model, passing
to arbitrary systems by approximation. Normalising the zeros and passing to a convergent
subsequence preserves non-triviality, but a non-singular zero may
become singular in the limit. To establish
the positivity of the singular series in the proof of Theorem~\ref{thm:main} we use
non-singular $p$-adic zeros at every prime for one and the same
rational system. We therefore carry out the regularisation over
$\mathbb{Q}$ before passing to the completions.
In particular, we do not lose a factor $r^2$ as Schmidt
\cite{Sch1982b} does, or a factor $r$ as the first author \cite{Die2017}
does, in passing from the local to the global problem. As a result, we gain
one factor $r$ from the improved local treatment and another factor $r$
from the improved global treatment using local information at virtually
no cost, which leads to a saving of two powers of $r$ compared to
\cite{Die2017}.

Semistability enters the proofs of Theorems~\ref{thm:local} and \ref{thm:main} through the Hilbert--Mumford criterion. A semistable system over $\mathbb{Q}_p$ has a minimal model whose reduction modulo $p$ has the property that every non-zero form in its pencil, the linear span of its forms, has $h$-invariant at least $N/(3r)$ over $\mathbb{F}_p$ (Lemma~\ref{lem:reduction}). When $p$ is odd we bound the $h$-invariant of a cubic form over $\mathbb{F}_p$ by $2+1/(p-1)$ times the analytic rank of its trilinear form, with an additional $1$ when $p=3$ (Lemma~\ref{lem:hark}), adapting an argument of Moshkovitz and Zhu \cite{MZ2026}, and we count the zeros of affine perturbations of its gradient (Lemma~\ref{lem:gradcount}). When $p=2$ a form with large $h$-invariant may have more singular zeros modulo $2$ than Warning's theorem guarantees zeros (Example~\ref{ex:p2}). Instead we count zeros modulo $4$, retaining the rank of the Jacobian matrix modulo $2$ (Lemma~\ref{lem:mod4}), we lift them by a form of Hensel's lemma that requires the Hessian matrices of the singular combinations of the forms to have large rank (Lemma~\ref{lem:hensel}), and we bound the number of exceptional points by a weighted count of singular points over $\mathbb{F}_2$ (Lemma~\ref{lem:wcount}).

For the circle method we use the repulsion principle of Rydin Myerson \cite{RM2018,RM2019}. The exponential sums at two distinct points that are close, but not too close, cannot both be large unless the trilinear form associated with the member of the real pencil in the direction joining the two points vanishes on $X\times Y\times Y$ for linear subspaces $X$ and $Y$ of small codimension (Lemma~\ref{lem:repulse}). For a semistable system we show that $\mathrm{codim}\,X+\mathrm{codim}\,Y\geqslant 2N/(3r)$ for all such subspaces, and that $2\,\mathrm{codim}\,X+\mathrm{codim}\,Y\geqslant N/r$ for all but finitely many directions in the pencil (Lemma~\ref{lem:except}). We exploit this by applying the repulsion principle with two different exponents (Lemma~\ref{lem:levels}).

An additional feature of our approach is that we avoid the need to compare $h$-invariants over different fields. In contrast to the argument of the first author \cite{Die2026}, our estimates for the number of singular zeros are obtained directly over $\mathbb{F}_p$ (Lemmas~\ref{lem:gradcount} and \ref{lem:wcount}), dispensing both with a descent theorem of Kazhdan and Polishchuk \cite[Theorem~A]{KP2023} and with B\'ezout's theorem. In the global argument, semistability is preserved under extension of the ground field, so that the required lower bounds for the $h$-invariants of the non-zero members of the complex pencil are obtained directly (Lemma~\ref{lem:ss}(iii)). Some open problems are discussed in \S\ref{sec:remarks}.

Work on this paper was conducted while the second author was supported by NSF grant \mbox{DMS-2502625}.

\section{Notation and single forms}

Throughout this paper the letter $K$ denotes a field and $\mathbf{G}=(G_1,\dots,G_r)$ denotes a system of cubic forms in $N$ variables with coefficients in $K$. We refer to the linear span of $G_1,\dots,G_r$, over whichever field is under consideration, as the pencil of $\mathbf{G}$, although classically this term is reserved for the case $r=2$. When $\mathbf{G}$ has real coefficients its real pencil consists of the forms $\boldsymbol{\omega}\cdot\mathbf{G}$ with $\boldsymbol{\omega}\in\mathbb{R}^r$. For a cubic form $G$ we write $\mathrm{Sing}(G)$ for the affine variety in $\overline{K}^N$ on which the gradient of $G$ vanishes, and we put
\[
\mathrm{cod}(G)=N-\dim \mathrm{Sing}(G).
\]
We write $\Sigma(\mathbf{G})$ for the affine variety in $\overline{K}^N$ on which the Jacobian matrix of $\mathbf{G}$ has rank smaller than $r$. We adopt the convention that the empty set has dimension $-1$.

When $\mathcal{X}$ is a finite non-empty set and $f$ is a real-valued function on $\mathcal{X}$, we write
\[
\mathbb{E}_{\mathbf{x}\in\mathcal{X}}f(\mathbf{x})=\frac{1}{\#\mathcal{X}}\sum_{\mathbf{x}\in\mathcal{X}}f(\mathbf{x})
\]
for the average of $f$ over $\mathcal{X}$. This is the expected value of $f(\mathbf{x})$ when $\mathbf{x}$ is chosen uniformly at random from $\mathcal{X}$, and when the set $\mathcal{X}$ is clear from the context we write simply $\mathbb{E}_{\mathbf{x}}f(\mathbf{x})$. Similarly, for a subset $\mathcal{T}$ of $\mathcal{X}$ we write $\Pr_{\mathbf{x}\in\mathcal{X}}(\mathbf{x}\in\mathcal{T})$ for the proportion $\#\mathcal{T}/\#\mathcal{X}$ of elements of $\mathcal{X}$ lying in $\mathcal{T}$, which is the probability that an element of $\mathcal{X}$ chosen uniformly at random lies in $\mathcal{T}$. Thus, when $\mathcal{T}$ is non-empty, one has
\[
\frac{1}{\#\mathcal{X}}\sum_{\mathbf{x}\in\mathcal{T}}f(\mathbf{x})=\Pr_{\mathbf{x}\in\mathcal{X}}(\mathbf{x}\in\mathcal{T})\,\mathbb{E}_{\mathbf{x}\in\mathcal{T}}f(\mathbf{x}).
\]
We use the language of probability only in this sense, as a convenient way of describing averages over finite sets.

For a cubic form $G$ over $K$ and an extension field $E$ of $K$ we write $h_E(G)$ for the least codimension of a linear subspace of $E^N$, defined over $E$, on which $G$ vanishes identically. Here, and throughout, a form vanishes identically on a linear subspace when its restriction to that subspace is the zero polynomial. Over a finite field this is stronger than vanishing at every point of the subspace. Since a form vanishes on a linear subspace precisely when it lies in the ideal generated by the linear forms defining that subspace, the integer $h_E(G)$ is the least $h$ for which there are linear forms $L_1,\dots,L_h$ and quadratic forms $Q_1,\dots,Q_h$ over $E$ with $G=L_1Q_1+\dots+L_hQ_h$. In other words, it is the $h$-invariant of $G$ over $E$. More generally, when $\mathbf{G}$ is a system of $r$ cubic forms over $K$ and $\mathcal{U}$ is a linear subspace of $E^r$, we write $h_E(\mathcal{U})$ for the least codimension of a linear subspace of $E^N$, defined over $E$, on which the form $\mathbf{a}\cdot\mathbf{G}$ vanishes identically for every $\mathbf{a}\in\mathcal{U}$. Thus, for a non-zero vector $\mathbf{a}\in E^r$, the number $h_E(\mathbf{a}\cdot\mathbf{G})$ is the value of $h_E$ at the line spanned by $\mathbf{a}$.

For a cubic form $G$ with coefficients in a commutative ring we write $H_G(\mathbf{x})$ for its Hessian matrix, the entries of which are linear forms in $\mathbf{x}$. The trilinear form $\mathbf{u}^TH_G(\mathbf{w})\mathbf{v}$ is symmetric, since it is the coefficient of $t_1t_2t_3$ in $G(t_1\mathbf{u}+t_2\mathbf{v}+t_3\mathbf{w})$. We call it the trilinear form associated with $G$, and we denote it by $T_G(\mathbf{u},\mathbf{v},\mathbf{w})$. On expanding $G(\mathbf{x}+\mathbf{h})$ and its gradient, one obtains the identities
\begin{equation}\label{eq:taylor}
G(\mathbf{x}+\mathbf{h})=G(\mathbf{x})+\nabla G(\mathbf{x})\cdot\mathbf{h}+\nabla G(\mathbf{h})\cdot\mathbf{x}+G(\mathbf{h})
\end{equation}
and
\begin{equation}\label{eq:taylorgrad}
\nabla G(\mathbf{x}+\mathbf{h})=\nabla G(\mathbf{x})+H_G(\mathbf{x})\mathbf{h}+\nabla G(\mathbf{h}).
\end{equation}

\begin{lemma}\label{lem:incidence}
Let $T$ be a real number such that $\mathrm{cod}(\boldsymbol{\lambda}\cdot\mathbf{G})\geqslant T$ for every non-zero vector $\boldsymbol{\lambda}\in\overline{K}^r$. Then $\dim\Sigma(\mathbf{G})\leqslant N+r-1-T$.
\end{lemma}

\begin{proof}
Write $\Sigma=\Sigma(\mathbf{G})$, and consider the incidence variety
\[
\mathcal{J}=\{(\mathbf{x},[\boldsymbol{\lambda}])\in\overline{K}^N\times\mathbb{P}^{r-1}:\boldsymbol{\lambda}\cdot\nabla\mathbf{G}(\mathbf{x})=\mathbf{0}\} .
\]
A point $\mathbf{x}$ lies in $\Sigma$ precisely when $\boldsymbol{\lambda}\cdot\nabla\mathbf{G}(\mathbf{x})=\mathbf{0}$ for some non-zero vector $\boldsymbol{\lambda}$, and so $\Sigma$ is the image of $\mathcal{J}$ under the first projection. The fibre of $\mathcal{J}$ over a point $[\boldsymbol{\lambda}]$ of $\mathbb{P}^{r-1}$ is $\mathrm{Sing}(\boldsymbol{\lambda}\cdot\mathbf{G})$, whose dimension is at most $N-T$. By the theorem on the dimension of fibres, we conclude that
\[
\dim\Sigma\leqslant\dim\mathcal{J}\leqslant r-1+N-T .
\]
\end{proof}

\begin{lemma}\label{lem:single}
Let $G$ be a cubic form in $N$ variables over a field $K$. Then one has $h_{\overline{K}}(G)\geqslant\tfrac12\,\mathrm{cod}(G)$. If the characteristic of $K$ is not $3$, then moreover $h_{\overline{K}}(G)\leqslant\mathrm{cod}(G)$.
\end{lemma}

\begin{proof}
If $G=L_1Q_1+\dots+L_hQ_h$ over $\overline{K}$ then $\mathrm{Sing}(G)$ contains the variety on which all of the forms $L_i$ and $Q_i$ vanish, and this variety has codimension at most $2h$. This proves the first inequality.

For the second inequality, suppose that the characteristic of $K$ is not $3$, and put $S=\mathrm{Sing}(G)$, so that $\dim S=N-\mathrm{cod}(G)$. Euler's identity $\mathbf{x}\cdot\nabla G(\mathbf{x})=3G(\mathbf{x})$ shows that $G$ vanishes at every point of $S$.

We show first that
\begin{equation}\label{eq:secant}
G(\mathbf{x}'-\mathbf{x})=0
\end{equation}
whenever $\mathbf{x}$ and $\mathbf{x}'$ are points of $S$ with coordinates in an extension field of $\overline{K}$. Put $\mathbf{v}=\mathbf{x}'-\mathbf{x}$, and let $u$ be an indeterminate. Since $G$ and its gradient vanish at $\mathbf{x}$, the identity \eqref{eq:taylor} with $\mathbf{h}=u\mathbf{v}$ gives
\[
G(\mathbf{x}+u\mathbf{v})=u^2\,\nabla G(\mathbf{v})\cdot\mathbf{x}+u^3G(\mathbf{v}).
\]
Since $\mathbf{x}+u\mathbf{v}=\mathbf{x}'+(u-1)\mathbf{v}$, the same argument at the point $\mathbf{x}'$ gives
\[
G(\mathbf{x}+u\mathbf{v})=(u-1)^2\,\nabla G(\mathbf{v})\cdot\mathbf{x}'+(u-1)^3G(\mathbf{v}).
\]
Thus the polynomial $G(\mathbf{x}+u\mathbf{v})$, which has degree at most $3$ in $u$, is divisible by $u^2(u-1)^2$. It therefore vanishes identically, and in particular its leading coefficient $G(\mathbf{v})$ is zero.

Now let $S_0$ be an irreducible component of $S$ of dimension $\dim S$, equipped with its reduced structure, and let $\mathbf{x}$ be a non-singular point of $S_0$. Let $X$ be the Zariski tangent space to $S_0$ at $\mathbf{x}$, which is a linear subspace of $\overline{K}^N$ of dimension $\dim S$ since $\mathbf{x}$ is a non-singular point, and let $\mathbf{y}\in X$. The completed local ring of $S_0$ at $\mathbf{x}$ is a ring of formal power series over $\overline{K}$ in $\dim S$ variables \cite[Theorem~I.5.5A]{Har1977}, and so there is a point $\mathbf{x}(t)$ of $S_0$ with coordinates in $\overline{K}[[t]]$ satisfying $\mathbf{x}(t)\equiv \mathbf{x}+t\mathbf{y}\pmod{t^2}$. Write $\mathbf{x}(t)=\mathbf{x}+t\mathbf{y}(t)$, so that $\mathbf{y}(0)=\mathbf{y}$. On applying \eqref{eq:secant} over the field $\overline{K}((t))$ we obtain $t^3G(\mathbf{y}(t))=0$, and on putting $t=0$ we conclude that $G(\mathbf{y})=0$. Thus $G$ vanishes at every point of $X$, and hence vanishes identically on $X$, since $\overline{K}$ is infinite. Consequently, we have
\[
h_{\overline{K}}(G)\leqslant N-\dim S=\mathrm{cod}(G).
\]
This completes the proof of the lemma.
\end{proof}

The vanishing of a cubic form on the lines joining two singular points of the hypersurface that it defines is classical (see, for example, \cite[Lemma~5.2]{FGOV2025}), and tangent spaces to the singular locus are used in a related way in the proof of \cite[Lemma~3.9]{BBGW2026}. For cubic forms, the inequality $h_{\overline{K}}(G)\leqslant \mathrm{cod}(G)$ sharpens the bound $h_{\overline{K}}(G)\leqslant 2\,\mathrm{cod}(G)$ that follows, when the characteristic is not $3$, from a theorem of Kazhdan, Lampert and Polishchuk \cite[Theorem~1.4(i)]{KLP2024} for forms of arbitrary degree. In characteristic $3$ the second inequality of Lemma~\ref{lem:single} fails, as the cube of a non-zero linear form shows.

\section{Semistability}\label{sec:ss}

Let $r$ and $N$ be natural numbers. The group $\mathrm{GL}_r\times\mathrm{GL}_N$ acts on the systems $\mathbf{G}$ of $r$ cubic forms in $N$ variables by means of the rule
\[
(A,M)\cdot\mathbf{G}=A\cdot(\mathbf{G}\circ M).
\]
Thus the forms of the system $(A,M)\cdot\mathbf{G}$ are the linear combinations of the forms $G_j(M\mathbf{x})$ with coefficients given by the rows of $A$. The matrix $M$ acts here on the right, and one obtains a left action of the group on replacing $M$ by its transpose. Since transposition preserves determinants, diagonal matrices and fields of definition, this distinction plays no role in what follows. We say that two systems with coefficients in a field $K$ are equivalent over $K$ if they lie in the same orbit of $\mathrm{GL}_r(K)\times\mathrm{GL}_N(K)$. As in the introduction, an invariant is a homogeneous polynomial $I$ of positive degree with integer coefficients, in the coefficients of systems of $r$ cubic forms in $N$ variables, with the property that $I((A,M)\cdot\mathbf{G})=I(\mathbf{G})$ whenever $\det A=\det M=1$. A system over a field of characteristic zero is semistable if some invariant does not vanish at it, and unstable otherwise.

When $N>r$ the systems over $\overline{\mathbb{Q}}$ that fail to define a smooth complete intersection of codimension $r$ in $\mathbb{P}^{N-1}$ form an irreducible hypersurface defined over $\mathbb{Q}$, by work of Benoist \cite[Remark~1.1 and Lemma~3.2]{Ben2012}. This hypersurface is stable under $\mathrm{GL}_r\times\mathrm{GL}_N$, so that its equation with integer coefficients, the discriminant, is multiplied by a character under this group, and it is therefore an invariant. Thus every system defining a smooth complete intersection is semistable, a fact that we do not use.

\begin{lemma}\label{lem:ss}
Let $K$ be a field of characteristic zero.
\begin{enumerate}
\item[(i)] For every non-zero invariant $I$ there is a natural number $e$, with $3re/N$ an integer, such that
\[
I\bigl( A\cdot(\mathbf{G}\circ M)\bigr) =(\det A)^e(\det M)^{3re/N}I(\mathbf{G})
\]
for all matrices $A\in\mathrm{GL}_r(K)$ and $M\in\mathrm{GL}_N(K)$ and all systems $\mathbf{G}$ over $K$. In particular, a system that is equivalent over $K$ to a semistable system is semistable.
\item[(ii)] Let $\mathbf{G}$ be a semistable system of $r$ cubic forms in $N$ variables over $K$, and let $a_1,\dots,a_r$ and $b_1,\dots,b_N$ be integers. Suppose that $a_j+b_i+b_k+b_l\geqslant 0$ whenever the monomial $x_ix_kx_l$ occurs in $G_j$ with a non-zero coefficient. Then one has
\[
\frac1r\sum_{j=1}^ra_j+\frac3N\sum_{i=1}^Nb_i\geqslant 0.
\]
\item[(iii)] Let $\mathbf{G}$ be a semistable system of $r$ cubic forms in $N$ variables over $K$. Then the forms of $\mathbf{G}$ are linearly independent, and for every non-zero vector $\boldsymbol{\lambda}\in\overline{K}^r$ one has
\[
\mathrm{cod}(\boldsymbol{\lambda}\cdot\mathbf{G})\geqslant h_{\overline{K}}(\boldsymbol{\lambda}\cdot\mathbf{G})\geqslant \frac{N}{3r}.
\]
\end{enumerate}
\end{lemma}

\begin{proof}
Let $I$ be a non-zero invariant, of degree $D$, say. It suffices to prove (i) when $K$ is algebraically closed. Given matrices $A\in\mathrm{GL}_r(K)$ and $M\in\mathrm{GL}_N(K)$, write $A=aA_1$ and $M=bM_1$ with scalars $a$ and $b$ and with $\det A_1=\det M_1=1$. Then $A\cdot(\mathbf{G}\circ M)=ab^3A_1\cdot(\mathbf{G}\circ M_1)$, and so
\[
I\bigl( A\cdot(\mathbf{G}\circ M)\bigr) =(ab^3)^DI(\mathbf{G}).
\]
Since $I$ does not vanish identically, the factor $(ab^3)^D$ depends only on the pair $(A,M)$. It is a regular function of this pair, and it is multiplicative, since
\[
(A,M)\cdot\bigl((A',M')\cdot\mathbf{G}\bigr)=(AA',M'M)\cdot\mathbf{G}.
\]
It therefore defines a character of the algebraic group $\mathrm{GL}_r\times\mathrm{GL}_N$. The characters of this group are the maps $(A,M)\mapsto (\det A)^e(\det M)^f$ with integers $e$ and $f$. On taking $A$ and $M$ to be scalar matrices we find that $D=re$ and $3D=Nf$, and (i) follows.

For (ii), let $I$ be an invariant with $I(\mathbf{G})\ne 0$, and let $e$ be as in (i). Let $t$ be an indeterminate, and let $A_t$ and $M_t$ be the diagonal matrices with diagonal entries $t^{a_1},\dots,t^{a_r}$ and $t^{b_1},\dots,t^{b_N}$, respectively. The coefficient of $x_ix_kx_l$ in the $j$-th form of the system $A_t\cdot(\mathbf{G}\circ M_t)$ is the corresponding coefficient of $G_j$ multiplied by $t^{a_j+b_i+b_k+b_l}$. By hypothesis, this system therefore has coefficients in $K[t]$, and so $I(A_t\cdot(\mathbf{G}\circ M_t))$ is a polynomial in $t$. On the other hand, by (i) applied over the field $K(t)$, this polynomial is equal to
\[
t^{e(a_1+\dots+a_r)+(3re/N)(b_1+\dots+b_N)}I(\mathbf{G}).
\]
Since $I(\mathbf{G})\ne 0$, the exponent of $t$ here is non-negative, and this is the assertion of (ii).

We turn to (iii). By (i), every system that is equivalent to $\mathbf{G}$ over $\overline{K}$ is semistable. If the forms of $\mathbf{G}$ were linearly dependent, then $\mathbf{G}$ would be equivalent over $\overline{K}$ to a system whose last form is zero. Such a system satisfies the hypothesis of (ii) with $a_r=-1$ and with all other integers $a_j$ and $b_i$ equal to zero, and this contradicts the conclusion of (ii). Next, let $\boldsymbol{\lambda}\in\overline{K}^r$ be non-zero, and put $h=h_{\overline{K}}(\boldsymbol{\lambda}\cdot\mathbf{G})$. Then $\mathbf{G}$ is equivalent over $\overline{K}$ to a system $\mathbf{G}'$ whose first form has the shape $x_1Q_1+\dots+x_hQ_h$ with quadratic forms $Q_1,\dots,Q_h$. The system $\mathbf{G}'$ satisfies the hypothesis of (ii) with $a_1=-1$ and $b_1=\dots=b_h=1$, and with all other integers $a_j$ and $b_i$ equal to zero. Hence $-1/r+3h/N\geqslant 0$, which is the second inequality in (iii). The first is contained in Lemma~\ref{lem:single}.
\end{proof}

The next lemma is the rational form of the Hilbert--Mumford criterion, due to Kempf, specialised to our situation.

\begin{lemma}\label{lem:unstable}
Let $K$ be a field of characteristic zero, and let $\mathbf{G}$ be an unstable system of $r$ linearly independent cubic forms in $N$ variables with coefficients in $K$. Then there are integers $m\geqslant 1$ and $h\geqslant 0$ with
\[
\frac hN<\frac mr,
\]
and a linear subspace $X$ of $K^N$ of codimension $h$, defined over $K$, such that the forms in the $K$-linear span of $G_1,\dots,G_r$ that vanish identically on $X$ constitute a space of dimension at least $m$.
\end{lemma}

\begin{proof}
We write $\Gamma$ for the group $\mathrm{SL}_r\times\mathrm{SL}_N$. We claim first that the zero system lies in the Zariski closure of the orbit of $\mathbf{G}$ under $\Gamma(\overline{K})$. If not, then this closure and the origin are disjoint closed sets, each stable under $\Gamma(\overline{K})$. Since $\Gamma$ is reductive, there is then a polynomial $J$ over $\overline{K}$ in the coefficients of systems, invariant under $\Gamma(\overline{K})$, with $J(\mathbf{0})=0$ and $J(\mathbf{G})=1$ (see \cite[Corollary~1.2]{MFK1994}). The homogeneous components of $J$ are again invariant under $\Gamma(\overline{K})$, and one of them, of positive degree, does not vanish at $\mathbf{G}$. The group $\Gamma(\overline{K})$ is generated by elementary matrices, and so the condition that a homogeneous polynomial of given degree be invariant under it amounts to a system of linear equations with rational coefficients for the coefficients of that polynomial. Hence every such polynomial is a linear combination, with coefficients in $\overline{K}$, of invariants in the sense defined above, and some invariant does not vanish at $\mathbf{G}$. This contradicts our hypothesis that $\mathbf{G}$ is unstable.

By a theorem of Kempf \cite[Corollary~4.3]{Kem1978}, which applies because $K$ is perfect and $\mathbf{G}$ has coefficients in $K$, there is consequently a one-parameter subgroup $\lambda\colon\mathbb{G}_m\to\Gamma$, defined over $K$, such that $\lambda(t)\cdot\mathbf{G}$ tends to the zero system as $t\to 0$. The components of $\lambda$ in $\mathrm{SL}_r$ and $\mathrm{SL}_N$ are diagonalisable over $K$, since a homomorphism from $\mathbb{G}_m$ to $\mathrm{GL}_n$ defined over $K$ decomposes $K^n$ into weight spaces defined over $K$. On replacing $\mathbf{G}$ by a system equivalent to it over $K$, which affects neither the hypotheses nor the conclusion of the lemma, we may therefore suppose that $\lambda(t)$ is the pair of diagonal matrices with diagonal entries $t^{a_1},\dots,t^{a_r}$ and $t^{b_1},\dots,t^{b_N}$, where the integers $a_j$ and $b_i$ satisfy
\[
a_1+\dots+a_r=0\quad\text{and}\quad b_1+\dots+b_N=0.
\]
As in the proof of Lemma~\ref{lem:ss}, the coefficient of $x_ix_kx_l$ in the $j$-th form of $\lambda(t)\cdot\mathbf{G}$ is the corresponding coefficient of $G_j$ multiplied by $t^{a_j+b_i+b_k+b_l}$. Hence $a_j+b_i+b_k+b_l>0$ whenever the monomial $x_ix_kx_l$ occurs in $G_j$.

Let $\beta$ be the least of the integers $b_i$, and put $w_i=b_i-\beta$, so that $w_i\geqslant 0$. For $1\leqslant j\leqslant r$ let $c_j$ be the least value of $w_i+w_k+w_l$ over the monomials $x_ix_kx_l$ occurring in $G_j$. Then $c_j\geqslant 0$ and $c_j>-a_j-3\beta$, and on summing over $j$ we find that
\[
\sum_{j=1}^rc_j>-3r\beta=\frac{3r}N\sum_{i=1}^Nw_i.
\]
For a real number $\tau\geqslant 0$ let $m(\tau)$ be the number of indices $j$ with $c_j>3\tau$, and let $h(\tau)$ be the number of indices $i$ with $w_i>\tau$. Then
\[
\int_0^\infty m(\tau)\,\mathrm{d}\tau=\frac13\sum_{j=1}^rc_j
\]
and
\[
\int_0^\infty h(\tau)\,\mathrm{d}\tau=\sum_{i=1}^Nw_i,
\]
and so the integral of $m(\tau)/r-h(\tau)/N$ over $\tau\geqslant 0$ is positive. Hence there is a number $\tau\geqslant 0$ with $h(\tau)/N<m(\tau)/r$, and we put $m=m(\tau)$ and $h=h(\tau)$. Then $m\geqslant 1$. Let $X$ be the subspace of $K^N$ defined by the equations $x_i=0$ for the indices $i$ with $w_i>\tau$, so that $X$ has codimension $h$. If $c_j>3\tau$, then every monomial occurring in $G_j$ contains a variable $x_i$ with $w_i>\tau$, and so $G_j$ vanishes identically on $X$. The $m$ forms $G_j$ with $c_j>3\tau$ are linearly independent, and the lemma follows.
\end{proof}

When $r=1$ the conclusion of Lemma~\ref{lem:unstable} is that an unstable cubic form over $K$ vanishes on a non-zero linear subspace defined over $K$, so that a cubic form with rational coefficients having no non-trivial rational zero is semistable. This is equivalent to \cite[Lemma~3.6]{BBGW2026}, as is explained in \cite[Remark~3.7]{BBGW2026}. For systems, Lemma~\ref{lem:unstable} leads to the following regularisation.

\begin{proposition}\label{prop:regularise}
Let $K$ be a field of characteristic zero, and let $\mathbf{F}$ be a system of $r$ cubic forms in $n$ variables with coefficients in $K$. Then there is a linear subspace $W$ of $K^n$ of positive dimension such that one of the following holds.
\begin{enumerate}
\item[(a)] Every form in $\mathbf{F}$ vanishes identically on $W$.
\item[(b)] The restrictions of the forms of $\mathbf{F}$ to $W$ span a space of positive dimension $R$, and with respect to any choice of coordinates on $W$ every basis of this space is a semistable system of $R$ cubic forms in $N$ variables, where $N=\dim W$. Moreover, one has $N/R\geqslant n/r$, with strict inequality when $W\ne K^n$.
\end{enumerate}
\end{proposition}

\begin{proof}
By Lemma~\ref{lem:ss}(i), the semistability of a basis of the span of the restrictions of $\mathbf{F}$ to a subspace of $K^n$ does not depend on the choice of the basis or of the coordinates on that subspace. We construct a decreasing chain of subspaces of $K^n$ of positive dimension, beginning with $W_0=K^n$. Suppose that $W_t$ has been constructed, let $N_t$ be its dimension, and let $r_t$ be the dimension of the span of the restrictions of $\mathbf{F}$ to $W_t$. If $r_t=0$ we stop, and (a) holds with $W=W_t$. Otherwise we suppose, as part of the construction, that $N_t/r_t\geqslant n/r$, which is the case when $t=0$ because $r_0\leqslant r$. Let $\mathbf{G}$ be a basis of the span of the restrictions, regarded as a system of $r_t$ cubic forms in $N_t$ variables. If $\mathbf{G}$ is semistable we stop, and (b) holds with $W=W_t$. If $\mathbf{G}$ is unstable, then Lemma~\ref{lem:unstable} supplies integers $m\geqslant 1$ and $h\geqslant 0$ with $h/N_t<m/r_t$, and a subspace $W_{t+1}$ of $W_t$ of codimension $h$ in $W_t$ on which $m$ linearly independent combinations of the forms of $\mathbf{G}$ vanish identically. Then
\[
N_{t+1}=N_t-h>N_t\Bigl( 1-\frac{m}{r_t}\Bigr) \geqslant 0,
\]
so that $W_{t+1}$ has positive dimension, and $r_{t+1}\leqslant r_t-m$. If $r_{t+1}$ is positive, then
\[
\frac{N_{t+1}}{r_{t+1}}\geqslant \frac{N_{t+1}}{r_t-m}>\frac{N_t}{r_t}\geqslant \frac nr.
\]
Since the integers $r_t$ strictly decrease, the process terminates.
\end{proof}

\begin{corollary}\label{cor:regularise}
Let $K$ be a field of characteristic zero, and let $r$ and $n$ be natural numbers. Suppose that every semistable system over $K$ of $R$ cubic forms in $N$ variables, with $1\leqslant R\leqslant r$ and $N/R\geqslant n/r$, has a non-trivial zero over $K$. Then every system of $r$ cubic forms in $n$ variables over $K$ has a non-trivial zero over $K$.
\end{corollary}

\begin{proof}
Let $W$ be the subspace supplied by Proposition~\ref{prop:regularise}. In case (a) every non-zero point of $W$ is a zero of the system. In case (b), on choosing coordinates on $W$, a basis of the span of the restrictions of the forms to $W$ becomes a semistable system of $R$ cubic forms in $N=\dim W$ variables, with $1\leqslant R\leqslant r$ and $N/R\geqslant n/r$. By hypothesis it has a non-trivial zero over $K$, and since each restricted form is a linear combination of the forms of this basis, this zero is a zero of the system lying in $W$.
\end{proof}

\section{Local solubility}\label{sec:local}

\subsection{Minimal models}

Our treatment of the local problem begins with a reduction step in the tradition of the work of Schmidt \cite{Sch1982a}. For systems of cubic forms at which a fixed invariant does not vanish, the minimisation is due to the first author \cite[\S2.1]{Die2008}, and for odd primes and a single non-zero direction in the reduced pencil the resulting $h$-invariant estimate already occurs in \cite[Lemma~1]{Die2008}; it is also the starting point of \cite{Die2026}. For hypersurfaces, the connection between minimal models of this kind and geometric invariant theory was made by Koll\'ar \cite{Kol1997}. We observe that the argument applies to every semistable system, and that it controls subspaces of the pencil of every dimension simultaneously.

\begin{lemma}\label{lem:reduction}
Let $p$ be a prime, and let $\mathbf{G}$ be a semistable system of $r$ cubic forms in $N$ variables with coefficients in $\mathbb{Q}_p$. Then $\mathbf{G}$ is equivalent over $\mathbb{Q}_p$ to a system $\mathbf{C}$ with coefficients in $\mathbb{Z}_p$ whose reduction $\overline{\mathbf{C}}$ modulo $p$ has the following property. For every non-zero linear subspace $\mathcal{U}$ of $\mathbb{F}_p^r$ one has
\[
h_{\mathbb{F}_p}(\mathcal{U})\geqslant \frac{N\dim\mathcal{U}}{3r},
\]
in which the number $h_{\mathbb{F}_p}(\mathcal{U})$ is defined with respect to the reduced system. In particular, one has $h_{\mathbb{F}_p}(\mathbf{a}\cdot\overline{\mathbf{C}})\geqslant N/(3r)$ for every non-zero vector $\mathbf{a}\in\mathbb{F}_p^r$. Moreover, the system $\mathbf{G}$ has a non-singular zero over $\mathbb{Q}_p$ if and only if $\mathbf{C}$ has one.
\end{lemma}

\begin{proof}
Let $I$ be an invariant with $I(\mathbf{G})\ne 0$, and let $e$ be the natural number associated with $I$ in Lemma~\ref{lem:ss}(i). By that lemma, the invariant $I$ does not vanish at any system equivalent to $\mathbf{G}$ over $\mathbb{Q}_p$, and since $I$ has integer coefficients its $p$-adic valuation is a non-negative integer at every such system with coefficients in $\mathbb{Z}_p$. Among these systems we may therefore choose one, say $\mathbf{C}$, for which the $p$-adic valuation of $I$ is minimal. We call such a system $\mathbf{C}$ a minimal model of $\mathbf{G}$, with respect to the invariant $I$. Suppose that $\mathcal{U}$ is a subspace of $\mathbb{F}_p^r$ of positive dimension $q$, and that the integer $h=h_{\mathbb{F}_p}(\mathcal{U})$ satisfies $h<qN/(3r)$. Replacing $\mathbf{C}$ by $A_0\cdot(\mathbf{C}\circ M_0)$ for suitable matrices $A_0$ and $M_0$ having entries in $\mathbb{Z}_p$ and unit determinants, we may suppose that $\mathcal{U}$ is spanned by the first $q$ unit vectors and that, for $1\leqslant j\leqslant q$, one has
\[
C_j\equiv x_1Q_{j1}+\dots+x_hQ_{jh}\pmod p
\]
for some quadratic forms $Q_{j1},\dots,Q_{jh}$. Let $M_1$ be the diagonal matrix that multiplies $x_1,\dots,x_h$ by $p$ and fixes the remaining variables. Then $C_j\circ M_1$ is divisible by $p$ for $1\leqslant j\leqslant q$. Thus, if we put $C_j'=p^{-1}C_j\circ M_1$ for $j\leqslant q$ and $C_j'=C_j\circ M_1$ for $j>q$, then the system $\mathbf{C}'$ has coefficients in $\mathbb{Z}_p$ and is equivalent to $\mathbf{G}$ over $\mathbb{Q}_p$. By Lemma~\ref{lem:ss}(i), we have
\[
v_p(I(\mathbf{C}'))=v_p(I(\mathbf{C}))-qe+\frac{3reh}{N}<v_p(I(\mathbf{C})).
\]
This contradicts the minimality of $\mathbf{C}$, and so the reduction of $\mathbf{C}$ has the property stated in the lemma. The second assertion is the case $\dim\mathcal{U}=1$. Finally, if $\mathbf{C}=A\cdot(\mathbf{G}\circ M)$ and $\mathbf{z}$ is a zero of $\mathbf{C}$, then $M\mathbf{z}$ is a zero of $\mathbf{G}$, and the Jacobian matrix of $\mathbf{C}$ at $\mathbf{z}$ is the product of $A$, the Jacobian matrix of $\mathbf{G}$ at $M\mathbf{z}$, and $M$. This proves the last assertion.
\end{proof}

\subsection{Exponential sums and analytic rank}

Let $T$ be a trilinear form on $V_1\times V_2\times V_3$, where the three factors are vector spaces of finite dimension over a finite field $\mathbb{F}_q$. Its analytic rank $\mathrm{ark}(T)$, introduced by Gowers and Wolf \cite[\S3]{GW2011}, is $-\log_q$ of the proportion of pairs $(\mathbf{u},\mathbf{v})\in V_1\times V_2$ for which $T(\mathbf{u},\mathbf{v},\cdot)$ vanishes identically. For a prime $p$ and $a\in\mathbb{F}_p$ we write $e_p(a)=e^{2\pi ia/p}$, and we put $\varepsilon_3=1$ and $\varepsilon_p=0$ when $p\ne 3$. We recall that $T_C$ denotes the trilinear form associated with a cubic form $C$. The following form of Weyl's differencing argument expresses the estimate for a complete cubic sum in terms of analytic rank. For the corresponding argument in terms of the $h$-invariant, see Davenport and Lewis \cite{DL1962}.

\begin{lemma}\label{lem:weyl}
Let $p$ be a prime, and let $C$ be a cubic form in $N$ variables over $\mathbb{F}_p$. Then one has
\[
\Bigl| \sum_{\mathbf{x}\in\mathbb{F}_p^N}e_p(C(\mathbf{x}))\Bigr| \leqslant p^{N-\mathrm{ark}(T_C)/4}.
\]
\end{lemma}

\begin{proof}
All summations in this proof are over $\mathbb{F}_p^N$. Denote by $S$ the exponential sum in question, and for $\mathbf{h}\in\mathbb{F}_p^N$ write $\Delta_{\mathbf{h}}(\mathbf{x})=C(\mathbf{x}+\mathbf{h})-C(\mathbf{x})$. By \eqref{eq:taylor} and \eqref{eq:taylorgrad}, for $\mathbf{g},\mathbf{h},\mathbf{x}\in\mathbb{F}_p^N$ one has
\[
\Delta_{\mathbf{h}}(\mathbf{x}+\mathbf{g})-\Delta_{\mathbf{h}}(\mathbf{x})=T_C(\mathbf{g},\mathbf{h},\mathbf{x})+c(\mathbf{g},\mathbf{h}),
\]
where $c(\mathbf{g},\mathbf{h})=C(\mathbf{g}+\mathbf{h})-C(\mathbf{g})-C(\mathbf{h})$. By Cauchy's inequality, we therefore have
\begin{align*}
|S|^4&\leqslant p^N\sum_{\mathbf{h}}\Bigl| \sum_{\mathbf{x}}e_p\bigl( \Delta_{\mathbf{h}}(\mathbf{x})\bigr) \Bigr|^2\\
&=p^N\sum_{\mathbf{g},\mathbf{h}}e_p(c(\mathbf{g},\mathbf{h}))\sum_{\mathbf{x}}e_p\bigl( T_C(\mathbf{g},\mathbf{h},\mathbf{x})\bigr) .
\end{align*}
The inner sum is $p^N$ when $T_C(\mathbf{g},\mathbf{h},\cdot)$ vanishes identically, and is zero otherwise. The number of pairs $(\mathbf{g},\mathbf{h})$ of the former kind is $p^{2N-\mathrm{ark}(T_C)}$, and the lemma follows.
\end{proof}

We next show that the trilinear form associated with a cubic form over $\mathbb{F}_p$ vanishes on a subspace of small codimension, and we deduce a bound for the $h$-invariant of the form, for odd primes $p$, in terms of the analytic rank of its trilinear form. Moshkovitz and Zhu \cite[Corollary~1.5]{MZ2026} have shown that the slice rank of a trilinear form over $\mathbb{F}_q$ is at most $3+2/(q-1)$ times its analytic rank, and this leads to an inequality of the type that we require. The symmetry of the trilinear form associated with a cubic form permits a more economical argument, in which we adapt an averaging step from \cite[Lemma~6.2]{MZ2026}. We require the following version of the Schwartz--Zippel lemma with multiplicities, which is due to Dvir, Kopparty, Saraf and Sudan \cite{DKSS2013}. For a polynomial $D$ in $l$ variables over a field and a point $\mathbf{a}$, we write $\mathrm{ord}_{\mathbf{a}}(D)$ for the least total degree of a monomial occurring with non-zero coefficient in the polynomial $D(\mathbf{a}+\mathbf{z})$ in the variables $\mathbf{z}=(z_1,\dots,z_l)$.

\begin{lemma}\label{lem:mult}
Let $p$ be a prime, let $l$ be a natural number, let $k$ be a non-negative integer, and let $D\in\mathbb{F}_p[z_1,\dots,z_l]$ be a non-zero polynomial of total degree at most $k$. Then
\[
\sum_{\mathbf{a}\in\mathbb{F}_p^l}\mathrm{ord}_{\mathbf{a}}(D)\leqslant kp^{l-1}.
\]
\end{lemma}

\begin{proof}
We proceed by induction on $l$. When $l=1$ the number $\mathrm{ord}_a(D)$ is the multiplicity of $a$ as a root of $D$, and the sum of these multiplicities does not exceed the degree of $D$. Suppose then that $l\geqslant 2$, and write $\mathbf{z}'=(z_1,\dots,z_{l-1})$ and
\[
D=\sum_{i=0}^jD_i(\mathbf{z}')z_l^i,
\]
where $D_j$ is not the zero polynomial. Then $D_j$ has total degree at most $k-j$. Let $\mathbf{a}'\in\mathbb{F}_p^{l-1}$, put $e=\mathrm{ord}_{\mathbf{a}'}(D_j)$, and choose a monomial $(\mathbf{z}')^{\boldsymbol{\gamma}}$ of degree $e$ that occurs in $D_j(\mathbf{a}'+\mathbf{z}')$ with a non-zero coefficient. Let $g(u)$ be the polynomial in one variable whose coefficient of $u^i$ is the coefficient of $(\mathbf{z}')^{\boldsymbol{\gamma}}$ in $D_i(\mathbf{a}'+\mathbf{z}')$, for $0\leqslant i\leqslant j$. Then $g$ has degree $j$. For $t\in\mathbb{F}_p$ the coefficient of $(\mathbf{z}')^{\boldsymbol{\gamma}}$ in $D(\mathbf{a}'+\mathbf{z}',t+z_l)$, regarded as a polynomial in $z_l$, is $g(t+z_l)$, in which the monomial $z_l^{\mathrm{ord}_t(g)}$ occurs. Hence
\[
\mathrm{ord}_{(\mathbf{a}',t)}(D)\leqslant e+\mathrm{ord}_t(g),
\]
and on summing over $t$ we obtain a total of at most $pe+j$. On summing over $\mathbf{a}'$ and applying the inductive hypothesis to $D_j$, we conclude that
\[
\sum_{\mathbf{a}\in\mathbb{F}_p^l}\mathrm{ord}_{\mathbf{a}}(D)\leqslant p(k-j)p^{l-2}+jp^{l-1}=kp^{l-1}.
\]
This completes the proof of the lemma.
\end{proof}

\begin{lemma}\label{lem:hark}
Let $p$ be an odd prime, put $\beta_p=2+1/(p-1)$, and let $C$ be a cubic form in $N$ variables over $\mathbb{F}_p$. Then there is a linear subspace $X$ of $\mathbb{F}_p^N$, of codimension at most $\beta_p\,\mathrm{ark}(T_C)$, such that $T_C$ vanishes identically on $X\times X\times X$. Moreover, one has
\[
h_{\mathbb{F}_p}(C)\leqslant \beta_p\,\mathrm{ark}(T_C)+\varepsilon_p.
\]
\end{lemma}

\begin{proof}
We write $T=T_C$ and $\alpha=\mathrm{ark}(T)$, we abbreviate $H_C(\mathbf{x})$ to $H(\mathbf{x})$, and we put $b=p/(p-1)$, so that $\beta_p=1+b$. For all vectors $\mathbf{x}$ and $\mathbf{y}$ and every vector $\mathbf{z}$ we have $\mathbf{z}^TH(\mathbf{x})\mathbf{y}=T(\mathbf{x},\mathbf{y},\mathbf{z})$, by the symmetry of $T$. Consequently $T(\mathbf{x},\mathbf{y},\cdot)$ vanishes identically precisely when $H(\mathbf{x})\mathbf{y}=\mathbf{0}$, and one has $H(\mathbf{x})\mathbf{y}=H(\mathbf{y})\mathbf{x}$.

Let $\mathcal{P}$ be the set of pairs $(\mathbf{x},\mathbf{y})\in(\mathbb{F}_p^N)^2$ with $H(\mathbf{x})\mathbf{y}=\mathbf{0}$, so that $\#\mathcal{P}=p^{2N-\alpha}$. For each $\mathbf{x}$ there are $p^{N-\mathrm{rank}\,H(\mathbf{x})}$ vectors $\mathbf{y}$ with $(\mathbf{x},\mathbf{y})\in\mathcal{P}$, and so
\[
\sum_{(\mathbf{x},\mathbf{y})\in\mathcal{P}}p^{\mathrm{rank}\,H(\mathbf{x})}=p^{2N}=p^{\alpha}\#\mathcal{P}.
\]
By the convexity of the exponential function, the average of $\mathrm{rank}\,H(\mathbf{x})$ over $\mathcal{P}$ is therefore at most $\alpha$. The set $\mathcal{P}$ is symmetric in $\mathbf{x}$ and $\mathbf{y}$, and so the same holds for $\mathrm{rank}\,H(\mathbf{y})$. The pairs in $\mathcal{P}$ with second component $\mathbf{y}$ are those with first component in the kernel $U_{\mathbf{y}}$ of $H(\mathbf{y})$, and hence
\[
\sum_{\mathbf{y}}\sum_{\mathbf{x}\in U_{\mathbf{y}}}\bigl( \mathrm{rank}\,H(\mathbf{y})+b\,\mathrm{rank}\,H(\mathbf{x})\bigr) \leqslant (1+b)\alpha\sum_{\mathbf{y}}\#U_{\mathbf{y}}.
\]
Thus there is a vector $\mathbf{y}$ for which the subspace $U=U_{\mathbf{y}}$, whose codimension is $\mathrm{rank}\,H(\mathbf{y})$, satisfies
\begin{equation}\label{eq:mzavg}
\mathrm{codim}\,U+\frac{b}{\#U}\sum_{\mathbf{x}\in U}\mathrm{rank}\,H(\mathbf{x})\leqslant (1+b)\alpha .
\end{equation}

Choose coordinates on $U$, so that $U$ is identified with $\mathbb{F}_p^l$, where $l=\dim U$, and the entries of $H(\mathbf{x})$ with $\mathbf{x}\in U$ become linear forms in $l$ variables. For a linear subspace $W$ of $\mathbb{F}_p^N$ let $k(W)$ be the largest order of a minor of the matrix of the bilinear form $H(\mathbf{x})|_{W\times W}$, with respect to a basis of $W$, that is not the zero polynomial in $\mathbf{x}\in U$. This number does not depend on the choice of basis. Put $k=k(\mathbb{F}_p^N)$. We claim first that
\begin{equation}\label{eq:genrank}
k\leqslant \frac{b}{\#U}\sum_{\mathbf{x}\in U}\mathrm{rank}\,H(\mathbf{x}).
\end{equation}
This inequality is the case $d=1$ of \cite[Lemma~5.2]{MZ2026}, and we include its short proof. It is trivial when $k=0$. Otherwise, let $D$ be a minor of order $k$ of $H(\mathbf{x})$ that is not the zero polynomial on $U$, and let $S(\mathbf{x})$ be the corresponding square submatrix. Since the entries of $S(\mathbf{x})$ are linear forms on $U$, the polynomial $D$ is homogeneous of degree $k$. Let $\mathbf{x}\in U$, and put $\rho=\mathrm{rank}\,H(\mathbf{x})$. Since $S(\mathbf{x})$ has rank at most $\rho$, there is an invertible matrix $P$ over $\mathbb{F}_p$ such that at most $\rho$ rows of $PS(\mathbf{x})$ are non-zero. For $\mathbf{z}\in U$ we have $PS(\mathbf{x}+\mathbf{z})=PS(\mathbf{x})+PS(\mathbf{z})$, and so at least $k-\rho$ rows of this matrix consist of linear forms in $\mathbf{z}$. On expanding its determinant along these rows, we see that $\mathrm{ord}_{\mathbf{x}}(D)\geqslant k-\rho$. Lemma~\ref{lem:mult} therefore gives
\[
\sum_{\mathbf{x}\in U}\bigl( k-\mathrm{rank}\,H(\mathbf{x})\bigr) \leqslant kp^{l-1}=\frac{k\#U}{p},
\]
and \eqref{eq:genrank} follows, since $1-1/p=1/b$.

We claim next that, whenever $k(W)>0$, there is a proper subspace $W'$ of $W$ satisfying
\begin{equation}\label{eq:Wstep}
\mathrm{codim}_WW'+k(W')\leqslant k(W).
\end{equation}
Since $k(W)>0$, some entry of the matrix of $H(\mathbf{x})|_{W\times W}$ is a non-zero linear form on $U$, and so there is a vector $\mathbf{x}_0\in U$ for which the bilinear form $H(\mathbf{x}_0)|_{W\times W}$ is non-zero. Let $m$ be its rank, and let $W'$ be its radical, so that $W'$ has codimension $m$ in $W$. Let $Y$ be a complement to $W'$ in $W$. In a basis of $W$ formed by a basis of $Y$ followed by a basis of $W'$, the matrix of $H(\mathbf{x}_0)|_{W\times W}$ has an invertible block $A$ of size $m\times m$ in the upper left corner and zeros elsewhere. Put $s=k(W')$, and let $B(\mathbf{x})$ be a square submatrix of size $s$ of the matrix of $H(\mathbf{x})|_{W'\times W'}$ whose determinant is a non-zero polynomial. Consider the square submatrix of size $m+s$ of the matrix of $H(\mathbf{x}_0+\mathbf{x})|_{W\times W}$ formed by the rows and columns indexed by the basis of $Y$ together with those of $B(\mathbf{x})$, and let $Q(\mathbf{x})$ be its determinant. On replacing $\mathbf{x}$ by $t\mathbf{x}$, with an indeterminate $t$, and extracting a factor $t$ from each of the last $s$ rows, we find that the coefficient of $t^s$ in $Q(t\mathbf{x})$ is $\det A\cdot\det B(\mathbf{x})$. Thus $Q$ is not the zero polynomial, and since $\mathbf{x}\mapsto\mathbf{x}_0+\mathbf{x}$ is a translation of $U$, we conclude that $k(W)\geqslant m+s$. This proves \eqref{eq:Wstep}.

On applying \eqref{eq:Wstep} repeatedly, beginning with $W=\mathbb{F}_p^N$, we obtain a subspace $W$ of codimension at most $k$ with $k(W)=0$. Then $T(\mathbf{x},\mathbf{w},\mathbf{w}')=0$ for all $\mathbf{x}\in U$ and all $\mathbf{w},\mathbf{w}'\in W$. Put $X=U\cap W$. By \eqref{eq:mzavg} and \eqref{eq:genrank}, the codimension of $X$ is at most $(1+b)\alpha$, and $T$ vanishes on $X\times X\times X$. This proves the first assertion. The restriction $C_X$ of $C$ to $X$ has identically vanishing Hessian matrix, and by Euler's identity $H_C(\mathbf{x})\mathbf{x}=2\nabla C(\mathbf{x})$, the gradient of $C_X$ vanishes identically. When $p\geqslant 5$ the identity $\mathbf{x}\cdot\nabla C(\mathbf{x})=3C(\mathbf{x})$ then shows that $C_X=0$. When $p=3$ the form $C_X$ is a linear combination of cubes of coordinates, and since $c^3=c$ for $c\in\mathbb{F}_3$ it is the cube of a linear form. In either case $C$ vanishes identically on a subspace of codimension at most $(1+b)\alpha+\varepsilon_p$, and the second assertion follows.
\end{proof}

\subsection{Odd primes}

Throughout this subsection $p$ denotes an odd prime. As in Lemma~\ref{lem:hark}, we put $\beta_p=2+1/(p-1)$, and we put also $\gamma_p=1/(\beta_p+1)$. Thus
\begin{equation}\label{eq:gammap}
\gamma_p+\frac{1-\gamma_p}{\beta_p}=2\gamma_p .
\end{equation}
For a cubic form $C$ in $m$ variables over $\mathbb{F}_p$ we write $a(C)=h_{\mathbb{F}_p}(C)-\varepsilon_p$, and for $\mathbf{y}\in\mathbb{F}_p^m$ we write $j(\mathbf{y})$ for the rank of $H_C(\mathbf{y})$ and $U_{\mathbf{y}}$ for its kernel. The proportion of pairs $(\mathbf{y},\mathbf{z})$ with $T_C(\mathbf{y},\mathbf{z},\cdot)=0$ is the average of $p^{-j(\mathbf{y})}$ over $\mathbf{y}$, and so the second assertion of Lemma~\ref{lem:hark} gives
\begin{equation}\label{eq:jensen0}
\mathbb{E}_{\mathbf{y}\in\mathbb{F}_p^m}\,p^{-j(\mathbf{y})}=p^{-\mathrm{ark}(T_C)}\leqslant p^{-a(C)/\beta_p}.
\end{equation}
We use repeatedly the following observation. Let $U$ be a linear subspace of $\mathbb{F}_p^m$ of dimension $k$, let $E$ be a matrix of size $m\times k$ whose columns form a basis of $U$, and let $\mathbf{x}_0\in\mathbb{F}_p^m$. Put $C'(\mathbf{t})=C(E\mathbf{t})$. By \eqref{eq:taylorgrad} and the chain rule, for linear maps $L$ and vectors $\mathbf{v}$ one has
\begin{equation}\label{eq:restrict}
E^T\bigl( \nabla C(\mathbf{x}_0+E\mathbf{t})+L(\mathbf{x}_0+E\mathbf{t})+\mathbf{v}\bigr) =\nabla C'(\mathbf{t})+L'\mathbf{t}+\mathbf{v}'
\end{equation}
with $L'=E^T(H_C(\mathbf{x}_0)+L)E$, and with $\mathbf{v}'$ equal to $E^T\bigl( \nabla C(\mathbf{x}_0)+L\mathbf{x}_0+\mathbf{v}\bigr)$. Moreover $h_{\mathbb{F}_p}(C')\geqslant h_{\mathbb{F}_p}(C)-(m-k)$, so that $a(C')\geqslant a(C)-(m-k)$.

\begin{lemma}\label{lem:gradcount}
Let $C$ be a cubic form in $m$ variables over $\mathbb{F}_p$, let $L$ be a square matrix of size $m$ over $\mathbb{F}_p$, and let $\mathbf{v}\in\mathbb{F}_p^m$. Then the number of vectors $\mathbf{x}\in\mathbb{F}_p^m$ with
\[
\nabla C(\mathbf{x})+L\mathbf{x}+\mathbf{v}=\mathbf{0}
\]
is at most $p^{m-\gamma_pa(C)}$.
\end{lemma}

\begin{proof}
Write $\gamma=\gamma_p$ and $\beta=\beta_p$. For data $(C,L,\mathbf{v})$ in $m$ variables let $q(C,L,\mathbf{v})$ be the proportion of vectors $\mathbf{x}\in\mathbb{F}_p^m$ in question, and let $A$ be the largest value of $q(C,L,\mathbf{v})p^{\gamma a(C)}$ over all such data in at most $m$ variables, including data in no variables, of which there are finitely many. We show that $q^2\leqslant Ap^{-2\gamma a(C)}$ for each of these data, whence $A^2\leqslant A$, so that $A\leqslant 1$, which is the assertion of the lemma.

Put $\Phi(\mathbf{x})=\nabla C(\mathbf{x})+L\mathbf{x}+\mathbf{v}$. Since $p$ is odd, the map $(\mathbf{x},\mathbf{y})\mapsto(\mathbf{x}+\mathbf{y},\mathbf{x}-\mathbf{y})$ is a bijection, and so $q^2$ is the proportion of pairs $(\mathbf{x},\mathbf{y})$ with $\Phi(\mathbf{x}+\mathbf{y})=\Phi(\mathbf{x}-\mathbf{y})=\mathbf{0}$. By \eqref{eq:taylorgrad}, and since $H_C(\mathbf{x})\mathbf{y}=H_C(\mathbf{y})\mathbf{x}$, these two equations hold precisely when
\[
H_C(\mathbf{y})\mathbf{x}=-L\mathbf{y}\quad\text{and}\quad \Phi(\mathbf{x})=-\nabla C(\mathbf{y}).
\]
Fix $\mathbf{y}$. The vectors $\mathbf{x}$ satisfying the first equation form either the empty set or a coset $\mathbf{x}_0+U_{\mathbf{y}}$, which is a proportion $p^{-j(\mathbf{y})}$ of all vectors. On such a coset write $\mathbf{x}=\mathbf{x}_0+E\mathbf{t}$ as in \eqref{eq:restrict}, with $U=U_{\mathbf{y}}$. On multiplying the second equation by $E^T$ we obtain an equation, satisfied by every solution on the coset, of the shape considered in the lemma for the cubic form $C'$ in $m-j(\mathbf{y})$ variables. By the definition of $A$, the proportion of vectors $\mathbf{t}$ satisfying it is at most $Ap^{-\gamma a(C')}$, and $a(C')\geqslant a(C)-j(\mathbf{y})$. Consequently
\[
q^2\leqslant Ap^{-\gamma a(C)}\,\mathbb{E}_{\mathbf{y}}\,p^{-(1-\gamma)j(\mathbf{y})}\leqslant Ap^{-\gamma a(C)}\bigl( \mathbb{E}_{\mathbf{y}}\,p^{-j(\mathbf{y})}\bigr)^{1-\gamma},
\]
by H\"older's inequality. In view of \eqref{eq:jensen0} and \eqref{eq:gammap}, the right hand side is at most $Ap^{-2\gamma a(C)}$.
\end{proof}

\begin{lemma}\label{lem:cubicsum}
Put $\tau_3=13/105$ and $\tau_5=46/351$, and put $\tau_p=1/(4\beta_p)$ when $p\geqslant 7$. Let $C$ be a cubic form in $m$ variables over $\mathbb{F}_p$ with $a(C)\geqslant 0$. Then
\[
\Bigl| \sum_{\mathbf{x}\in\mathbb{F}_p^m}e_p(C(\mathbf{x}))\Bigr| \leqslant p^{m-\tau_pa(C)}.
\]
\end{lemma}

\begin{proof}
When $p\geqslant 7$ this follows from Lemma~\ref{lem:weyl} and the second assertion of Lemma~\ref{lem:hark}. Suppose that $p\in\{3,5\}$, write $a=a(C)$, and let $S$ be the average of $e_p(C(\mathbf{x}))$ over $\mathbf{x}$. Then $S^3$ is the average of $e_p(C(\mathbf{x}_1)+C(\mathbf{x}_2)+C(\mathbf{x}_3))$ over all triples. We substitute $\mathbf{x}$ for $\mathbf{x}_1$ and $\mathbf{x}+\mathbf{d}$ for $\mathbf{x}_2$. When $p=3$ we substitute $\mathbf{x}-\mathbf{d}+\mathbf{y}$ for $\mathbf{x}_3$, and when $p=5$ we substitute instead $2\mathbf{x}+\mathbf{d}+\mathbf{y}$ for $\mathbf{x}_3$. These substitutions are bijective. By \eqref{eq:taylor} and \eqref{eq:taylorgrad}, the terms of degree $3$ in $\mathbf{x}$ cancel modulo $p$, and the phase becomes
\[
\pm\nabla C(\mathbf{x})\cdot\mathbf{y}+\boldsymbol{\ell}\cdot\mathbf{x}+\kappa ,
\]
where $\kappa$ does not depend on $\mathbf{x}$, the sign is $+$ when $p=3$ and $-$ when $p=5$, and
\[
\boldsymbol{\ell}=\begin{cases}2\nabla C(\mathbf{d})+\nabla C(\mathbf{y})-H_C(\mathbf{y})\mathbf{d},&\text{when }p=3,\\ 3\nabla C(\mathbf{d})+2\nabla C(\mathbf{y})+2H_C(\mathbf{y})\mathbf{d},&\text{when }p=5.\end{cases}
\]
The quadratic form $\nabla C(\mathbf{x})\cdot\mathbf{y}$ in $\mathbf{x}$ is $\frac12\mathbf{x}^TH_C(\mathbf{y})\mathbf{x}$. Hence the average over $\mathbf{x}$ has modulus $p^{-j(\mathbf{y})/2}$ when $\boldsymbol{\ell}\cdot\mathbf{u}=0$ for every $\mathbf{u}\in U_{\mathbf{y}}$, and vanishes otherwise. For $\mathbf{u}\in U_{\mathbf{y}}$ we have $\mathbf{u}\cdot H_C(\mathbf{y})\mathbf{d}=0$ and $2\nabla C(\mathbf{y})\cdot\mathbf{u}=\mathbf{y}^TH_C(\mathbf{y})\mathbf{u}=0$, by the symmetry of $H_C(\mathbf{y})$. Thus the condition is that $\nabla C(\mathbf{d})\cdot\mathbf{u}=0$ for every $\mathbf{u}\in U_{\mathbf{y}}$. Fix $\mathbf{y}$, and decompose $\mathbf{d}$ into cosets of $U_{\mathbf{y}}$. By \eqref{eq:restrict}, with $L=0$ and $\mathbf{v}=\mathbf{0}$, and by Lemma~\ref{lem:gradcount}, on each coset the condition holds for a proportion at most $p^{-\gamma_p(a-j(\mathbf{y}))}$ of the vectors $\mathbf{d}$. Therefore
\[
|S|^3\leqslant p^{-\gamma_pa}\,\mathbb{E}_{\mathbf{y}}\,p^{-(1/2-\gamma_p)j(\mathbf{y})}\leqslant p^{-a(\gamma_p+(1/2-\gamma_p)/\beta_p)},
\]
by H\"older's inequality and \eqref{eq:jensen0}, since $0<\gamma_p<\frac12$. When $p=3$ the exponent is $13a/35$, and when $p=5$ it is $46a/117$. Since $a\geqslant 0$, the lemma follows.
\end{proof}

\begin{proposition}\label{prop:odd}
Let $p$ be an odd prime, and let $\mathbf{C}$ be a system of $r$ cubic forms in $N$ variables with coefficients in $\mathbb{Z}_p$ whose reduction modulo $p$ satisfies
\begin{equation}\label{eq:oddcond}
h_{\mathbb{F}_p}(\mathbf{a}\cdot\overline{\mathbf{C}})>\frac{26r}{3}
\end{equation}
for every non-zero vector $\mathbf{a}\in\mathbb{F}_p^r$. Then $\mathbf{C}$ has a non-singular zero over $\mathbb{Q}_p$.
\end{proposition}

\begin{proof}
For $\mathbf{a}\in\mathbb{F}_p^r$ write $C_{\mathbf{a}}=\mathbf{a}\cdot\overline{\mathbf{C}}$, and put $a_0=\lfloor 26r/3\rfloor+1-\varepsilon_p$, so that $a(C_{\mathbf{a}})\geqslant a_0\geqslant 0$ for non-zero $\mathbf{a}$. Write $\tau=\tau_p$ and $\gamma=\gamma_p$. By orthogonality and Lemma~\ref{lem:cubicsum}, the number $Z$ of common zeros of $\overline{\mathbf{C}}$ in $\mathbb{F}_p^N$ satisfies
\[
Z\geqslant p^{N-r}\bigl( 1-(p^r-1)p^{-\tau a_0}\bigr) .
\]
A common zero at which the Jacobian matrix of $\overline{\mathbf{C}}$ has rank smaller than $r$ is a point at which the gradient of $C_{\mathbf{a}}$ vanishes for some non-zero $\mathbf{a}$, and this condition depends only on the line spanned by $\mathbf{a}$. By Lemma~\ref{lem:gradcount} with $L=0$ and $\mathbf{v}=\mathbf{0}$, the number of such points is at most $(p^r-1)p^{N-\gamma a_0}/(p-1)$. Thus $\overline{\mathbf{C}}$ has a zero at which its Jacobian matrix has rank $r$ provided that
\begin{equation}\label{eq:oddloss}
\Lambda:=(1-p^{-r})\Bigl( p^{r-\tau a_0}+\frac{p^{2r-\gamma a_0}}{p-1}\Bigr) <1 ,
\end{equation}
and then Hensel's lemma lifts this zero to a non-singular zero of $\mathbf{C}$ over $\mathbb{Q}_p$.

Suppose first that $p\geqslant 7$. Then $\beta_p\leqslant\frac{13}{6}$ and $\gamma\geqslant\frac{6}{19}$, while $a_0\geqslant(26r+1)/3$. Hence $\tau a_0\geqslant r+\frac{1}{26}$ and $\gamma a_0\geqslant 2r+\frac{16}{19}$, and so $\Lambda<7^{-1/26}+7^{-16/19}/6<0.97$. When $p=5$ we have $\gamma=\frac{4}{13}$ and $\tau=\frac{46}{351}$, and the same lower bound for $a_0$ gives $\tau a_0\geqslant r+\frac{7}{39}$ and $\gamma a_0\geqslant 2r+\frac{10}{13}$, whence $\Lambda<5^{-7/39}+5^{-10/13}/4<0.83$. When $p=3$ we have $\gamma=\frac27$ and $a_0=\lfloor 26r/3\rfloor$. For $r=1,2,3$ one has $a_0=8,17,26$, and a direct calculation shows that $\Lambda$ is smaller than $0.92$ when $r=1$, smaller than $0.97$ when $r=2$, and smaller than $0.86$ when $r=3$. When $r\geqslant 4$ we have $a_0\geqslant(26r-2)/3$, whence
\[
\Lambda<3^{(26-23r)/315}+\tfrac12\cdot 3^{(4-10r)/21}\leqslant 3^{-66/315}+\tfrac12\cdot 3^{-36/21}<0.88 .
\]
Thus \eqref{eq:oddloss} holds in all cases.
\end{proof}

\begin{remark}\label{rem:odd}
A natural approach to Proposition~\ref{prop:odd} obtains zeros modulo $p$ from Warning's theorem \cite{War1935}, which shows that $\overline{\mathbf{C}}$ has at least $p^{N-3r}$ zeros in $\mathbb{F}_p^N$, and excludes singular zeros by means of a bound for the number of points over $\mathbb{F}_p$ on the singular loci of the forms $C_{\mathbf{a}}$ in terms of the dimensions of these loci, as in \cite{Die2026}.
In the proof of Proposition~\ref{prop:odd} both steps are replaced by estimates in terms of the $h$-invariant over $\mathbb{F}_p$, and no information about singular loci is required. Lemma~\ref{lem:gradcount} counts zeros of the gradient with an exponent $\gamma_p$ close to $\frac13$, whereas Weyl differencing combined with Lemma~\ref{lem:hark} would give only the exponent $1/(2\beta_p)$, which is close to $\frac14$. When $p\in\{3,5\}$ the triple averages in the proof of Lemma~\ref{lem:cubicsum} improve the exponent $1/(4\beta_p)$ of $a(C)$ that follows from Lemmas~\ref{lem:weyl} and \ref{lem:hark}, although they need not improve on Lemma~\ref{lem:weyl} itself. The triple averages are needed for the constant $26$ at the primes $3$ and $5$. The systems to which Theorem~\ref{thm:local} is applied in the proof of Theorem~\ref{thm:cubicR3} have $h$-invariants exceeding $10r$. For these systems the argument of Proposition~\ref{prop:odd} succeeds at the prime $5$ with $1/(4\beta_5)$ in place of $\tau_5$, since then $\Lambda<5^{-2/9}+\frac14\cdot 5^{-18/13}<0.73$, and at the prime $3$ with $1/(4\beta_3)$ in place of $\tau_3$ when $r\leqslant 4$. When $r\geqslant 5$ and the $h$-invariants are equal to $10r+1$, however, the latter choice gives $\Lambda=(1-3^{-r})\bigl(1+\frac12\cdot 3^{-6r/7}\bigr)>1$, and so the triple averages are used at the prime $3$ in the proof of Theorem~\ref{thm:cubicR3}.
\end{remark}

\subsection{The prime $2$}\label{sec:two}

When $p=2$ the argument of Proposition~\ref{prop:odd} breaks down, since Lemma~\ref{lem:hark} has no analogue in characteristic $2$. We say that a cubic form over a field of characteristic $2$ is of diagonal type if it contains no monomial $x_ix_jx_k$ with $i,j,k$ distinct. The trilinear form associated with such a form vanishes identically, whereas the form $x_1^3+\dots+x_N^3$ has $h$-invariant at least $N/2$ even over $\overline{\mathbb{F}}_2$, by Lemma~\ref{lem:single}, since its gradient $(x_1^2,\dots,x_N^2)$ vanishes only at the origin. Moreover, a cubic form over $\mathbb{F}_2$ with large $h$-invariant may possess more singular zeros than Warning's theorem guarantees zeros, as the following example shows. A similar phenomenon for quartic forms over $\mathbb{Q}_2$ was observed by Heath-Brown \cite{HB2010}.

\begin{example}\label{ex:p2}
Let $t\geqslant 1$, put $N=2t+1$, and consider the cubic form over $\mathbb{F}_2$ defined by
\[
C(x_0,\mathbf{y},\mathbf{z})=\sum_{i=1}^ty_iz_i(x_0+y_i+z_i).
\]
In characteristic $2$ one has $\partial C/\partial y_i=z_i(x_0+z_i)$ and $\partial C/\partial z_i=y_i(x_0+y_i)$, while $\partial C/\partial x_0=y_1z_1+\dots+y_tz_t$. At a point with $x_0=1$ and $\mathbf{y},\mathbf{z}\in\mathbb{F}_2^t$, the first $2t$ of these derivatives vanish identically, because $a(1+a)=0$ for $a\in\mathbb{F}_2$. Hence every point $(1,\mathbf{y},\mathbf{z})$ with $y_1z_1+\dots+y_tz_t=0$ is a singular point of $C$ over $\mathbb{F}_2$, and it is also a zero of $C$. There are $2^{N-2}+2^{t-1}$ such points, which exceeds the lower bound $2^{N-3}$ for the number of zeros supplied by Warning's theorem. On the other hand, over $\overline{\mathbb{F}}_2$ the singular locus of $C$ is a finite union of lines, since the derivatives force $y_i,z_i\in\{0,x_0\}$. Thus $\mathrm{cod}(C)=2t$, and so $h_{\mathbb{F}_2}(C)\geqslant t$ by Lemma~\ref{lem:single}. Since $C$ vanishes on the subspace $\mathbf{y}=\mathbf{0}$, we have $h_{\mathbb{F}_2}(C)=t=(N-1)/2$. In particular, there is no bound of the shape $2^Nf(h)$, with $f(h)\to 0$ as $h\to\infty$, for the number of singular zeros over $\mathbb{F}_2$ of a cubic form in $N$ variables with $h$-invariant $h$, in contrast with Lemma~\ref{lem:gradcount} for odd primes.
\end{example}

In Example~\ref{ex:p2} the gradient of the part of $C$ of diagonal type is linear on $\mathbb{F}_2$-points, since $a^2=a$ for $a\in\mathbb{F}_2$, and it cancels the gradient of the remaining part at the points with $x_0=1$. Thus no bound for the number of singular points over $\mathbb{F}_2$ in terms of the $h$-invariant over $\mathbb{F}_2$ alone can hold. The Hessian matrices at these singular points have large rank, however (see Remark~\ref{rem:p23}), and this suggests that singular points should be counted with weights depending on the ranks of the Hessian matrices.

We overcome this difficulty in three steps. First, we count zeros modulo $4$, retaining the rank of the Jacobian matrix modulo $2$ (Lemma~\ref{lem:mod4}). Secondly, we lift a zero modulo $4$ by Hensel's lemma whenever the Hessian matrices of the singular combinations of the forms have large rank, with one possible exception (Lemmas~\ref{lem:quadratic} and \ref{lem:hensel}). Thirdly, we bound the number of points at which this fails by means of a weighted count of the common singular points of one or two forms of the pencil, which holds over $\mathbb{F}_2$ itself (Lemma~\ref{lem:wcount}). The second hypotheses of Lemmas~\ref{lem:quadratic} and \ref{lem:hensel} are used only for pairs of forms, in the case $M=0$ of the proof of Proposition~\ref{prop:two}.

\subsection{Zeros modulo $4$}

We call a polynomial over $\mathbb{F}_2$ multilinear if no variable occurs in it to a power higher than the first. Every function from $\mathbb{F}_2^m$ to $\mathbb{F}_2$ is represented by exactly one multilinear polynomial, since the indicator function of a point is represented by such a polynomial and the two spaces in question have the same dimension $2^m$. We call this polynomial the multilinear representative of the function. A non-zero multilinear polynomial $f$ of degree at most $D$ in $m$ variables takes the value $1$ at no fewer than $2^{m-D}$ points of $\mathbb{F}_2^m$. Indeed, let $S$ be the set of variables of a monomial of maximal degree occurring in $f$. For each assignment of values to the variables outside $S$, the resulting polynomial in the variables of $S$ still contains the product of these variables, and so it represents a non-zero function. Moreover, the degree of the multilinear representative of a function is not changed by an invertible affine linear change of variables. In particular, the multilinear representative of the indicator function of an affine subspace of codimension $\rho$ in $\mathbb{F}_2^m$ has degree exactly $\rho$, since one may change variables so that this subspace is defined by the equations $w_1=\dots=w_\rho=0$, with indicator function $(1+w_1)\cdots(1+w_\rho)$.

\begin{lemma}\label{lem:mod4}
Let $C_1,\dots,C_r$ be cubic forms in $N$ variables with coefficients in $\mathbb{Z}_2$. For $\boldsymbol{\xi}\in\mathbb{F}_2^N$ let $J(\boldsymbol{\xi})$ be the Jacobian matrix of $\overline{\mathbf{C}}$ at $\boldsymbol{\xi}$. Let $\mathcal{A}$ be the set of points $\boldsymbol{\xi}\in\mathbb{F}_2^N$ that are reductions modulo $2$ of vectors $\mathbf{x}\in\mathbb{Z}_2^N$ with $\mathbf{C}(\mathbf{x})\equiv\mathbf{0}\pmod 4$, let $M$ be the largest rank of $J(\boldsymbol{\xi})$ over all $\boldsymbol{\xi}\in\mathcal{A}$, and let $\mathcal{A}_M$ be the set of points of $\mathcal{A}$ at which this rank is attained. For $\boldsymbol{\xi}\in\mathcal{A}_M$ let $\mathbf{p}(\boldsymbol{\xi})$ be the vector of Pl\"ucker coordinates of the row space of $J(\boldsymbol{\xi})$, formed by the minors of order $M$ of a matrix whose rows are a basis of this space, so that $\mathbf{p}(\boldsymbol{\xi})$ has the single entry $1$ when $M=0$. Let $k$ be the dimension of the space spanned by the vectors $\mathbf{p}(\boldsymbol{\xi})$ with $\boldsymbol{\xi}\in\mathcal{A}_M$. Then $k\geqslant 1$, and
\[
\#\mathcal{A}_M\geqslant 2(1-2^{-k})2^{N-8r+3M}.
\]
\end{lemma}

\begin{proof}
We identify a point of $\mathbb{F}_2^N$ with the vector $\mathbf{v}\in\{0,1\}^N$ that reduces to it. Every vector modulo $4$ has a unique representative $\mathbf{v}+2\mathbf{w}$ with $\mathbf{v},\mathbf{w}\in\{0,1\}^N$, and by \eqref{eq:taylor} with $\mathbf{h}=2\mathbf{w}$ we have
\begin{equation}\label{eq:mod4taylor}
C_j(\mathbf{v}+2\mathbf{w})\equiv C_j(\mathbf{v})+2\nabla C_j(\mathbf{v})\cdot\mathbf{w}\pmod 4.
\end{equation}
Let $Q$ be a form of degree $D$ with coefficients in $\mathbb{Z}_2$. Write $Q(\mathbf{x})=\sum_mc_m\mathbf{x}^m$, where $\mathbf{x}^m$ runs over the monomials of degree $D$, and write $c_m\equiv c_m'+2c_m''$ modulo $4$ with $c_m',c_m''\in\{0,1\}$. For $\mathbf{v}\in\{0,1\}^N$ the numbers $y_m=c_m'\mathbf{v}^m$ lie in $\{0,1\}$, and the binary digits of their sum $s$ modulo $4$ are the residues modulo $2$ of $s$ and of $s(s-1)/2$, which are the first two elementary symmetric functions of the numbers $y_m$. The terms $2c_m''\mathbf{v}^m$ affect only the second binary digit. Hence there are polynomials over $\mathbb{F}_2$ of degrees at most $D$ and $2D$, respectively, whose values at $\mathbf{v}$, interpreted as elements of $\{0,1\}$, are the first two binary digits of $Q(\mathbf{v})$.

We regard each vector $\mathbf{a}\in\mathbb{F}_2^r$ also as a vector in $\{0,1\}^r$, and we write $C_{\mathbf{a}}$ for the form $a_1C_1+\dots+a_rC_r$, which has coefficients in $\mathbb{Z}_2$. Applying the preceding observation to the forms $C_j$ and to the partial derivatives of the forms $C_{\mathbf{a}}$, we obtain polynomials $f_j$ and $g_j$, with $f_j$ of degree at most $3$, and polynomials $z_{\mathbf{a},i}$ and $e_{\mathbf{a},i}$ of degrees at most $2$ and $4$, such that
\[
C_j(\mathbf{v})\equiv f_j(\mathbf{v})+2g_j(\mathbf{v})\quad\text{and}\quad \frac{\partial C_{\mathbf{a}}}{\partial x_i}(\mathbf{v})\equiv z_{\mathbf{a},i}(\mathbf{v})+2e_{\mathbf{a},i}(\mathbf{v})\pmod 4
\]
for $\mathbf{v}\in\{0,1\}^N$. Here $z_{\mathbf{a},i}(\mathbf{v})$ is the $i$-th entry of $\mathbf{a}J(\mathbf{v})$. By \eqref{eq:mod4taylor}, a point $\mathbf{v}$ lies in $\mathcal{A}$ precisely when $f_j(\mathbf{v})=0$ for every $j$ and the system of linear equations
\begin{equation}\label{eq:linsys}
\nabla\overline{C}_j(\mathbf{v})\cdot\mathbf{w}=g_j(\mathbf{v})\quad(1\leqslant j\leqslant r)
\end{equation}
has a solution $\mathbf{w}\in\mathbb{F}_2^N$. Such a solution exists precisely when $\mathbf{a}\cdot\mathbf{g}(\mathbf{v})=0$ for every vector $\mathbf{a}\in\mathbb{F}_2^r$ with $\mathbf{a}J(\mathbf{v})=\mathbf{0}$, where $\mathbf{g}=(g_1,\dots,g_r)$.

Put
\[
F(\mathbf{v})=\prod_{j=1}^r\bigl( 1-f_j(\mathbf{v})\bigr) \quad\text{and}\quad q_{\mathbf{a}}(\mathbf{v})=\sum_{i=1}^Nv_ie_{\mathbf{a},i}(\mathbf{v}),
\]
where $F(\mathbf{v})\in\{0,1\}$ is computed in $\mathbb{Z}$, and $q_{\mathbf{a}}$ is a polynomial over $\mathbb{F}_2$ of degree at most $5$. Suppose that $F(\mathbf{v})=1$. Then $C_{\mathbf{a}}(\mathbf{v})$ is congruent modulo $4$ to $2\,\mathbf{a}\cdot\mathbf{g}(\mathbf{v})$, with $\mathbf{a}\cdot\mathbf{g}(\mathbf{v})$ interpreted as an element of $\{0,1\}$. Thus $C_{\mathbf{a}}(\mathbf{v})$ is even, so that $3C_{\mathbf{a}}(\mathbf{v})\equiv C_{\mathbf{a}}(\mathbf{v})$ modulo $4$, and Euler's identity $3C_{\mathbf{a}}(\mathbf{x})=\mathbf{x}\cdot\nabla C_{\mathbf{a}}(\mathbf{x})$ gives
\[
2\,\mathbf{a}\cdot\mathbf{g}(\mathbf{v})\equiv\sum_{i=1}^Nv_iz_{\mathbf{a},i}(\mathbf{v})+2q_{\mathbf{a}}(\mathbf{v})\pmod 4.
\]
Here the sum on the right is an integer that depends on $\mathbf{a}$ only through $\mathbf{a}J(\mathbf{v})$. Let $\mathbf{h}\in\mathbb{F}_2^r$ satisfy $\mathbf{h}J(\mathbf{v})=\mathbf{0}$. On applying this congruence to $\mathbf{a}$ and to $\mathbf{a}+\mathbf{h}$, where the sum is formed in $\mathbb{F}_2^r$, and subtracting, we obtain
\begin{equation}\label{eq:qshift}
q_{\mathbf{a}+\mathbf{h}}(\mathbf{v})=q_{\mathbf{a}}(\mathbf{v})+\mathbf{h}\cdot\mathbf{g}(\mathbf{v})
\end{equation}
for every $\mathbf{a}\in\mathbb{F}_2^r$.

For a set $S\subseteq\{1,\dots,N\}$ with $|S|=M$ let $J_S(\mathbf{v})$ be the submatrix of $J(\mathbf{v})$ formed by the columns indexed by $S$, and put
\begin{equation}\label{eq:BS}
B_S(\mathbf{v})=2^{M-r}F(\mathbf{v})\sum_{\substack{\mathbf{a}\in\mathbb{F}_2^r\\ \mathbf{a}J_S(\mathbf{v})=\mathbf{0}}}(-1)^{q_{\mathbf{a}}(\mathbf{v})}.
\end{equation}
Let $p_S(\mathbf{v})$ be the coordinate of $\mathbf{p}(\mathbf{v})$ indexed by $S$ when $\mathbf{v}\in\mathcal{A}_M$, and put $p_S(\mathbf{v})=0$ otherwise. We claim that $B_S(\mathbf{v})$ is an integer congruent to $p_S(\mathbf{v})$ modulo $2$. This is clear when $F(\mathbf{v})=0$, since then $B_S(\mathbf{v})=0$ and $\mathbf{v}\notin\mathcal{A}$. Suppose that $F(\mathbf{v})=1$ and $\mathbf{v}\notin\mathcal{A}$. Then there is a vector $\mathbf{h}$ with $\mathbf{h}J(\mathbf{v})=\mathbf{0}$ and $\mathbf{h}\cdot\mathbf{g}(\mathbf{v})=1$. The map $\mathbf{a}\mapsto\mathbf{a}+\mathbf{h}$ permutes the vectors $\mathbf{a}$ with $\mathbf{a}J_S(\mathbf{v})=\mathbf{0}$, and by \eqref{eq:qshift} it changes the sign of every term of the sum in \eqref{eq:BS}, so that $B_S(\mathbf{v})=0$. Suppose finally that $\mathbf{v}\in\mathcal{A}$, and let $m$ and $b$ be the ranks of $J(\mathbf{v})$ and $J_S(\mathbf{v})$, so that $b\leqslant m\leqslant M$. The vectors $\mathbf{a}$ with $\mathbf{a}J(\mathbf{v})=\mathbf{0}$ form a subspace $\mathcal{K}$ of dimension $r-m$, and those with $\mathbf{a}J_S(\mathbf{v})=\mathbf{0}$ form a subspace of dimension $r-b$ containing $\mathcal{K}$. Since $\mathbf{h}\cdot\mathbf{g}(\mathbf{v})=0$ for every $\mathbf{h}\in\mathcal{K}$, the relation \eqref{eq:qshift} shows that the terms of the sum in \eqref{eq:BS} are constant on each of the $2^{m-b}$ cosets of $\mathcal{K}$ in the latter subspace. Hence
\[
B_S(\mathbf{v})=2^{M-m}\sum_{\nu=1}^{2^{m-b}}\theta_\nu
\]
for suitable signs $\theta_\nu\in\{1,-1\}$. This is an integer, and it is odd precisely when $m=b=M$, which is to say that $\mathbf{v}\in\mathcal{A}_M$ and that $J_S(\mathbf{v})$ has rank $M$. Since the row space of $J_S(\mathbf{v})$ is the projection onto the coordinates indexed by $S$ of the row space of $J(\mathbf{v})$, the latter condition holds precisely when $p_S(\mathbf{v})=1$, and the claim follows.

We now bound the degree of the multilinear representative of $p_S$. Let $u$ be a function on $\{0,1\}^N$ with values in $\{0,1\}$ whose multilinear representative, as a function to $\mathbb{F}_2$, is a sum of distinct monomials $\omega_1,\dots,\omega_s$ of degree at most $d$. As integer-valued functions on $\{0,1\}^N$ one has
\[
(-1)^u=\prod_{i=1}^s(1-2\omega_i)\quad\text{and}\quad 1-u=\frac12\Bigl( 1+\prod_{i=1}^s(1-2\omega_i)\Bigr) .
\]
On expanding the products, we see that $(-1)^u$ is a sum of terms $\pm 2^t\omega$, in which $t\geqslant 0$ and $\omega$ is a product of variables of total degree at most $dt$, and that $1-u$ is a sum of terms $\pm 2^t\omega$ in which $\omega$ has total degree at most $d(t+1)$. We apply this to the factors $1-f_j(\mathbf{v})$ of $F(\mathbf{v})$, to the factors of the product
\[
\prod_{i\in S}\bigl( 1-z_{\mathbf{a},i}(\mathbf{v})\bigr) ,
\]
which is the indicator function of the condition $\mathbf{a}J_S(\mathbf{v})=\mathbf{0}$, and to $(-1)^{q_{\mathbf{a}}(\mathbf{v})}$, recalling that $f_j$ has degree at most $3$, that $z_{\mathbf{a},i}$ has degree at most $2$, and that $q_{\mathbf{a}}$ has degree at most $5$. Multiplying out, and replacing every positive power of a variable $v_i$ by $v_i$ itself, which does not affect values on $\{0,1\}^N$, we obtain a multilinear polynomial with integer coefficients that represents $2^{r-M}B_S$, in which every term $\pm 2^t\omega$ arising in the expansion has degree at most $3r+2M+5t$. Hence every coefficient of a monomial of degree greater than
\[
D=3r+2M+5(r-M)=8r-3M
\]
in this polynomial is divisible by $2^{r-M+1}$. On dividing by $2^{r-M}$, we obtain the multilinear polynomial over $\mathbb{Q}$ that represents $B_S$. Its coefficients are integers, by inclusion and exclusion, since $B_S$ is integer-valued, and its coefficients of monomials of degree greater than $D$ are even. On reducing modulo $2$, we conclude from our claim that the multilinear representative of $p_S$ has degree at most $D$.

For $\mathbf{v}\notin\mathcal{A}_M$ we put $\mathbf{p}(\mathbf{v})=\mathbf{0}$, so that $p_S(\mathbf{v})$ is the coordinate of $\mathbf{p}(\mathbf{v})$ indexed by $S$ for every $\mathbf{v}$. The vector $\mathbf{p}(\boldsymbol{\xi})$ in the statement of the lemma does not depend on the choice of basis, since invertible matrices over $\mathbb{F}_2$ have determinant $1$, and it is non-zero, since a matrix of rank $M$ has a non-zero minor of order $M$. Moreover, distinct subspaces of dimension $M$ have distinct vectors of Pl\"ucker coordinates. The set $\mathcal{A}$ contains the origin, so that $\mathcal{A}_M$ is not empty, and hence $k\geqslant 1$. Let $\ell$ be the number of subsets $S$ of $\{1,\dots,N\}$ with $|S|=M$. For $\boldsymbol{\mu}\in\mathbb{F}_2^\ell$, indexed by these subsets, the function $\mathbf{v}\mapsto\boldsymbol{\mu}\cdot\mathbf{p}(\mathbf{v})$ has a multilinear representative of degree at most $D$. This function is not identically zero for exactly $2^\ell-2^{\ell-k}$ vectors $\boldsymbol{\mu}$, and each of these functions takes the value $1$ at no fewer than $2^{N-D}$ points. On the other hand, for each $\mathbf{v}\in\mathcal{A}_M$ there are exactly $2^{\ell-1}$ vectors $\boldsymbol{\mu}$ with $\boldsymbol{\mu}\cdot\mathbf{p}(\mathbf{v})=1$. On counting the pairs $(\boldsymbol{\mu},\mathbf{v})$ with $\boldsymbol{\mu}\cdot\mathbf{p}(\mathbf{v})=1$ in two ways, we obtain
\[
2^{\ell-1}\#\mathcal{A}_M\geqslant(2^\ell-2^{\ell-k})2^{N-D},
\]
which is to say that $\#\mathcal{A}_M\geqslant 2(1-2^{-k})2^{N-D}$.
\end{proof}

When $M=0$ the relation \eqref{eq:mod4taylor} shows that $\mathcal{A}$ is the set of reductions of the vectors $\mathbf{v}\in\{0,1\}^N$ with $\mathbf{C}(\mathbf{v})\equiv\mathbf{0}$ modulo $4$. In this case Lemma~\ref{lem:mod4} gives $\#\mathcal{A}\geqslant 2^{N-8r}$, which improves by a factor $2^r$ on the bound $2^{N-9r}$ that follows from the restricted-variable version of Warning's second theorem due to Clark, Forrow and Schmitt \cite{CFS2017}. The improvement comes from Euler's identity, through \eqref{eq:qshift}. The point of the lemma is that a large Jacobian rank modulo $2$ is compensated by a larger number of points.

\subsection{Lifting}

By the bilinear form associated with a quadratic form $\Phi$ we mean the form
\[
\Phi(\mathbf{u}+\mathbf{v})-\Phi(\mathbf{u})-\Phi(\mathbf{v}).
\]
In characteristic $2$ this form is alternating, and so its rank is even, and its restriction to a subspace of codimension $m$ has rank at least its own rank minus $2m$. In view of \eqref{eq:taylorgrad} and the symmetry of the trilinear form associated with a cubic form $G$, the quadratic form $\nabla G(\mathbf{h})\cdot\mathbf{x}$ in the variables $\mathbf{h}$ has associated bilinear form $\mathbf{u}^TH_G(\mathbf{x})\mathbf{v}$. In characteristic $2$ the diagonal entries of the Hessian matrix of a cubic form vanish, and so this matrix is alternating. For a polynomial $f$ of degree at most $2$ on a vector space over $\mathbb{F}_2$, given in coordinates, its differential at a point $\mathbf{v}$ is the linear form formed from its formal partial derivatives at $\mathbf{v}$, and this is the sum of $B(\mathbf{v},\cdot)$ and the linear part of $f$, where $B$ is the bilinear form associated with the quadratic part of $f$. Square terms in $f$ thus contribute to its values but not to its differential.

\begin{lemma}\label{lem:quadratic}
Let $V$ be a vector space of dimension $m$ over $\mathbb{F}_2$, let $t\geqslant 1$, and let $f_1,\dots,f_t$ be polynomials of degree at most $2$ on $V$. For $\mathbf{b}\in\mathbb{F}_2^t$ write $f_{\mathbf{b}}=b_1f_1+\dots+b_tf_t$, and let $B_{\mathbf{b}}$ be the bilinear form associated with the quadratic part of $f_{\mathbf{b}}$. Write $R_{\mathbf{b}}$ for the rank of $B_{\mathbf{b}}$, and suppose either that $R_{\mathbf{b}}\geqslant 4$ for every non-zero $\mathbf{b}$ and $R_{\mathbf{b}}\geqslant 2t+4$ for all but at most one non-zero $\mathbf{b}$, or that
\begin{equation}\label{eq:quadalt}
\sum_{\mathbf{b}\ne\mathbf{0}}\bigl( 2^{-R_{\mathbf{b}}/2}+2^{t-R_{\mathbf{b}}}\bigr) <1 .
\end{equation}
Then $f_1,\dots,f_t$ have a common zero in $V$ at which their differentials are linearly independent.
\end{lemma}

\begin{proof}
For $a\in\mathbb{F}_2$ write $e(a)=(-1)^a$. Let $\mathbf{b}\ne\mathbf{0}$. Since
\[
f_{\mathbf{b}}(\mathbf{v}+\mathbf{h})-f_{\mathbf{b}}(\mathbf{v})=f_{\mathbf{b}}(\mathbf{h})-f_{\mathbf{b}}(\mathbf{0})+B_{\mathbf{b}}(\mathbf{v},\mathbf{h}),
\]
on substituting $\mathbf{v}+\mathbf{h}$ for $\mathbf{v}$ we find that
\[
\Bigl| \sum_{\mathbf{v}\in V}e(f_{\mathbf{b}}(\mathbf{v}))\Bigr|^2\leqslant \sum_{\mathbf{h}\in V}\Bigl| \sum_{\mathbf{v}\in V}e\bigl( B_{\mathbf{b}}(\mathbf{v},\mathbf{h})\bigr) \Bigr| =2^{2m-\mathrm{rank}\,B_{\mathbf{b}}},
\]
because the inner sum vanishes unless $\mathbf{h}$ lies in the radical of $B_{\mathbf{b}}$. The same argument applies on any affine subspace of $V$, with $B_{\mathbf{b}}$ replaced by its restriction to the corresponding linear subspace.

If the differentials of $f_1,\dots,f_t$ are linearly dependent at a point $\mathbf{v}$, then the differential of $f_{\mathbf{b}}$ vanishes at $\mathbf{v}$ for some non-zero $\mathbf{b}$. For fixed $\mathbf{b}$ the points $\mathbf{v}$ in question form a set $\mathcal{A}_{\mathbf{b}}$ that is either empty or an affine subspace of dimension $m-R_{\mathbf{b}}$, since this differential is the sum of $B_{\mathbf{b}}(\mathbf{v},\cdot)$ and the linear part of $f_{\mathbf{b}}$. Suppose first that \eqref{eq:quadalt} holds. By orthogonality and the bound just established, the polynomials $f_1,\dots,f_t$ have at least
\[
2^{m-t}\Bigl( 1-\sum_{\mathbf{b}\ne\mathbf{0}}2^{-R_{\mathbf{b}}/2}\Bigr)
\]
common zeros, and at most $\sum_{\mathbf{b}\ne\mathbf{0}}2^{m-R_{\mathbf{b}}}$ of them lie in the union of the sets $\mathcal{A}_{\mathbf{b}}$. In view of \eqref{eq:quadalt}, there is a common zero outside this union, as required. We suppose from now on that the first hypothesis holds.

Choose a non-zero vector $\mathbf{b}_0$ as follows. If there is a non-zero vector $\mathbf{b}$ for which $B_{\mathbf{b}}$ has rank smaller than $2t+4$, then we take $\mathbf{b}_0$ to be this vector, and otherwise we take $\mathbf{b}_0$ arbitrarily. Put $s=2t+4$, so that $R_{\mathbf{b}_0}\geqslant 4$ and $B_{\mathbf{b}}$ has rank at least $s$ when $\mathbf{b}\notin\{\mathbf{0},\mathbf{b}_0\}$. By orthogonality, the number $Z$ of common zeros of $f_1,\dots,f_t$ satisfies
\[
Z\geqslant 2^{m-t}\bigl( 1-2^{-R_{\mathbf{b}_0}/2}-(2^t-2)2^{-s/2}\bigr) .
\]

When $\mathbf{b}\notin\{\mathbf{0},\mathbf{b}_0\}$ we have $\#\mathcal{A}_{\mathbf{b}}\leqslant 2^{m-s}$. We count the common zeros in $\mathcal{A}=\mathcal{A}_{\mathbf{b}_0}$, supposing that this set is non-empty. Choose vectors $\mathbf{b}_1,\dots,\mathbf{b}_{t-1}$ that together with $\mathbf{b}_0$ form a basis of $\mathbb{F}_2^t$. A common zero of $f_1,\dots,f_t$ is a common zero of $f_{\mathbf{b}_1},\dots,f_{\mathbf{b}_{t-1}}$. For a non-zero vector $\mathbf{c}\in\mathbb{F}_2^{t-1}$ the polynomial $c_1f_{\mathbf{b}_1}+\dots+c_{t-1}f_{\mathbf{b}_{t-1}}$ is $f_{\mathbf{b}}$ for a vector $\mathbf{b}\notin\{\mathbf{0},\mathbf{b}_0\}$, and the restriction of $B_{\mathbf{b}}$ to the linear subspace underlying $\mathcal{A}$, which has codimension $R_{\mathbf{b}_0}$, has rank at least $s-2R_{\mathbf{b}_0}$. The sum of $e(f_{\mathbf{b}}(\mathbf{v}))$ over $\mathbf{v}\in\mathcal{A}$ therefore has absolute value at most $2^{m-s/2}$, and this bound holds trivially when $s<2R_{\mathbf{b}_0}$. By orthogonality on $\mathcal{A}$, the number of common zeros in $\mathcal{A}$ is at most
\[
2^{1-t}\bigl( 2^{m-R_{\mathbf{b}_0}}+(2^{t-1}-1)2^{m-s/2}\bigr) .
\]
Hence the number of common zeros at which the differentials are linearly independent is at least $2^{m-t}\Delta$, where
\[
\Delta=1-2^{-R_{\mathbf{b}_0}/2}-2^{1-R_{\mathbf{b}_0}}-2(2^t-2)2^{-s/2}-2^t(2^t-2)2^{-s}.
\]
Since $R_{\mathbf{b}_0}\geqslant 4$ and $s=2t+4$, we have
\[
\Delta>1-\tfrac14-\tfrac18-\tfrac12-\tfrac1{16}=\tfrac1{16}.
\]
This completes the proof of the lemma.
\end{proof}

\begin{lemma}\label{lem:hensel}
Let $\mathbf{C}=(C_1,\dots,C_r)$ be a system of cubic forms in $N$ variables with coefficients in $\mathbb{Z}_2$. Suppose that $\mathbf{x}\in\mathbb{Z}_2^N$ has non-zero reduction $\overline{\mathbf{x}}$ modulo $2$, and that $C_j(\mathbf{x})\equiv 0$ modulo $4$ for $1\leqslant j\leqslant r$. Let $J$ be the Jacobian matrix of $\overline{\mathbf{C}}$ at $\overline{\mathbf{x}}$, let $Y\subseteq\mathbb{F}_2^N$ be its kernel, and let $\mathcal{D}$ be the space of vectors $\mathbf{a}\in\mathbb{F}_2^r$ with $\mathbf{a}J=\mathbf{0}$, which has dimension $d$, say. For non-zero $\mathbf{a}\in\mathcal{D}$ let $\rho(\mathbf{a})$ be the rank of the restriction to $Y$ of the bilinear form with matrix $H_{\mathbf{a}\cdot\overline{\mathbf{C}}}(\overline{\mathbf{x}})$. Suppose either that $\rho(\mathbf{a})\geqslant 4$ for every non-zero $\mathbf{a}\in\mathcal{D}$ and $\rho(\mathbf{a})\geqslant 2d+4$ for all but at most one non-zero $\mathbf{a}\in\mathcal{D}$, or that
\[
\sum_{\mathbf{a}\in\mathcal{D}\setminus\{\mathbf{0}\}}\bigl( 2^{-\rho(\mathbf{a})/2}+2^{d-\rho(\mathbf{a})}\bigr) <1 .
\]
Then $\mathbf{C}$ has a non-singular zero over $\mathbb{Q}_2$ that is congruent to $\mathbf{x}$ modulo $2$.
\end{lemma}

\begin{proof}
On replacing $\mathbf{C}$ by $A\mathbf{C}$ for a suitable matrix $A\in\mathrm{GL}_r(\mathbb{Z}_2)$, which affects neither the hypotheses nor the conclusion, we may suppose that $\mathcal{D}$ is spanned by the first $d$ unit vectors. Then $\nabla\overline{C}_k(\overline{\mathbf{x}})=\mathbf{0}$ for $k\leqslant d$, while the vectors $\nabla\overline{C}_l(\overline{\mathbf{x}})$ with $d<l\leqslant r$ are linearly independent and have common kernel $Y$. For $k\leqslant d$ we write $\nabla C_k(\mathbf{x})=2\mathbf{g}_k$ and $C_k(\mathbf{x})=4c_k$, with $\mathbf{g}_k\in\mathbb{Z}_2^N$ and $c_k\in\mathbb{Z}_2$. Consider the polynomials
\begin{align*}
G_k(\mathbf{y})&=\tfrac14C_k(\mathbf{x}+2\mathbf{y})\quad (1\leqslant k\leqslant d),\\
G_l(\mathbf{y})&=\tfrac12C_l(\mathbf{x}+2\mathbf{y})\quad (d<l\leqslant r).
\end{align*}
By \eqref{eq:taylor} with $\mathbf{h}=2\mathbf{y}$, these polynomials have coefficients in $\mathbb{Z}_2$, and their reductions modulo $2$ are given by
\begin{align*}
\overline{G}_k(\mathbf{y})&=\overline{c}_k+\overline{\mathbf{g}}_k\cdot\mathbf{y}+\nabla\overline{C}_k(\mathbf{y})\cdot\overline{\mathbf{x}}\quad (1\leqslant k\leqslant d),\\
\overline{G}_l(\mathbf{y})&=\nabla\overline{C}_l(\overline{\mathbf{x}})\cdot\mathbf{y}\quad (d<l\leqslant r).
\end{align*}
If $d=0$ then $\mathbf{y}=\mathbf{0}$ is a zero of $\overline{\mathbf{G}}$ at which its Jacobian matrix has rank $r$. If $d\geqslant 1$, then for $\mathbf{b}\in\mathbb{F}_2^d$ the quadratic part of $b_1\overline{G}_1+\dots+b_d\overline{G}_d$ has associated bilinear form with matrix $H_{\mathbf{a}\cdot\overline{\mathbf{C}}}(\overline{\mathbf{x}})$, where $\mathbf{a}=(b_1,\dots,b_d,0,\dots,0)$. By hypothesis, Lemma~\ref{lem:quadratic} applies on $Y$ to the restrictions of $\overline{G}_1,\dots,\overline{G}_d$, and it provides a point $\overline{\mathbf{y}}\in Y$ at which these restrictions vanish and have linearly independent differentials. Since $Y$ is the common kernel of the linearly independent forms $\overline{G}_l$ with $l>d$, the Jacobian matrix of $\overline{\mathbf{G}}$ at $\overline{\mathbf{y}}$ has rank $r$. In either case, Hensel's lemma, in the form which lifts a zero modulo $2$ of $r$ polynomials over $\mathbb{Z}_2$ at which their Jacobian matrix has rank $r$ modulo $2$, provides a vector $\mathbf{y}\in\mathbb{Z}_2^N$ with $\mathbf{G}(\mathbf{y})=\mathbf{0}$ at which the Jacobian matrix of $\mathbf{G}$ has rank $r$. The point $\mathbf{X}=\mathbf{x}+2\mathbf{y}$ is then a zero of $\mathbf{C}$ that is congruent to $\mathbf{x}$ modulo $2$, so that $\mathbf{X}\ne\mathbf{0}$. The Jacobian matrix of $\mathbf{C}$ at $\mathbf{X}$ is obtained from that of $\mathbf{G}$ at $\mathbf{y}$ by multiplying its first $d$ rows by $2$, and so it has rank $r$.
\end{proof}

\subsection{A weighted count of singular points}

In this subsection we write $V=\mathbb{F}_2^N$, and we consider a system $\mathbf{C}=(C_1,\dots,C_t)$ of cubic forms on $V$ with coefficients in $\mathbb{F}_2$. We write $h(\mathbf{C})$ for the least codimension of a linear subspace of $V$ on which all of the forms $C_i$ vanish identically, and $\mathcal{S}(\mathbf{C})$ for the set of points $\mathbf{x}\in V$ with $\nabla C_i(\mathbf{x})=\mathbf{0}$ for $1\leqslant i\leqslant t$. For $\mathbf{x}\in V$ let $R_i(\mathbf{x})$ be the rank of $H_{C_i}(\mathbf{x})$, which is even, since this matrix is alternating. We define weights $w(j)$ for even integers $j\geqslant 0$ by
\[
w(0)=1\quad\text{and}\quad w(j)=2^{1-2j}\quad(j>0),
\]
and we note that $w$ is decreasing.

\begin{lemma}\label{lem:wcount}
For every such system one has
\[
W(\mathbf{C}):=\sum_{\mathbf{x}\in\mathcal{S}(\mathbf{C})}\prod_{i=1}^tw(R_i(\mathbf{x}))\leqslant 2^{N-h(\mathbf{C})}.
\]
\end{lemma}

\begin{proof}
We proceed by induction on $N$. Suppose first that all of the Hessian matrices $H_{C_i}$ vanish identically, which includes the case $N=0$. A monomial $x_jx_kx_l$ with distinct indices contributes $x_l$ to the entry of a Hessian matrix in position $(j,k)$, and so each form $C_i$ is of diagonal type, in the sense of \S\ref{sec:two}, and may be written as $\sum_{j,k}\lambda_{ijk}x_jx_k^2$ with coefficients $\lambda_{ijk}\in\mathbb{F}_2$. Then
\[
\frac{\partial C_i}{\partial x_j}=\sum_k\lambda_{ijk}x_k^2=\mu_{ij}(\mathbf{x})^2,\quad\text{where}\quad \mu_{ij}(\mathbf{x})=\sum_k\lambda_{ijk}x_k .
\]
Thus $\mathcal{S}(\mathbf{C})$ is the subspace $Z$ of $V$ on which the linear forms $\mu_{ij}$ vanish. These linear forms vanish identically on $Z$, and hence so do the partial derivatives of every form $C_i$, and Euler's identity $C_i=\mathbf{x}\cdot\nabla C_i(\mathbf{x})$ shows that every form $C_i$ vanishes identically on $Z$. Thus $h(\mathbf{C})$ does not exceed the codimension of $Z$, and since all the weights are equal to $1$ we obtain $W(\mathbf{C})=\#Z\leqslant 2^{N-h(\mathbf{C})}$.

Suppose next that some Hessian matrix does not vanish identically, say $H=H_{C_1}$. Its entries are linear forms, and so $H(\mathbf{y})\ne 0$ for some $\mathbf{y}\in V$. For $\mathbf{y}\in V$ let $K_{\mathbf{y}}$ be the kernel of $H(\mathbf{y})$. By the symmetry of $T_{C_1}$, a vector $\mathbf{x}$ lies in $K_{\mathbf{y}}$ precisely when $\mathbf{y}$ lies in $K_{\mathbf{x}}$. Moreover, Euler's identity gives $H(\mathbf{x})\mathbf{x}=2\nabla C_1(\mathbf{x})=\mathbf{0}$, so that $\mathbf{x}\in K_{\mathbf{x}}$ for every $\mathbf{x}$.

Fix $\mathbf{x}\in\mathcal{S}(\mathbf{C})$, put $j=R_1(\mathbf{x})$, and for $\mathbf{y}\in K_{\mathbf{x}}$ let $b_{\mathbf{y}}$ be the rank of the restriction of the bilinear form with matrix $H(\mathbf{x})$ to $K_{\mathbf{y}}$. We claim that
\begin{equation}\label{eq:bpair}
b_{\mathbf{y}}+b_{\mathbf{y}+\mathbf{x}}\leqslant j .
\end{equation}
Indeed, the matrix $H$ depends linearly on its argument, so that $H(\mathbf{x})=H(\mathbf{y})+H(\mathbf{y}+\mathbf{x})$. Hence, for $\mathbf{u}\in K_{\mathbf{y}}$ and $\mathbf{v}\in K_{\mathbf{y}+\mathbf{x}}$ we have $\mathbf{u}^TH(\mathbf{x})\mathbf{v}=0$. The pullback of the bilinear form with matrix $H(\mathbf{x})$ to the external direct sum of $K_{\mathbf{y}}$ and $K_{\mathbf{y}+\mathbf{x}}$, by means of the addition map, is therefore block diagonal, with blocks of ranks $b_{\mathbf{y}}$ and $b_{\mathbf{y}+\mathbf{x}}$. Its rank is at most $j$, and \eqref{eq:bpair} follows.

We now show that
\begin{equation}\label{eq:wavg}
\mathbb{E}_{\mathbf{y}\in K_{\mathbf{x}}}w(b_{\mathbf{y}})\geqslant 2^jw(j).
\end{equation}
If $j=0$ then all the numbers $b_{\mathbf{y}}$ vanish, and \eqref{eq:wavg} is clear. If $j>0$ then $\mathbf{x}\ne\mathbf{0}$, and we pair $\mathbf{y}$ with $\mathbf{y}+\mathbf{x}$, which also lies in $K_{\mathbf{x}}$. If both $b_{\mathbf{y}}$ and $b_{\mathbf{y}+\mathbf{x}}$ are positive, then by the inequality between arithmetic and geometric means and by \eqref{eq:bpair}, the mean of their weights is at least $2^{1-b_{\mathbf{y}}-b_{\mathbf{y}+\mathbf{x}}}\geqslant 2^{1-j}$. If one of them is zero, then the mean is at least $\frac12$, which is at least $2^{1-j}$ since $j\geqslant 2$. In either case the mean is at least $2^{1-j}=2^jw(j)$, and \eqref{eq:wavg} follows.

For each $\mathbf{y}\in V$ consider the restriction $\mathbf{C}|_{K_{\mathbf{y}}}$ of the system to $K_{\mathbf{y}}$. Every point of $\mathcal{S}(\mathbf{C})\cap K_{\mathbf{y}}$ lies in $\mathcal{S}(\mathbf{C}|_{K_{\mathbf{y}}})$. At such a point $\mathbf{x}$ the Hessian matrix of the restriction of $C_1$ has rank $b_{\mathbf{y}}$, and for $i>1$ the rank of the Hessian matrix of the restriction of $C_i$ does not exceed $R_i(\mathbf{x})$. Since $w$ is decreasing, on interchanging the order of summation and recalling that $\mathbf{x}$ lies in $K_{\mathbf{y}}$ precisely when $\mathbf{y}$ lies in $K_{\mathbf{x}}$, we obtain
\[
\mathbb{E}_{\mathbf{y}\in V}W(\mathbf{C}|_{K_{\mathbf{y}}})\geqslant\sum_{\mathbf{x}\in\mathcal{S}(\mathbf{C})}\Pr_{\mathbf{y}\in V}\bigl( \mathbf{y}\in K_{\mathbf{x}}\bigr) \,\mathbb{E}_{\mathbf{y}\in K_{\mathbf{x}}}w(b_{\mathbf{y}})\prod_{i=2}^tw(R_i(\mathbf{x})).
\]
Here the probability is $\#K_{\mathbf{x}}/\#V=2^{-R_1(\mathbf{x})}$, since $K_{\mathbf{x}}$ is the kernel of $H(\mathbf{x})$, a matrix of rank $R_1(\mathbf{x})$, and so \eqref{eq:wavg} shows that the right hand side is at least $W(\mathbf{C})$. On the other hand, when $K_{\mathbf{y}}=V$ the summand on the left hand side is $W(\mathbf{C})$. When $K_{\mathbf{y}}$ is a proper subspace of codimension $c$, the inductive hypothesis and the inequality $h(\mathbf{C}|_{K_{\mathbf{y}}})\geqslant h(\mathbf{C})-c$ show that the summand is at most $2^{N-h(\mathbf{C})}$. Writing $\pi$ for the proportion of vectors $\mathbf{y}$ with $K_{\mathbf{y}}\ne V$, which is positive, we conclude that
\[
W(\mathbf{C})\leqslant(1-\pi)W(\mathbf{C})+\pi\,2^{N-h(\mathbf{C})},
\]
and the lemma follows.
\end{proof}

In particular, if $C$ is a single cubic form and at least $2^{N-e}$ points of $\mathcal{S}(C)$ have Hessian rank at most $\rho$, where $\rho\geqslant 2$ is even, then $h(C)\leqslant e+2\rho-1$. Lemma~\ref{lem:wcount} is a statement over $\mathbb{F}_2$ itself, and no passage to the algebraic closure is involved. The product of weights allows the density of a set of common singular points of several forms to be paid for only once.

\subsection{Completion of the proof}

\begin{proposition}\label{prop:two}
Let $\mathbf{C}$ be a system of $r$ cubic forms in $N$ variables with coefficients in $\mathbb{Z}_2$, and for non-zero vectors $\mathbf{a}\in\mathbb{F}_2^r$ write $C_{\mathbf{a}}=\mathbf{a}\cdot\overline{\mathbf{C}}$. Let $\eta$ be a real number. Suppose that $h_{\mathbb{F}_2}(C_{\mathbf{a}})\geqslant\eta$ for every non-zero $\mathbf{a}$, and, when $r\geqslant 2$, that no two distinct forms $C_{\mathbf{a}}$ and $C_{\mathbf{a}'}$ vanish identically on a common linear subspace of $\mathbb{F}_2^N$ of codimension smaller than $2\eta$. Then $\mathbf{C}$ has a non-singular zero over $\mathbb{Q}_2$ provided that $\eta>10r$.
\end{proposition}

\begin{proof}
For non-zero $\mathbf{a}\in\mathbb{F}_2^r$ and $\boldsymbol{\xi}\in\mathbb{F}_2^N$ let $R_{\mathbf{a}}(\boldsymbol{\xi})$ be the rank of $H_{C_{\mathbf{a}}}(\boldsymbol{\xi})$. Let $h_1$ be the least of the numbers $h_{\mathbb{F}_2}(C_{\mathbf{a}})$, and when $r\geqslant 2$ let $h_2$ be the least codimension of a subspace of $\mathbb{F}_2^N$ on which two distinct forms $C_{\mathbf{a}}$ and $C_{\mathbf{a}'}$ both vanish identically. By hypothesis, we have $h_1\geqslant 10r+1$, and $h_2\geqslant 20r+1$ when $r\geqslant 2$. Let the sets $\mathcal{A}$ and $\mathcal{A}_M$ and the integers $M$ and $k$ be as in Lemma~\ref{lem:mod4}, and put $L=2^{N-8r+3M}$, so that $\#\mathcal{A}_M\geqslant 2(1-2^{-k})L\geqslant L$. If $M=r$, then every point of $\mathcal{A}_M$ is non-zero, since the Jacobian matrix of $\overline{\mathbf{C}}$ vanishes at the origin, and Lemma~\ref{lem:hensel} applies with $d=0$ to a zero modulo $4$ lying above such a point. We may therefore suppose that $M\leqslant r-1$, and we put $d=r-M$. It suffices to find a non-zero point $\boldsymbol{\xi}\in\mathcal{A}_M$ at which one of the hypotheses of Lemma~\ref{lem:hensel} holds, since these hypotheses depend only on the reduction of $\mathbf{x}$, and Lemma~\ref{lem:hensel} then applies to every vector $\mathbf{x}\in\mathbb{Z}_2^N$ with reduction $\boldsymbol{\xi}$ and with $\mathbf{C}(\mathbf{x})\equiv\mathbf{0}$ modulo $4$.

For an even integer $\rho\geqslant 2$ let $\mathcal{E}_1(\rho)$ be the set of points $\boldsymbol{\xi}$ for which there is a non-zero vector $\mathbf{a}$ with $\nabla C_{\mathbf{a}}(\boldsymbol{\xi})=\mathbf{0}$ and $R_{\mathbf{a}}(\boldsymbol{\xi})\leqslant\rho$, and let $\mathcal{E}_2(\rho)$ be the set of points $\boldsymbol{\xi}$ for which there are two distinct non-zero vectors $\mathbf{a}$ and $\mathbf{a}'$ with
\[
\nabla C_{\mathbf{a}}(\boldsymbol{\xi})=\nabla C_{\mathbf{a}'}(\boldsymbol{\xi})=\mathbf{0}\quad\text{and}\quad \max\{R_{\mathbf{a}}(\boldsymbol{\xi}),R_{\mathbf{a}'}(\boldsymbol{\xi})\}\leqslant\rho .
\]
The set $\mathcal{E}_2(\rho)$ is empty when $r=1$. Since $w$ is decreasing and $w(\rho)=2^{1-2\rho}$, Lemma~\ref{lem:wcount}, applied to each form $C_{\mathbf{a}}$ and, when $r\geqslant 2$, to each pair of forms, gives
\begin{equation}\label{eq:E12}
\#\mathcal{E}_1(\rho)<(2^r-1)2^{N-h_1+2\rho-1}\quad\text{and}\quad \#\mathcal{E}_2(\rho)<2^{2r-1}2^{N-h_2+4\rho-2},
\end{equation}
the second bound being asserted only when $r\geqslant 2$. The first bound is strict because the origin, at which the gradient and the Hessian matrix of every cubic form vanish, contributes $w(0)=1$ to the sum in Lemma~\ref{lem:wcount} for each form, which exceeds $w(\rho)$, and the second because there are fewer than $2^{2r-1}$ unordered pairs $\{\mathbf{a},\mathbf{a}'\}$. The origin lies in $\mathcal{E}_1(\rho)$.

Suppose first that $d\geqslant 2$ and $r\geqslant 3$. By \eqref{eq:E12}, we have
\[
\#\mathcal{E}_1(2M+2)<(1-2^{-r})2^{M-r+2}L\quad\text{and}\quad \#\mathcal{E}_2(2r+2)<2^{4-2r-3M}L.
\]
Since $M\leqslant r-2$, the sum of the two factors multiplying $L$ is at most $(1-2^{-r})+2^{-r}=1$ when $r\geqslant 4$, and it is $\frac{11}{16}$ when $r=3$ and $M=0$, and $\frac{29}{32}$ when $r=3$ and $M=1$. Hence there is a point $\boldsymbol{\xi}\in\mathcal{A}_M$ lying in neither $\mathcal{E}_1(2M+2)$ nor $\mathcal{E}_2(2r+2)$, so that $\boldsymbol{\xi}\ne\mathbf{0}$. Let $\mathbf{a}$ be a non-zero vector in the space $\mathcal{D}$ of Lemma~\ref{lem:hensel} at $\boldsymbol{\xi}$, which has dimension $d$. Then $\nabla C_{\mathbf{a}}(\boldsymbol{\xi})=\mathbf{a}J(\boldsymbol{\xi})=\mathbf{0}$, and since $\boldsymbol{\xi}\notin\mathcal{E}_1(2M+2)$ the even integer $R_{\mathbf{a}}(\boldsymbol{\xi})$ is at least $2M+4$. The kernel $Y$ of $J(\boldsymbol{\xi})$ has codimension $M$, and so the restriction to $Y$ of the bilinear form with matrix $H_{C_{\mathbf{a}}}(\boldsymbol{\xi})$ has rank at least $4$. Since $\boldsymbol{\xi}\notin\mathcal{E}_2(2r+2)$, all but at most one of the non-zero vectors $\mathbf{a}\in\mathcal{D}$ satisfy $R_{\mathbf{a}}(\boldsymbol{\xi})\geqslant 2r+4$, and for these the restriction has rank at least $2r+4-2M=2d+4$. Thus the first hypothesis of Lemma~\ref{lem:hensel} holds at $\boldsymbol{\xi}$.

Suppose next that $d\geqslant 2$ and $r=2$, so that $M=0$. Then at every point of $\mathcal{A}_0$ we have $d=2$ and $Y=\mathbb{F}_2^N$, so that $\rho(\mathbf{a})=R_{\mathbf{a}}(\boldsymbol{\xi})$ in Lemma~\ref{lem:hensel}. If the three numbers $R_{\mathbf{a}}(\boldsymbol{\xi})$ are at least $4$, and at most one of them is equal to $4$, then the sum in the second hypothesis of that lemma is at most
\[
\tfrac14+\tfrac14+2\bigl( \tfrac18+\tfrac1{16}\bigr) =\tfrac78 ,
\]
and so this hypothesis holds. This is the case at every point of $\mathcal{A}_0$ outside $\mathcal{E}_1(2)\cup\mathcal{E}_2(4)$, and this union contains the origin. By \eqref{eq:E12}, we have
\[
\#\mathcal{E}_1(2)+\#\mathcal{E}_2(4)<3\cdot 2^{N-18}+2^{N-24}<2^{N-16}=L,
\]
and so a point of the required kind exists.

Suppose finally that $d=1$, so that $M=r-1$. At each point $\boldsymbol{\xi}\in\mathcal{A}_M$ there is exactly one non-zero vector $\mathbf{a}(\boldsymbol{\xi})$ in the space $\mathcal{D}$ of Lemma~\ref{lem:hensel}, and so the first hypothesis of that lemma holds at $\boldsymbol{\xi}$ provided that $\rho(\mathbf{a}(\boldsymbol{\xi}))\geqslant 4$. If $k\geqslant r$, then \eqref{eq:E12} gives
\[
\#\mathcal{E}_1(2M+2)<(2^r-1)2^{N-10r+4M+2}=2(1-2^{-r})L\leqslant\#\mathcal{A}_M .
\]
Hence there is a point $\boldsymbol{\xi}\in\mathcal{A}_M$ outside $\mathcal{E}_1(2M+2)$, so that $\boldsymbol{\xi}\ne\mathbf{0}$ and $R_{\mathbf{a}(\boldsymbol{\xi})}(\boldsymbol{\xi})\geqslant 2M+4$, and since $Y$ has codimension $M$ we have $\rho(\mathbf{a}(\boldsymbol{\xi}))\geqslant 4$. This case includes the case $r=1$, in which $M=0$ and $k=1$.

Suppose, on the other hand, that $d=1$ and $k<r$, so that $r\geqslant 2$ and $M\geqslant 1$. By the proof of Lemma~\ref{lem:mod4}, the row spaces of the matrices $J(\boldsymbol{\xi})$ with $\boldsymbol{\xi}\in\mathcal{A}_M$ are determined by their vectors of Pl\"ucker coordinates, which are non-zero vectors in a space of dimension $k$, and so at most $2^k-1$ distinct row spaces occur. Let $\mathcal{R}$ be one of them, and let $Y_{\mathcal{R}}$ be the subspace of vectors $\mathbf{y}$ with $\boldsymbol{\lambda}\cdot\mathbf{y}=0$ for every $\boldsymbol{\lambda}\in\mathcal{R}$, which has codimension $M$. If $\boldsymbol{\xi}\in\mathcal{A}_M$ and $J(\boldsymbol{\xi})$ has row space $\mathcal{R}$, then $Y=Y_{\mathcal{R}}$ in Lemma~\ref{lem:hensel}, and $\boldsymbol{\xi}\in Y_{\mathcal{R}}$, since every vector in $\mathcal{R}$ has the shape $\nabla C_{\mathbf{b}}(\boldsymbol{\xi})$ for some $\mathbf{b}$, and Euler's identity gives $\nabla C_{\mathbf{b}}(\boldsymbol{\xi})\cdot\boldsymbol{\xi}=C_{\mathbf{b}}(\boldsymbol{\xi})=0$. Hence $\boldsymbol{\xi}$ is a singular point of the restriction of $C_{\mathbf{a}(\boldsymbol{\xi})}$ to $Y_{\mathcal{R}}$, and $\rho(\mathbf{a}(\boldsymbol{\xi}))$ is the rank of the Hessian matrix of this restriction at $\boldsymbol{\xi}$, with respect to coordinates on $Y_{\mathcal{R}}$. The restrictions of the forms $C_{\mathbf{a}}$ to $Y_{\mathcal{R}}$ have $h$-invariants at least $h_1-M$. By Lemma~\ref{lem:wcount}, applied to each of these restrictions on the space $Y_{\mathcal{R}}$ of dimension $N-M$, for each non-zero $\mathbf{a}$ the restriction of $C_{\mathbf{a}}$ to $Y_{\mathcal{R}}$ has at most $2^{N-h_1+3}$ singular points at which its Hessian matrix has rank at most $2$. Hence the number of points $\boldsymbol{\xi}\in\mathcal{A}_M$ with $\rho(\mathbf{a}(\boldsymbol{\xi}))\leqslant 2$ is at most
\[
(2^k-1)(2^r-1)2^{N-h_1+3}<2^{2r-1}2^{N-10r+2}=2^{N-8r+1}<L,
\]
since $k\leqslant r-1$ and $M\geqslant 1$. The origin does not lie in $\mathcal{A}_M$, since $M\geqslant 1$, and so there is a non-zero point $\boldsymbol{\xi}\in\mathcal{A}_M$ with $\rho(\mathbf{a}(\boldsymbol{\xi}))\geqslant 4$. In every case a point of the required kind exists, and the proof is complete.
\end{proof}

\begin{proof}[Proof of Theorem~\ref{thm:local}]
Let $\mathbf{G}$ be a semistable system of $r$ cubic forms in $N$ variables with coefficients in $\mathbb{Q}_p$, where $N$ satisfies the condition imposed in the theorem, and let $\mathbf{C}$ be the system supplied by Lemma~\ref{lem:reduction}. It suffices to show that $\mathbf{C}$ has a non-singular zero over $\mathbb{Q}_p$. Put $\eta=N/(3r)$. When $p=2$, Lemma~\ref{lem:reduction}, applied to the subspaces $\mathcal{U}$ of $\mathbb{F}_2^r$ of dimensions $1$ and $2$, shows that the hypotheses of Proposition~\ref{prop:two} on $h$-invariants are satisfied, since distinct non-zero vectors over $\mathbb{F}_2$ are linearly independent. We have $\eta>10r$, since $N>30r^2$, and so Proposition~\ref{prop:two} applies. When $p$ is odd, Lemma~\ref{lem:reduction} gives $h_{\mathbb{F}_p}(\mathbf{a}\cdot\overline{\mathbf{C}})\geqslant\eta$ for every non-zero $\mathbf{a}\in\mathbb{F}_p^r$, and $\eta>26r/3$ since $N>26r^2$. Proposition~\ref{prop:odd} applies.

It remains to bound $V_p(r)$. By Corollary~\ref{cor:regularise} with $K=\mathbb{Q}_p$, it suffices to show that, whenever $n$ exceeds the bound for $V_p(r)$ asserted in the theorem, every semistable system of $R$ cubic forms in $N$ variables over $\mathbb{Q}_p$ has a non-trivial zero, provided that $1\leqslant R\leqslant r$ and $N\geqslant nR/r$. When $p=2$ and $n>30r^2$ we have $N>30rR\geqslant 30R^2$, and when $p$ is odd and $n>26r^2$ we have $N>26rR\geqslant 26R^2$. In each case the first assertion of the theorem applies. The final assertion of the theorem follows, since $26r^2<30r^2$.
\end{proof}

\begin{remark}\label{rem:p23}
Some condition on the Hessian matrix is necessary in Lemma~\ref{lem:hensel}. The form $x_1^3+2x_2^3+4x_3^3$ has no non-trivial zero over $\mathbb{Q}_2$, although it vanishes modulo $4$ at the point $(0,0,1)$, at which its gradient and its Hessian matrix both vanish modulo $2$. In the opposite direction, let $C$ be the form of Example~\ref{ex:p2}, regarded as a form with integral coefficients. Its Hessian matrix at a point $(1,\mathbf{y},\mathbf{z})$ with $\mathbf{y},\mathbf{z}\in\{0,1\}^t$ has rank at least $2t$ modulo $2$. Hence, when $t\geqslant 2$, Lemma~\ref{lem:hensel} lifts each such point at which $C$ vanishes modulo $4$ to a non-singular zero over $\mathbb{Q}_2$.
\end{remark}

\begin{remark}\label{rem:constants}
The constant $30$ in Theorem~\ref{thm:local} is the product of the factor $3$ in Lemma~\ref{lem:reduction} and the factor $10$ in the condition $\eta>10r$ of Proposition~\ref{prop:two}. Up to additive constants, the proof of that proposition requires $h_1$ to exceed $9r+M$, which is the sum of the exponent $8r-3M$ in Lemma~\ref{lem:mod4}, of the loss $4M$ in the estimate \eqref{eq:E12} for $\mathcal{E}_1(2M+2)$, and of a term $r$ which accounts for the number of forms $C_{\mathbf{a}}$. Since Lemma~\ref{lem:hensel} applies directly when $M=r$, the limiting case is that in which $M=r-1$. In that case the loss $4M$ disappears when $k<r$, since the points of $\mathcal{A}_M$ then lie in at most $2^k-1$ subspaces of codimension $M$, on which Lemma~\ref{lem:wcount} can be applied. When $k\geqslant r$ the argument uses the full factor $2(1-2^{-k})$ in Lemma~\ref{lem:mod4}, with nothing to spare.
\end{remark}

\section{The proofs of Theorems~\ref{thm:cubicR3} and \ref{thm:main}}\label{sec:proofs}

For a system $\mathbf{G}$ of cubic forms and a vector $\mathbf{x}$, we write $J_{\mathbf{G}}(\mathbf{x})$ for the Jacobian matrix of $\mathbf{G}$ at $\mathbf{x}$, whose rows are the gradients $\nabla G_j(\mathbf{x})$. We begin with a lemma that supplies linear sections on which this matrix has full rank away from the origin.

\begin{lemma}\label{lem:section}
Let $\mathbf{G}$ be a system of $r$ cubic forms in $N$ variables with rational coefficients, and suppose that the integer $u=N-\dim\Sigma(\mathbf{G})$ is positive. Then there is a matrix $A$ of size $u\times N$ with rational entries which has the following property. Whenever $E$ is a field containing $\mathbb{Q}$ and $\mathbf{t}$ is a non-zero vector in $E^u$, the matrix $J_{\mathbf{G}}(\mathbf{t}A)$ has rank $r$.
\end{lemma}

\begin{proof}
The set $\Sigma=\Sigma(\mathbf{G})$ of points of $\overline{\mathbb{Q}}^N$ at which the Jacobian matrix of $\mathbf{G}$ has rank smaller than $r$ is Zariski closed, and it is stable under multiplication by scalars. Consider the pairs $(A,[\mathbf{t}])$, in which $A$ is a matrix of size $u\times N$ over $\overline{\mathbb{Q}}$ and $[\mathbf{t}]$ is a point of $\mathbb{P}^{u-1}(\overline{\mathbb{Q}})$, for which $\mathbf{t}A$ lies in $\Sigma$. For a fixed non-zero vector $\mathbf{t}$ the map $A\mapsto\mathbf{t}A$ is a linear surjection from the space of matrices onto $\overline{\mathbb{Q}}^N$, and so the matrices $A$ with $\mathbf{t}A\in\Sigma$ form a set of dimension $uN-N+\dim\Sigma$. Hence the pairs in question form a closed set of dimension at most
\[
(u-1)+uN-N+\dim\Sigma=uN-1.
\]
The projection from $\mathbb{A}^{uN}\times\mathbb{P}^{u-1}$ to the space $\mathbb{A}^{uN}$ of matrices is proper, and so the image $\mathcal{Y}$ of this closed set is Zariski closed, of dimension at most $uN-1$. Thus some non-zero polynomial in the entries of $A$ vanishes on $\mathcal{Y}$. A non-zero polynomial does not vanish at every matrix with rational entries, and so we may choose a matrix $A$ with rational entries that lies outside $\mathcal{Y}$. Then $\mathbf{t}A$ lies outside $\Sigma$ for every non-zero vector $\mathbf{t}\in\overline{\mathbb{Q}}^u$.

Now let $E$ be a field containing $\mathbb{Q}$, and suppose that $J_{\mathbf{G}}(\mathbf{t}A)$ has rank smaller than $r$ for some non-zero vector $\mathbf{t}\in E^u$. The minors of order $r$ of the matrix $J_{\mathbf{G}}(\mathbf{t}A)$ are forms in $\mathbf{t}$ with rational coefficients, and they have a common non-trivial zero in $E^u$. By the choice of $A$, these forms have no common non-trivial zero in $\overline{\mathbb{Q}}^u$. By the projective form of Hilbert's Nullstellensatz, the ideal that they generate in $\mathbb{Q}[t_1,\dots,t_u]$ therefore contains every monomial of some degree $D$. Thus at every common zero in $E^u$ each monomial of degree $D$ vanishes, so that every coordinate $t_i$ vanishes there, which is a contradiction.
\end{proof}

\subsection{The exceptional directions}

The next lemma is the point at which semistability enters our treatment of the circle method. For a cubic form $c$ we write $T_c$ for its associated trilinear form, as in \S2, and when $c$ has $N$ variables and coefficients in a field $K$ of characteristic zero we put
\[
s_K(c)=\min\bigl( 2\,\mathrm{codim}\,X+\mathrm{codim}\,Y\bigr) ,
\]
where the minimum is taken over pairs of linear subspaces $X$ and $Y$ of $K^N$ with the property that $T_c(\mathbf{x},\mathbf{y},\mathbf{y}')=0$ for all vectors $\mathbf{x}\in X$ and $\mathbf{y},\mathbf{y}'\in Y$. Taking $X=K^N$ and $Y=\{\mathbf{0}\}$ shows that $s_K(c)\leqslant N$. When $c$ has real coefficients, the complexifications of real subspaces are admissible over $\mathbb{C}$, and so $s_{\mathbb{R}}(c)\geqslant s_{\mathbb{C}}(c)$.

\begin{lemma}\label{lem:except}
Let $\mathbf{G}$ be a semistable system of $r$ cubic forms in $N$ variables with complex coefficients, and put $\eta=N/(3r)$. Let $\boldsymbol{\beta}\in\mathbb{C}^r$ be non-zero, and put $c=\boldsymbol{\beta}\cdot\mathbf{G}$. Then $\mathrm{codim}\,X+\mathrm{codim}\,Y\geqslant 2\eta$ for every pair of subspaces $X$ and $Y$ as in the definition of $s_{\mathbb{C}}(c)$, and in particular $s_{\mathbb{C}}(c)\geqslant 2\eta$. Moreover, one has $s_{\mathbb{C}}(\boldsymbol{\beta}\cdot\mathbf{G})\geqslant 3\eta$ for all points $[\boldsymbol{\beta}]\in\mathbb{P}^{r-1}(\mathbb{C})$ outside a finite set.
\end{lemma}

\begin{proof}
Let $c=\boldsymbol{\beta}\cdot\mathbf{G}$, and let $X$ and $Y$ be subspaces as in the definition of $s_{\mathbb{C}}(c)$, of codimensions $a$ and $b$. Put $P_0=X\cap Y$, let $u$ be the codimension of $X+Y$, and let $U$ be the space of linear forms vanishing on $X+Y$, so that $\dim U=u\leqslant a$, since $X+Y$ contains $X$, and $P_0$ has codimension $a+b-u$. Let $\mathbf{p}\in P_0$. For $\mathbf{v}\in X$ we have $T_c(\mathbf{v},\mathbf{p},\mathbf{p})=0$, and for $\mathbf{v}\in Y$ we have $T_c(\mathbf{p},\mathbf{p},\mathbf{v})=0$. Since $T_c(\mathbf{p},\mathbf{p},\mathbf{v})=2\nabla c(\mathbf{p})\cdot\mathbf{v}$, by Euler's identity and the symmetry of $T_c$, the linear form $\mathbf{v}\mapsto\nabla c(\mathbf{p})\cdot\mathbf{v}$ lies in $U$. In particular $3c(\mathbf{p})=\nabla c(\mathbf{p})\cdot\mathbf{p}=0$. Thus
\begin{equation}\label{eq:P0}
c(\mathbf{p})=0\quad\text{and}\quad \nabla c(\mathbf{p})\in U\qquad(\mathbf{p}\in P_0).
\end{equation}

Choose a basis $\lambda_1,\dots,\lambda_u$ of $U$, extend it by linear forms $\mu_1,\dots,\mu_{a+b-2u}$ to a basis of the space of linear forms vanishing on $P_0$, and extend further by linear forms $\nu_1,\dots,\nu_{N-a-b+u}$ to a basis of the dual space. We expand $c$ as a polynomial in these coordinates. The terms that involve none of the $\lambda_i$ and $\mu_i$ form the restriction of $c$ to $P_0$, which vanishes by \eqref{eq:P0}. Consider next the terms that are linear in the variables $\lambda_i$ and $\mu_i$ together, and write $\sum_i\mu_iq_i(\boldsymbol{\nu})$ for those among them that involve some $\mu_i$. At a point of $P_0$ the gradient of $c$ is the linear form $\sum_iq_i(\boldsymbol{\nu})\mu_i$ plus a combination of the $\lambda_i$, and so \eqref{eq:P0} shows that each quadratic form $q_i$ vanishes on $P_0$, hence identically. Consequently every monomial occurring in $c$ contains some variable $\lambda_i$, or at least two variables chosen from the $\lambda_i$ and $\mu_i$. We give weight $2$ to the variables $\lambda_i$, weight $1$ to the variables $\mu_i$ and weight $0$ to the variables $\nu_i$, and we give the weight $-2$ to $c$ in a basis of the pencil containing it and the weight $0$ to the other members of this basis. Then every monomial of $c$ has weight at least $2$. The system is semistable in these coordinates, by Lemma~\ref{lem:ss}(i), and Lemma~\ref{lem:ss}(ii) gives
\[
-\frac2r+\frac3N(2u+a+b-2u)\geqslant 0,
\]
which is to say that $a+b\geqslant 2\eta$. This is the first assertion, and since $2a+b\geqslant a+b$ it implies that $s_{\mathbb{C}}(c)\geqslant 2\eta$.

Suppose now that the set of points $[\boldsymbol{\beta}]$ with $s_{\mathbb{C}}(\boldsymbol{\beta}\cdot\mathbf{G})<3\eta$ is infinite. Then there are integers $a$ and $b$ with $2a+b<3\eta$ such that infinitely many points $[\boldsymbol{\beta}]$ admit subspaces $X$ and $Y$ as above of codimensions $a$ and $b$. The triples $([\boldsymbol{\beta}],X,Y)$ with this property form a closed subvariety of the product of $\mathbb{P}^{r-1}$ with two Grassmannians, and its image in $\mathbb{P}^{r-1}$ is closed and infinite. Hence some irreducible component $\mathcal{Z}$, which we equip with its reduced structure, has an image of positive dimension. Let $\mathcal{Z}^\circ$ be the set of non-singular points of $\mathcal{Z}$ at which $\dim(X\cap Y)$ takes its least value on $\mathcal{Z}$. Since this dimension is upper semicontinuous, the set $\mathcal{Z}^\circ$ is a non-empty Zariski open subset of $\mathcal{Z}$. By generic smoothness \cite[III, Corollary~10.7]{Har1977}, applied to the projection from $\mathcal{Z}^\circ$ to the closure of its image in $\mathbb{P}^{r-1}$, there is a point of $\mathcal{Z}^\circ$ at which the differential of this projection maps onto the tangent space of the image, which has positive dimension. Near this point $\mathcal{Z}^\circ$ is a complex manifold, and so there is a holomorphic arc $t\mapsto([\boldsymbol{\beta}(t)],X(t),Y(t))$ in $\mathcal{Z}^\circ$ through this point whose projection to $\mathbb{P}^{r-1}$ has non-zero tangent vector at $t=0$. We lift it to a holomorphic map $t\mapsto\boldsymbol{\beta}(t)$ into $\mathbb{C}^r$, so that $\boldsymbol{\beta}'(0)$ is not a multiple of $\boldsymbol{\beta}(0)$. Put $c_t=\boldsymbol{\beta}(t)\cdot\mathbf{G}$, write $c=c_0$ and $c'=\boldsymbol{\beta}'(0)\cdot\mathbf{G}$, and let $P_0$ and $U$ be defined as before for $X(0)$ and $Y(0)$.

The spaces $P_0(t)=X(t)\cap Y(t)$ have constant dimension near $t=0$. They are the kernels of the linear maps from $\mathbb{C}^N$ to the product of the quotients by $X(t)$ and by $Y(t)$, which vary holomorphically and have constant rank, and so they vary holomorphically. Choose holomorphic linear isomorphisms $\phi_t\colon P_0\to P_0(t)$ with $\phi_0$ the identity, and for $\mathbf{p}\in P_0$ write $\mathbf{p}'$ for the derivative of $\phi_t(\mathbf{p})$ at $t=0$, which depends linearly on $\mathbf{p}$. By \eqref{eq:P0}, applied for each $t$, we have $c_t(\phi_t(\mathbf{p}))=0$. On differentiating at $t=0$ we obtain
\[
c'(\mathbf{p})=-\nabla c(\mathbf{p})\cdot\mathbf{p}'\qquad(\mathbf{p}\in P_0).
\]
By \eqref{eq:P0} we may write $\nabla c(\mathbf{p})=\sum_ig_i(\mathbf{p})\lambda_i$ with quadratic forms $g_i$ on $P_0$, and so the restriction of $c'$ to $P_0$ lies in the ideal generated by the linear forms $\theta_i(\mathbf{p})=\lambda_i(\mathbf{p}')$ on $P_0$, where $1\leqslant i\leqslant u$. Choose a maximal linearly independent subset of these linear forms, and extend its members to linear forms on $\mathbb{C}^N$. Together with the forms $\lambda_i$ and $\mu_i$ they are linearly independent, and we choose the variables $\nu_i$ so that they include these extensions. We give the extensions weight $1$, and we keep the previous weights of the other variables. We give the weights $-2$ and $-1$ to the linearly independent forms $c$ and $c'$ in a basis of the pencil containing both, and the weight $0$ to the other members of this basis. Every monomial of $c$ still has weight at least $2$. A monomial of $c'$ that contains some $\lambda_i$ or $\mu_i$ has weight at least $1$, and the remaining monomials of $c'$ constitute its restriction to $P_0$, which lies in the ideal generated by the extensions. Thus every monomial of $c'$ has weight at least $1$. Lemma~\ref{lem:ss}(ii) now gives
\[
-\frac3r+\frac3N(a+b+u_1)\geqslant 0,
\]
where $u_1\leqslant u$ is the number of these extensions. Hence $3\eta\leqslant a+b+u\leqslant 2a+b$. This contradicts the choice of $a$ and $b$, and the lemma follows.
\end{proof}

\subsection{An integral over the Hessian matrix}

For a real matrix $A$ and a natural number $i$ we write $\sigma_i(A)$ for the $i$-th largest singular value of $A$, and we use the Euclidean norm on vectors and the operator norm on matrices. When $A$ is symmetric, its singular values are the absolute values of its eigenvalues. We recall two consequences of the minimax characterisation of singular values. For real matrices $A$ and $A'$ of the same size one has
\begin{equation}\label{eq:weylpert}
|\sigma_i(A)-\sigma_i(A')|\leqslant\|A-A'\|,
\end{equation}
and for square matrices $A$ and $P$ of the same size one has
\begin{equation}\label{eq:sandwich}
\sigma_i(PAP^T)\leqslant\|P\|^2\sigma_i(A).
\end{equation}
The following lemma is modelled on the successive coverings in the work of Rydin Myerson \cite[Lemma~4.1]{RM2019}, who treats smooth complete intersections. We give the details, since our hypothesis is a lower bound for the quantity $s_{\mathbb{R}}(c)$, and since we require the exponent $\frac12$ in \eqref{eq:hessint}.

\begin{lemma}\label{lem:hessint}
Let $\mathscr{C}$ be a compact set of real cubic forms in $N$ variables, and let $s$ be a positive real number with $s_{\mathbb{R}}(c)\geqslant s$ for every $c\in\mathscr{C}$. Let $\mathfrak{D}$ be a bounded box in $\mathbb{R}^N$. Then, uniformly for $c\in\mathscr{C}$ and $Q\geqslant 1$, one has
\begin{equation}\label{eq:hessint}
\int_{\mathfrak{D}}\prod_{i=1}^N\bigl( 1+Q\sigma_i(H_c(\mathbf{x}))\bigr)^{-1/2}\,\mathrm{d}\mathbf{x}\ll Q^{-s/2}(\log 2Q)^N .
\end{equation}
\end{lemma}

\begin{proof}
All implied constants in this proof depend at most on the dimension $N$, the number $s$, the set $\mathscr{C}$ and the box $\mathfrak{D}$. We have $s\leqslant N$, since $s_{\mathbb{R}}(c)\leqslant N$. The map $\mathbf{x}\mapsto H_c(\mathbf{x})$ is linear, and by compactness there is a number $\Lambda\geqslant 1$ with $\|H_c(\mathbf{x})\|\leqslant\Lambda\|\mathbf{x}\|$ for every $c\in\mathscr{C}$ and every $\mathbf{x}$. We fix a power $E_0\geqslant 1$ of $2$ with $E_0\geqslant\|H_c(\mathbf{x})\|$ for all $c\in\mathscr{C}$ and $\mathbf{x}\in\mathfrak{D}$, and we write $\sigma_i(\mathbf{x})$ for $\sigma_i(H_c(\mathbf{x}))$.

We begin with a lower bound for ranks. For $0\leqslant k\leqslant N$ put $m_k=\max\{0,\lceil(s-k)/2\rceil\}$. If $m_k=0$ then $k\geqslant s$, and so in all cases
\begin{equation}\label{eq:mk}
m_k+\frac k2\geqslant\frac s2\qquad(0\leqslant k\leqslant N).
\end{equation}
Let $Y$ be a linear subspace of $\mathbb{R}^N$ of codimension $k$, fix an orthonormal basis of $Y$, and let $L_Y$ be the linear map that sends $\mathbf{x}$ to the matrix, with respect to this basis, of the restriction to $Y\times Y$ of the bilinear form with matrix $H_c(\mathbf{x})$. Since $\mathbf{y}^TH_c(\mathbf{x})\mathbf{y}'=T_c(\mathbf{x},\mathbf{y},\mathbf{y}')$, the kernel $X$ of $L_Y$ satisfies $T_c(X,Y,Y)=0$, and so $2\,\mathrm{codim}\,X+k\geqslant s$. Hence the rank of $L_Y$ is at least $m_k$. We measure matrices in the image of $L_Y$ by the Frobenius norm. The $m_k$-th singular value of $L_Y$ with respect to these norms does not depend on the choice of the orthonormal basis of $Y$, and it is a continuous function of $c$ and $Y$. By the compactness of $\mathscr{C}$ and of the Grassmannians, there is therefore a number $\lambda\in(0,1]$ with the following property. Whenever $m_k>0$, there is a linear subspace $\Pi$ of $\mathbb{R}^N$ of dimension $m_k$, spanned by right singular vectors of $L_Y$, such that $\|L_Y(\mathbf{v})\|\geqslant\lambda\|\mathbf{v}\|$ for $\mathbf{v}\in\Pi$. Here the norm on the left is the operator norm, and we used the fact that it is at least $N^{-1/2}$ times the Frobenius norm. Writing $\mathbf{v}_\Pi$ for the orthogonal projection of a vector $\mathbf{v}$ onto $\Pi$, and noting that $\|L_Y(\mathbf{v})\|\leqslant\Lambda\|\mathbf{v}\|$, we deduce that
\begin{equation}\label{eq:Pi}
\|L_Y(\mathbf{v})\|\geqslant\lambda\|\mathbf{v}_\Pi\|-\Lambda\|\mathbf{v}-\mathbf{v}_\Pi\|\qquad(\mathbf{v}\in\mathbb{R}^N).
\end{equation}

We next decompose $\mathfrak{D}$. For $\mathbf{x}\in\mathfrak{D}$ and $1\leqslant i\leqslant N$ put $E_i(\mathbf{x})=\max\{Q^{-1},\sigma_i(\mathbf{x})\}$. For a vector $\mathbf{E}=(E_1,\dots,E_N)$ whose entries are powers of $2$, let $\mathfrak{D}(\mathbf{E})$ be the set of points $\mathbf{x}\in\mathfrak{D}$ with $E_i\leqslant E_i(\mathbf{x})<2E_i$ for $1\leqslant i\leqslant N$. These sets partition $\mathfrak{D}$, and since $Q^{-1}\leqslant E_i(\mathbf{x})\leqslant E_0$, only $O((\log 2Q)^N)$ of them are non-empty. Fix a vector $\mathbf{E}$ for which $\mathfrak{D}(\mathbf{E})$ is non-empty, and put $E_{N+1}=Q^{-1}$. Since the numbers $\sigma_i(\mathbf{x})$ decrease with $i$, we have
\begin{equation}\label{eq:Eratio}
E_{k+1}\leqslant 2E_k\qquad(0\leqslant k\leqslant N).
\end{equation}
On $\mathfrak{D}(\mathbf{E})$ the integrand in \eqref{eq:hessint} is at most $\prod_i(QE_i)^{-1/2}$.

Let $\zeta_1\in(0,1)$ be a number, depending only on the numbers $N,\lambda,\Lambda$, which is sufficiently small for the purposes of the next paragraph. We record a simple covering property. When $0\leqslant k\leqslant N$, a subset of $\mathfrak{D}(\mathbf{E})$ that lies in a cube of side $\ell$ can be covered by
\[
O\bigl( (1+\ell/E_{k+1})^N\bigr)
\]
balls of radius $\zeta_1E_{k+1}$ centred at points of the subset. Indeed, we may divide the cube into cubes of side $\zeta_1E_{k+1}/\sqrt N$, choose a point of the subset in each of them that meets the subset, and take the ball of radius $\zeta_1E_{k+1}$ about that point.

We claim that, for $0\leqslant k\leqslant N$, the intersection of $\mathfrak{D}(\mathbf{E})$ with a ball $\mathfrak{b}$ of radius $\zeta_1E_k$ centred at a point $\mathbf{z}$ of $\mathfrak{D}(\mathbf{E})$ can be covered by
\begin{equation}\label{eq:cover}
O\bigl( (E_k/E_{k+1})^{N-m_k}\bigr)
\end{equation}
balls of radius $\zeta_1E_{k+1}$ centred at points of $\mathfrak{D}(\mathbf{E})$. When $m_k=0$, or when $k\geqslant 1$ and $E_k\leqslant 16E_{k+1}$, this follows from the covering property and \eqref{eq:Eratio}. Suppose then that $m_k>0$, and that either $k=0$ or $E_k>16E_{k+1}$. When $k=0$ we put $Y=\mathbb{R}^N$ and $H^\sharp(\mathbf{x})=H_c(\mathbf{x})=L_Y(\mathbf{x})$, and we note that $\|H^\sharp(\mathbf{x})\|=\sigma_1(\mathbf{x})<2E_1$ for $\mathbf{x}\in\mathfrak{D}(\mathbf{E})$. When $k\geqslant 1$ we have $E_k>Q^{-1}$, and hence $\sigma_k(\mathbf{x})\geqslant E_k$ for $\mathbf{x}\in\mathfrak{D}(\mathbf{E})$. In this case we let $Y$ be the span of eigenvectors of $H_c(\mathbf{z})$ belonging to its $N-k$ eigenvalues of smallest absolute value, and we write
\[
H_c(\mathbf{x})=\begin{pmatrix}H_{11}(\mathbf{x})&H_{12}(\mathbf{x})\\ H_{12}(\mathbf{x})^T&H_{22}(\mathbf{x})\end{pmatrix}
\]
with respect to the decomposition $\mathbb{R}^N=Y^\perp\oplus Y$, using an orthonormal basis of $Y$ in the definition of $L_Y$, so that $H_{22}(\mathbf{x})=L_Y(\mathbf{x})$. Then $H_{12}(\mathbf{z})=0$, and the eigenvalues of $H_{11}(\mathbf{z})$ have absolute value at least $\sigma_k(\mathbf{z})\geqslant E_k$. Suppose that $\zeta_1\Lambda\leqslant\frac14$. For $\mathbf{x}\in\mathfrak{b}$ we have $\|H_c(\mathbf{x})-H_c(\mathbf{z})\|\leqslant\frac14E_k$, whence
\begin{equation}\label{eq:blocks}
\|H_{11}(\mathbf{x})^{-1}\|\leqslant\frac{4}{3E_k}\quad\text{and}\quad\|H_{12}(\mathbf{x})\|\leqslant\Lambda\zeta_1E_k\qquad(\mathbf{x}\in\mathfrak{b}).
\end{equation}
We put
\[
H^\sharp(\mathbf{x})=H_{22}(\mathbf{x})-H_{12}(\mathbf{x})^TH_{11}(\mathbf{x})^{-1}H_{12}(\mathbf{x}),
\]
and we let $P(\mathbf{x})$ be the block lower triangular matrix with identity blocks on the diagonal and lower left block $-H_{12}(\mathbf{x})^TH_{11}(\mathbf{x})^{-1}$. Then $P(\mathbf{x})H_c(\mathbf{x})P(\mathbf{x})^T$ is the block diagonal matrix with blocks $H_{11}(\mathbf{x})$ and $H^\sharp(\mathbf{x})$, and by \eqref{eq:blocks} we have $\|P(\mathbf{x})\|\leqslant 2$. By \eqref{eq:sandwich}, the $(k+1)$-st singular value of this block diagonal matrix is at most $4\sigma_{k+1}(\mathbf{x})$, which is smaller than $8E_{k+1}$ when $\mathbf{x}\in\mathfrak{D}(\mathbf{E})\cap\mathfrak{b}$. The singular values of a block diagonal matrix are those of its blocks, and by \eqref{eq:blocks} all $k$ singular values of $H_{11}(\mathbf{x})$ are at least $\frac34E_k>8E_{k+1}$. Consequently
\begin{equation}\label{eq:Hsharp}
\|H^\sharp(\mathbf{x})\|<8E_{k+1}\qquad(\mathbf{x}\in\mathfrak{D}(\mathbf{E})\cap\mathfrak{b}).
\end{equation}
Moreover, since $H_c$ is linear, the derivative of $\mathbf{x}\mapsto H_{12}(\mathbf{x})^TH_{11}(\mathbf{x})^{-1}H_{12}(\mathbf{x})$ in the direction of a vector $\mathbf{v}$ is, by \eqref{eq:blocks}, bounded in norm by
\[
\bigl( 2\Lambda\cdot\tfrac{4}{3E_k}\cdot\Lambda\zeta_1E_k+(\Lambda\zeta_1E_k)^2\bigl(\tfrac{4}{3E_k}\bigr)^2\Lambda\bigr)\|\mathbf{v}\|\leqslant 5\Lambda^2\zeta_1\|\mathbf{v}\|.
\]
Since $H_{22}(\mathbf{x})-H_{22}(\mathbf{x}')=L_Y(\mathbf{x}-\mathbf{x}')$, we conclude that
\begin{equation}\label{eq:Lip}
\|H^\sharp(\mathbf{x})-H^\sharp(\mathbf{x}')-L_Y(\mathbf{x}-\mathbf{x}')\|\leqslant 5\Lambda^2\zeta_1\|\mathbf{x}-\mathbf{x}'\|\qquad(\mathbf{x},\mathbf{x}'\in\mathfrak{b}).
\end{equation}
When $k=0$ the estimates \eqref{eq:Hsharp} and \eqref{eq:Lip} hold trivially.

Now let $\Pi$ be the subspace associated with $Y$ in \eqref{eq:Pi}. The orthogonal projection of $\mathfrak{b}$ onto $\Pi^\perp$, which has dimension $N-m_k$, can be covered by $O((E_k/E_{k+1})^{N-m_k})$ cubes of side $E_{k+1}$ in $\Pi^\perp$, and so $\mathfrak{b}$ is covered by the corresponding sets $\mathfrak{q}+\Pi$. Let $\mathbf{x}$ and $\mathbf{x}'$ be points of $\mathfrak{D}(\mathbf{E})\cap\mathfrak{b}$ lying in the same set $\mathfrak{q}+\Pi$, and put $\mathbf{v}=\mathbf{x}-\mathbf{x}'$. Then $\|\mathbf{v}-\mathbf{v}_\Pi\|\leqslant\sqrt NE_{k+1}$, and so \eqref{eq:Pi} gives
\[
\|L_Y(\mathbf{v})\|\geqslant\lambda\|\mathbf{v}\|-2\Lambda\sqrt NE_{k+1}.
\]
On the other hand, \eqref{eq:Hsharp} and \eqref{eq:Lip} give $\|L_Y(\mathbf{v})\|<16E_{k+1}+5\Lambda^2\zeta_1\|\mathbf{v}\|$. If $\zeta_1\leqslant\lambda/(10\Lambda^2)$, we deduce that $\|\mathbf{v}\|\leqslant 2\lambda^{-1}(16+2\Lambda\sqrt N)E_{k+1}$. Thus the intersection of $\mathfrak{D}(\mathbf{E})\cap\mathfrak{b}$ with each set $\mathfrak{q}+\Pi$ lies in a cube of side $O(E_{k+1})$, and by the covering property it is covered by $O(1)$ balls of radius $\zeta_1E_{k+1}$ centred at points of $\mathfrak{D}(\mathbf{E})$. This proves the claim.

Since $\mathfrak{D}$ is bounded and $E_0$ is fixed, the covering property shows that $\mathfrak{D}(\mathbf{E})$ is covered by $O(1)$ balls of radius $\zeta_1E_0$ centred at points of $\mathfrak{D}(\mathbf{E})$. On applying the claim successively for $k=0,1,\dots,N$, we find that $\mathfrak{D}(\mathbf{E})$ is covered by
\[
O\Bigl( \prod_{k=0}^N(E_k/E_{k+1})^{N-m_k}\Bigr)
\]
balls of radius $\zeta_1E_{N+1}=\zeta_1Q^{-1}$. The contribution of $\mathfrak{D}(\mathbf{E})$ to the integral in \eqref{eq:hessint} is therefore
\[
\ll Q^{-N}\prod_{k=0}^N\Bigl( \frac{E_k}{E_{k+1}}\Bigr)^{N-m_k}\prod_{i=1}^N(QE_i)^{-1/2}=E_0^N\prod_{k=0}^N\Bigl( \frac{E_{k+1}}{E_k}\Bigr)^{m_k+k/2},
\]
where we used the identities $Q^{-N}=E_0^N\prod_{k=0}^N(E_{k+1}/E_k)^N$ and $(QE_i)^{-1}=\prod_{k=i}^N(E_{k+1}/E_k)$. By \eqref{eq:mk} and \eqref{eq:Eratio}, each factor $(E_{k+1}/E_k)^{m_k+k/2}$ is at most $2^{N+1}(E_{k+1}/E_k)^{s/2}$. Hence the contribution of $\mathfrak{D}(\mathbf{E})$ is $O((E_{N+1}/E_0)^{s/2})=O(Q^{-s/2})$, and on summing over the sets $\mathfrak{D}(\mathbf{E})$ we obtain the lemma.
\end{proof}

\subsection{Repulsion of large exponential sums}

Let $\mathbf{G}$ be a system of $r$ cubic forms in $N$ variables with integral coefficients. We call a box $\mathfrak{B}\subseteq[-1,1]^N$ admissible if its faces are parallel to the coordinate hyperplanes, if it is half-open in the sense that it is a product of half-open intervals, and if its sides have length at most $1$. For an admissible box $\mathfrak{B}$, for $P\geqslant 1$ and for $\boldsymbol{\alpha}\in\mathbb{R}^r$ we put
\[
S_P(\boldsymbol{\alpha})=P^{-N}\sum_{\mathbf{x}\in\mathbb{Z}^N\cap P\mathfrak{B}}e(\boldsymbol{\alpha}\cdot\mathbf{G}(\mathbf{x})),
\]
where $e(t)=\exp(2\pi it)$. This is a normalised form of the exponential sum of the circle method. It is periodic with period $1$ in each coordinate of $\boldsymbol{\alpha}$, and $|S_P(\boldsymbol{\alpha})|\leqslant 2^N$.

\begin{lemma}\label{lem:repulse}
Let $\mathscr{K}$ be a compact set of unit vectors in $\mathbb{R}^r$, and let $s>0$ be such that $s_{\mathbb{R}}(\boldsymbol{\omega}\cdot\mathbf{G})\geqslant s$ for every $\boldsymbol{\omega}\in\mathscr{K}$. Let $0<\vartheta<s/8$. Then, uniformly for admissible boxes $\mathfrak{B}$, for $P\geqslant 1$, for $\boldsymbol{\alpha}\in\mathbb{R}^r$ and for non-zero vectors $\boldsymbol{\beta}\in\mathbb{R}^r$ with $\boldsymbol{\beta}/\|\boldsymbol{\beta}\|\in\mathscr{K}$, one has
\begin{equation}\label{eq:repulse}
\min\bigl\{ |S_P(\boldsymbol{\alpha})|,|S_P(\boldsymbol{\alpha}+\boldsymbol{\beta})|\bigr\} \ll\max\bigl\{ P^{-3}/\rho,\rho^{1/2}\bigr\}^\vartheta,
\end{equation}
where $\rho=\|\boldsymbol{\beta}\|$. The implied constant depends only on the system $\mathbf{G}$, the set $\mathscr{K}$ and the number $\vartheta$.
\end{lemma}

\begin{proof}
All implied constants in this proof depend at most on the system $\mathbf{G}$, the set $\mathscr{K}$ and the number $\vartheta$. In particular, they do not depend on the box $\mathfrak{B}$, on the number $P$ or on the vectors $\boldsymbol{\alpha}$ and $\boldsymbol{\beta}$, nor on the polynomials $\psi$ that occur below. Write $\boldsymbol{\beta}=\rho\boldsymbol{\omega}$ and $c=\boldsymbol{\omega}\cdot\mathbf{G}$, and let $\Lambda\geqslant 1$ be such that $\|H_{\boldsymbol{\omega}'\cdot\mathbf{G}}(\mathbf{x})\|\leqslant\Lambda\|\mathbf{x}\|$ for all unit vectors $\boldsymbol{\omega}'$ and all $\mathbf{x}$. Let $\zeta_2\in(0,1]$ be a small number, depending only on $N$ and $\Lambda$, and put
\[
L=\zeta_2\min\{P,\rho^{-1/2}\}\quad\text{and}\quad Q=\rho L^3.
\]
Then $Q\leqslant\zeta_2^2L$ and $Q=\zeta_2^3\min\{\rho P^3,\rho^{-1/2}\}$. Since $|S_P|$ is bounded, the inequality \eqref{eq:repulse} is trivial when $Q<1$, and so we may suppose that $Q\geqslant 1$, whence $L\geqslant 1$.

On writing $\mathbf{x}=\mathbf{y}+\mathbf{d}$ in the product of $S_P(\boldsymbol{\alpha})$ with the complex conjugate of $S_P(\boldsymbol{\alpha}+\boldsymbol{\beta})$, we obtain a sum over $O(P^N)$ vectors $\mathbf{d}$ of sums over the integral points $\mathbf{y}$ of boxes with sides at most $P$, in which the phase is $\boldsymbol{\alpha}\cdot(\mathbf{G}(\mathbf{y}+\mathbf{d})-\mathbf{G}(\mathbf{y}))-\rho c(\mathbf{y})$. The first term here is a polynomial in $\mathbf{y}$ of degree at most $2$. We divide each of these boxes into $O((P/L)^N)$ boxes with sides at most $L$, and obtain
\begin{equation}\label{eq:SST}
|S_P(\boldsymbol{\alpha})S_P(\boldsymbol{\alpha}+\boldsymbol{\beta})|\ll\sup|T|,\quad\text{where}\quad T=L^{-N}\sum_{\mathbf{y}\in\mathbb{Z}^N\cap\mathfrak{D}}e\bigl( -\rho c(\mathbf{y})+\psi(\mathbf{y})\bigr),
\end{equation}
and the supremum is taken over boxes $\mathfrak{D}$ with sides at most $L$ and real polynomials $\psi$ of degree at most $2$.

Put $\phi(\mathbf{y})=-\rho c(\mathbf{y})+\psi(\mathbf{y})$. On expanding the square, grouping the terms according to their difference $\mathbf{h}$ and applying the triangle inequality, we obtain
\[
|T|^2\leqslant L^{-N}\sum_{\substack{\mathbf{h}\in\mathbb{Z}^N\\ \|\mathbf{h}\|_\infty\leqslant L}}|T_{\mathbf{h}}|,\quad\text{where}\quad T_{\mathbf{h}}=L^{-N}\sum_{\mathbf{y}\in\mathbb{Z}^N\cap\mathfrak{D}_{\mathbf{h}}}e\bigl( \phi(\mathbf{y}+\mathbf{h})-\phi(\mathbf{y})\bigr)
\]
and $\mathfrak{D}_{\mathbf{h}}=\mathfrak{D}\cap(\mathfrak{D}-\mathbf{h})$. By \eqref{eq:taylor}, the function $\mathbf{y}\mapsto\phi(\mathbf{y}+\mathbf{h})-\phi(\mathbf{y})$ is a polynomial of degree at most $2$ whose quadratic part is $-\frac12\rho\,\mathbf{y}^TH_c(\mathbf{h})\mathbf{y}$, since $\psi$ contributes only terms of degree at most $1$. Repeating this step, we find that $|T_{\mathbf{h}}|^2$ is at most $L^{-2N}$ times the sum, over $\mathbf{u}\in\mathbb{Z}^N$ with $\|\mathbf{u}\|_\infty\leqslant L$, of the modulus of a sum of $e(\boldsymbol{\theta}\cdot\mathbf{y})$ over the integral points $\mathbf{y}$ of a box with sides at most $L$, where $\boldsymbol{\theta}=-\rho H_c(\mathbf{h})\mathbf{u}$. Here $\|\boldsymbol{\theta}\|\leqslant\Lambda\rho NL^2\leqslant\Lambda N\zeta_2^2\leqslant\frac12$, provided that $\zeta_2$ is small enough. For real $\theta$ with $|\theta|\leqslant\frac12$, a sum of $e(\theta y)$ over at most $L+1$ consecutive integers $y$ has modulus at most $\min\{L+1,1/(2|\theta|)\}\leqslant 4L(1+L|\theta|)^{-1}$. Hence
\[
|T_{\mathbf{h}}|^2\leqslant 4^NL^{-N}\sum_{\substack{\mathbf{u}\in\mathbb{Z}^N\\ \|\mathbf{u}\|_\infty\leqslant L}}\prod_{i=1}^N\bigl( 1+L|\theta_i|\bigr)^{-1}.
\]
Put $\Phi_{\mathbf{h}}=\rho L^2H_c(\mathbf{h})=QH_c(\mathbf{h}/L)$, so that $L|\theta_i|=|(\Phi_{\mathbf{h}}\mathbf{u}/L)_i|$ and $\|\Phi_{\mathbf{h}}\|\leqslant\Lambda\sqrt NQ$. For $\mathbf{v}$ in the cube $\mathbf{u}/L+[0,1/L)^N$ we have $|(\Phi_{\mathbf{h}}\mathbf{v})_i-(\Phi_{\mathbf{h}}\mathbf{u}/L)_i|\leqslant\Lambda NQ/L\leqslant 1$, provided that $\zeta_2$ is small enough, and these cubes lie in $[-2,2]^N$. Consequently
\begin{equation}\label{eq:Th}
|T_{\mathbf{h}}|^2\ll\int_{[-2,2]^N}\prod_{i=1}^N\bigl( 1+|(\Phi_{\mathbf{h}}\mathbf{v})_i|\bigr)^{-1}\mathrm{d}\mathbf{v}.
\end{equation}

We claim that, for every real square matrix $\Phi$ of size $N$ with $\|\Phi\|\leqslant Q_0$, where $Q_0\geqslant 3$, one has
\begin{equation}\label{eq:minorint}
\int_{[-2,2]^N}\prod_{i=1}^N\bigl( 1+|(\Phi\mathbf{v})_i|\bigr)^{-1}\mathrm{d}\mathbf{v}\ll(\log Q_0)^N\prod_{i=1}^N\bigl( 1+\sigma_i(\Phi)\bigr)^{-1}.
\end{equation}
Let $k$ be the number of indices $i$ with $\sigma_i(\Phi)>1$. When $k=0$ the left hand side is at most $4^N$, while the product on the right is at least $2^{-N}$. Suppose that $k\geqslant 1$. The $k$-th exterior power of $\Phi$ has operator norm $\sigma_1(\Phi)\cdots\sigma_k(\Phi)$, and its matrix entries, with respect to the standard basis, are the minors of order $k$ of $\Phi$. Since the operator norm of a matrix is at most its Frobenius norm, there are sets $I$ and $J$ of $k$ indices with
\[
|\det\Phi_{I,J}|\geqslant\binom Nk^{-1}\sigma_1(\Phi)\cdots\sigma_k(\Phi),
\]
where $\Phi_{I,J}$ is the submatrix of $\Phi$ with rows indexed by $I$ and columns indexed by $J$. We bound the factors of the integrand with $i\notin I$ by $1$. For fixed values of the coordinates $v_j$ with $j\notin J$, the map sending $(v_j)_{j\in J}$ to $\mathbf{z}=((\Phi\mathbf{v})_i)_{i\in I}$ is affine with linear part $\Phi_{I,J}$, and it maps $[-2,2]^k$ into $[-2NQ_0,2NQ_0]^k$. On changing variables, we obtain
\begin{align*}
\int_{[-2,2]^k}\prod_{i\in I}\bigl( 1+|(\Phi\mathbf{v})_i|\bigr)^{-1}\prod_{j\in J}\mathrm{d}v_j&\leqslant|\det\Phi_{I,J}|^{-1}\int_{[-2NQ_0,2NQ_0]^k}\prod_{i=1}^k(1+|z_i|)^{-1}\,\mathrm{d}\mathbf{z}\\
&\ll(\log Q_0)^k|\det\Phi_{I,J}|^{-1}.
\end{align*}
On integrating over the remaining coordinates, we find that the left hand side of \eqref{eq:minorint} is
\[
\ll(\log Q_0)^k\prod_{i=1}^k\sigma_i(\Phi)^{-1}\leqslant 2^N(\log Q_0)^N\prod_{i=1}^N\bigl( 1+\sigma_i(\Phi)\bigr)^{-1},
\]
because $\sigma_i(\Phi)^{-1}\leqslant 2(1+\sigma_i(\Phi))^{-1}$ when $i\leqslant k$, and $(1+\sigma_i(\Phi))^{-1}\geqslant\frac12$ when $i>k$. This proves \eqref{eq:minorint}.

On applying \eqref{eq:minorint} with $Q_0=\max\{3,\Lambda\sqrt NQ\}$ in \eqref{eq:Th}, and taking square roots, we obtain
\[
|T_{\mathbf{h}}|\ll(\log 2Q)^{N/2}\prod_{i=1}^N\bigl( 1+Q\sigma_i(H_c(\mathbf{h}/L))\bigr)^{-1/2}.
\]
For $\mathbf{w}$ in the cube $\mathbf{h}/L+[0,1/L)^N$ we have $\|QH_c(\mathbf{w})-QH_c(\mathbf{h}/L)\|\leqslant\Lambda\sqrt NQ/L\leqslant 1$, and so \eqref{eq:weylpert} gives
\[
1+Q\sigma_i(H_c(\mathbf{h}/L))\geqslant\tfrac12\bigl( 1+Q\sigma_i(H_c(\mathbf{w}))\bigr).
\]
These cubes lie in $[-2,2]^N$, and so
\[
|T|^2\ll(\log 2Q)^{N/2}\int_{[-2,2]^N}\prod_{i=1}^N\bigl( 1+Q\sigma_i(H_c(\mathbf{w}))\bigr)^{-1/2}\mathrm{d}\mathbf{w}\ll Q^{-s/2}(\log 2Q)^{3N/2},
\]
by Lemma~\ref{lem:hessint} applied to the compact set of forms $\boldsymbol{\omega}'\cdot\mathbf{G}$ with $\boldsymbol{\omega}'\in\mathscr{K}$. In view of \eqref{eq:SST}, the smaller of $|S_P(\boldsymbol{\alpha})|$ and $|S_P(\boldsymbol{\alpha}+\boldsymbol{\beta})|$ is $O(Q^{-s/8}(\log 2Q)^{3N/8})$, which is $O(Q^{-\vartheta})$. Since $Q^{-1}=\zeta_2^{-3}\max\{P^{-3}/\rho,\rho^{1/2}\}$, this is \eqref{eq:repulse}.
\end{proof}

\subsection{The level sets of the exponential sum}

From now on $\mathbf{G}$ denotes a semistable system of $r$ cubic forms in $N$ variables with integral coefficients, and we put $\eta=N/(3r)$ and suppose that $\eta>8r+4$. By Lemma~\ref{lem:except}, and since $s_{\mathbb{R}}\geqslant s_{\mathbb{C}}$ for real forms, there are only finitely many lines $\ell$ through the origin in $\mathbb{R}^r$ such that $s_{\mathbb{R}}(\boldsymbol{\omega}\cdot\mathbf{G})<3\eta$ for a unit vector $\boldsymbol{\omega}\in\ell$. We choose a hyperplane $\mathcal{H}$ in $\mathbb{R}^r$ containing none of these lines, so that $\mathcal{H}=\{\mathbf{0}\}$ when $r=1$, and we write $\pi$ for the orthogonal projection onto the line orthogonal to $\mathcal{H}$. By compactness, there is a number $\epsilon_0\in(0,1)$ such that every unit vector $\boldsymbol{\omega}$ with $\|\pi\boldsymbol{\omega}\|\leqslant\epsilon_0$ satisfies $s_{\mathbb{R}}(\boldsymbol{\omega}\cdot\mathbf{G})\geqslant 3\eta$. We call the vectors $\boldsymbol{\beta}\ne\mathbf{0}$ with $\|\pi\boldsymbol{\beta}\|\leqslant\epsilon_0\|\boldsymbol{\beta}\|$ good. When $r=1$ there are no good vectors.

By Lemma~\ref{lem:except}, every unit vector $\boldsymbol{\omega}$ satisfies $s_{\mathbb{R}}(\boldsymbol{\omega}\cdot\mathbf{G})\geqslant 2\eta$. Since $\eta>8r+4$, we may choose numbers $\vartheta_0<\eta/4$ and $\vartheta_1<3\eta/8$ so close to these bounds that $\vartheta_1>\vartheta_0>2r$ and
\begin{equation}\label{eq:kappa}
\kappa:=\frac{3}{\vartheta_0}+\frac{3(r-1)}{\vartheta_1}<1 ,
\end{equation}
because the left hand side tends to $(8r+4)/\eta$ as $\vartheta_0\to\eta/4$ and $\vartheta_1\to 3\eta/8$. By Lemma~\ref{lem:repulse}, applied with the set of all unit vectors and with the set of good unit vectors, the inequality \eqref{eq:repulse} holds with $\vartheta=\vartheta_0$ for all non-zero $\boldsymbol{\beta}$, and with $\vartheta=\vartheta_1$ for all good $\boldsymbol{\beta}$, with implied constants independent of $\mathfrak{B}$ and $P$.

\begin{lemma}\label{lem:levels}
Let $\mathfrak{B}$ be an admissible box, and let $\Theta\geqslant 2^N$ exceed the implied constants just mentioned. For $0<t\leqslant 1$ let $\mathcal{L}_t$ be the set of points $\boldsymbol{\alpha}\in[0,1)^r$ with $|S_P(\boldsymbol{\alpha})|\geqslant\Theta t$. Then, uniformly in the box $\mathfrak{B}$ and in the numbers $P$ and $t$, one has $\mathrm{vol}(\mathcal{L}_t)\ll P^{-3r}t^{-\kappa}$.
\end{lemma}

\begin{proof}
For $i\in\{0,1\}$ put $d_i=P^{-3}t^{-1/\vartheta_i}$ and $D_i=t^{2/\vartheta_i}$, so that $D_0\leqslant D_1\leqslant 1$ and $d_1\leqslant d_0$. Let $\boldsymbol{\alpha},\boldsymbol{\alpha}'\in\mathcal{L}_t$, and put $\boldsymbol{\beta}=\boldsymbol{\alpha}'-\boldsymbol{\alpha}$ and $\rho=\|\boldsymbol{\beta}\|$. By \eqref{eq:repulse} with $\vartheta=\vartheta_0$, either $\rho\leqslant d_0$ or $\rho\geqslant D_0$. When $\boldsymbol{\beta}$ is good, \eqref{eq:repulse} with $\vartheta=\vartheta_1$ shows that either $\rho\leqslant d_1$ or $\rho\geqslant D_1$.

Suppose first that $r\geqslant 2$. The boxes that we use are long in the directions parallel to $\mathcal{H}$, in which the larger exponent $\vartheta_1$ is available, and short in the direction orthogonal to $\mathcal{H}$. Let $\zeta_3\in(0,\epsilon_0)$ be so small that the boxes described next have diameter smaller than $D_1$. We divide $\mathbb{R}^r$ into boxes with sides of length $\zeta_3D_1$ in the directions parallel to $\mathcal{H}$ and of length $\zeta_3D_0$ in the direction orthogonal to $\mathcal{H}$. Let $\boldsymbol{\alpha}$ and $\boldsymbol{\alpha}'$ be points of $\mathcal{L}_t$ in the same box. If $\rho>d_0$, then $\rho\geqslant D_0$, and since $\|\pi\boldsymbol{\beta}\|\leqslant\zeta_3D_0<\epsilon_0\rho$, the vector $\boldsymbol{\beta}$ is good. Since $\rho<D_1$, we then have $\rho\leqslant d_1\leqslant d_0$, which is a contradiction. Thus the intersection of $\mathcal{L}_t$ with a box has diameter at most $d_0$. If moreover $\boldsymbol{\beta}$ is parallel to $\mathcal{H}$, then $\boldsymbol{\beta}$ is good, and so $\rho\leqslant d_1$. By Fubini's theorem, the intersection of $\mathcal{L}_t$ with each box therefore has volume $O(d_0d_1^{r-1})$. Since $D_0\leqslant D_1\leqslant 1$, the boxes that meet $[0,1)^r$ are contained in $[-1,2)^r$, and there are $O(1/(D_0D_1^{r-1}))$ of them. We conclude that
\[
\mathrm{vol}(\mathcal{L}_t)\ll\frac{d_0d_1^{r-1}}{D_0D_1^{r-1}}=P^{-3r}t^{-\kappa}.
\]
When $r=1$ the same argument applies with intervals of length $\zeta_3D_0$, and gives
\[
\mathrm{vol}(\mathcal{L}_t)\ll d_0/D_0=P^{-3}t^{-\kappa}.
\]
\end{proof}

\subsection{The proof of Theorem~\ref{thm:main}}\label{sec:global}

Let $\mathbf{G}$ be as in the statement of Theorem~\ref{thm:main}. On multiplying the forms of $\mathbf{G}$ by a suitable natural number, we may suppose that they have integral coefficients. By Lemma~\ref{lem:ss}(i), this does not affect the hypotheses. Since invariants have integer coefficients, the system $\mathbf{G}$ is semistable also over $\mathbb{R}$ and over $\mathbb{C}$. Put $\eta=N/(3r)$, so that $\eta>8r+4$. By Lemma~\ref{lem:ss}(iii), the forms of $\mathbf{G}$ are linearly independent, and $\mathrm{cod}(\boldsymbol{\lambda}\cdot\mathbf{G})\geqslant\eta$ for every non-zero $\boldsymbol{\lambda}\in\overline{\mathbb{Q}}^r$. Hence Lemma~\ref{lem:incidence}, applied with $T=\eta$, gives $\dim\Sigma(\mathbf{G})\leqslant N+r-1-\eta<N-r$.

We first find a non-singular real zero. Put $u=N-\dim\Sigma(\mathbf{G})$, so that $u>r$, and let $A$ be the matrix supplied by Lemma~\ref{lem:section}. The forms $G_j(\mathbf{t}A)$ in the variables $\mathbf{t}=(t_1,\dots,t_u)$ define an odd continuous map from the unit sphere in $\mathbb{R}^u$ to $\mathbb{R}^r$. Since $u>r$, this map has a zero, by the Borsuk--Ulam theorem. Thus there is a non-zero vector $\mathbf{t}\in\mathbb{R}^u$ with $\mathbf{G}(\mathbf{t}A)=\mathbf{0}$, and by Lemma~\ref{lem:section} the vector $\boldsymbol{\xi}=\mathbf{t}A$ is a non-singular real zero of $\mathbf{G}$. On replacing $\boldsymbol{\xi}$ by a scalar multiple, we may suppose that it lies in $(-\frac12,\frac12)^N$. Let $\mathfrak{B}$ be an admissible box containing $\boldsymbol{\xi}$ in its interior.

Let $\mathcal{N}(P)$ be the number of vectors $\mathbf{x}\in\mathbb{Z}^N\cap P\mathfrak{B}$ with $\mathbf{G}(\mathbf{x})=\mathbf{0}$, so that
\[
\mathcal{N}(P)=P^N\int_{[0,1)^r}S_P(\boldsymbol{\alpha})\,\mathrm{d}\boldsymbol{\alpha}.
\]
We put $\Delta=1/(4r+6)$. Let $q$ be a natural number with $q\leqslant P^\Delta$, and let $\mathbf{a}\in\mathbb{Z}^r$ be a vector with $0\leqslant a_i<q$ for each $i$ and with $\gcd(q,a_1,\dots,a_r)=1$. We write $\mathfrak{M}(q,\mathbf{a})$ for the set of points $\boldsymbol{\alpha}\in[0,1)^r$ with $\|\boldsymbol{\alpha}-\mathbf{a}/q\|_\infty<P^{-3+\Delta}$, taken modulo $1$. For large $P$ these sets are disjoint. Let $\mathfrak{M}$ be their union, and put $\mathfrak{m}=[0,1)^r\setminus\mathfrak{M}$. Our sets $\mathfrak{M}$ and $\mathfrak{m}$ coincide, modulo $1$, with the major and minor arcs $\mathfrak{M}_{P,3,\Delta}$ and $\mathfrak{m}_{P,3,\Delta}$ of Rydin Myerson \cite[(2.17)]{RM2018}, and our box $\mathfrak{B}$ is admissible in his sense \cite[\S1.3]{RM2018}. We apply the form of Weyl's inequality due to the first author \cite{Die2015} and Schindler \cite{Sch2015}, as stated in \cite[Lemma~2.3]{RM2018}, with forms of degree $3$, with $r$ forms and $N$ variables, and with the number $\Delta/(16r)$ in place of the positive number $\varepsilon$ there. That lemma gives
\[
\sup_{\boldsymbol{\alpha}\in\mathfrak{m}}|S_P(\boldsymbol{\alpha})|\ll P^{-\Delta\delta_1+\Delta/(16r)},
\]
where $\delta_1=(N-\sigma_{\mathbb{Z}})/(8r)$ and $\sigma_{\mathbb{Z}}$ is the quantity defined in \cite[(1.10)]{RM2018}. Since the forms of $\mathbf{G}$ are linearly independent, one has $\sigma_{\mathbb{Z}}\leqslant N-1$, and hence $\delta_1\geqslant 1/(8r)$, as noted in \cite[Lemma~2.3]{RM2018}. Consequently, on putting $\varpi=\Delta/(16r)$, we obtain
\[
|S_P(\boldsymbol{\alpha})|\ll P^{-\varpi}\qquad(\boldsymbol{\alpha}\in\mathfrak{m}).
\]
Hence, by Lemma~\ref{lem:levels} and \eqref{eq:kappa},
\begin{equation}\label{eq:minor}
\int_{\mathfrak{m}}|S_P(\boldsymbol{\alpha})|\,\mathrm{d}\boldsymbol{\alpha}\ll\int_0^{P^{-\varpi}}\mathrm{vol}(\mathcal{L}_t)\,\mathrm{d}t\ll P^{-3r-\varpi(1-\kappa)}.
\end{equation}

We turn to the major arcs, and for natural numbers $q$ and $\mathbf{a}\in\mathbb{Z}^r$ we put
\[
A_q(\mathbf{a})=q^{-N}\sum_{\mathbf{x}\bmod q}e(\mathbf{a}\cdot\mathbf{G}(\mathbf{x})/q)\quad\text{and}\quad I(\boldsymbol{\gamma})=\int_{\mathfrak{B}}e(\boldsymbol{\gamma}\cdot\mathbf{G}(\mathbf{v}))\,\mathrm{d}\mathbf{v}.
\]
Let $\mathbf{a}/q$ and $\mathbf{a}'/q'$ be distinct reduced fractions in $[0,1)^r$, and apply \eqref{eq:repulse}, with $\vartheta=\vartheta_0$ and with the admissible box $[0,1)^N$, at the points $\mathbf{a}/q$ and $\mathbf{a}'/q'$. When $P$ is a multiple of $qq'$ the normalised sums are exactly $A_q(\mathbf{a})$ and $A_{q'}(\mathbf{a}')$, and on letting $P$ tend to infinity through such multiples we find that the fractions with $|A_q(\mathbf{a})|\geqslant t$ are separated from one another by $\gg t^{2/\vartheta_0}$. There are therefore $O(t^{-2r/\vartheta_0})$ of them, and since $\vartheta_0>2r$ the singular series
\[
\mathfrak{S}=\sum_{q=1}^\infty\,\sideset{}{^*}\sum_{\mathbf{a}\bmod q}A_q(\mathbf{a})
\]
converges absolutely, where the star indicates that $\gcd(q,a_1,\dots,a_r)=1$. By the Chinese remainder theorem and orthogonality, the series $\mathfrak{S}$ is the product over primes $p$ of the local densities
\[
\sigma_p=\lim_{j\to\infty}p^{-j(N-r)}\#\{\mathbf{x}\bmod p^j:\mathbf{G}(\mathbf{x})\equiv\mathbf{0}\bmod p^j\} ,
\]
and absolute convergence gives $\sum_p|\sigma_p-1|<\infty$. A non-singular zero of $\mathbf{G}$ over $\mathbb{Q}_p$ yields, by Hensel's lemma, at least $c_pp^{j(N-r)}$ solutions modulo $p^j$ for every $j$, with $c_p>0$, so that $\sigma_p>0$. By hypothesis this holds for every prime $p$, and hence $\mathfrak{S}>0$.

On taking $\boldsymbol{\alpha}=\mathbf{0}$ and $\boldsymbol{\beta}=P^{-3}\boldsymbol{\gamma}$ in \eqref{eq:repulse} with $\vartheta=\vartheta_0$, and letting $P$ tend to infinity, we find that $\min\{I(\mathbf{0}),|I(\boldsymbol{\gamma})|\}\ll\|\boldsymbol{\gamma}\|^{-\vartheta_0}$. Since $|I(\boldsymbol{\gamma})|\leqslant I(\mathbf{0})$, this gives $I(\boldsymbol{\gamma})\ll(1+\|\boldsymbol{\gamma}\|)^{-\vartheta_0}$, and since $\vartheta_0>r$ the singular integral $\mathfrak{I}$, the integral of $I(\boldsymbol{\gamma})$ over $\mathbb{R}^r$, converges absolutely. By Fourier inversion, the number $\mathfrak{I}$ is the value at $\mathbf{0}$ of the continuous density of the image under $\mathbf{G}$ of Lebesgue measure on $\mathfrak{B}$. Near the interior point $\boldsymbol{\xi}$ the map $\mathbf{G}$ is a submersion, and so this density is bounded below by a positive number near $\mathbf{0}$. Hence $\mathfrak{I}>0$.

On $\mathfrak{M}(q,\mathbf{a})$, with $\boldsymbol{\alpha}=\mathbf{a}/q+\boldsymbol{\theta}$, summation over residue classes modulo $q$ and comparison of sums with integrals give
\[
S_P(\boldsymbol{\alpha})=A_q(\mathbf{a})I(P^3\boldsymbol{\theta})+O(P^{-1+2\Delta}),
\]
as in \cite[Lemma~2.4]{RM2018}. The measure of $\mathfrak{M}$ is $O(P^{-3r+(2r+1)\Delta})$, and so, since $(2r+3)\Delta=\frac12$, the error terms contribute $O(P^{-3r-1/2})$ to the integral of $S_P$ over $\mathfrak{M}$. Thus
\[
P^{3r}\int_{\mathfrak{M}}S_P(\boldsymbol{\alpha})\,\mathrm{d}\boldsymbol{\alpha}=\sum_{q\leqslant P^\Delta}\,\sideset{}{^*}\sum_{\mathbf{a}\bmod q}A_q(\mathbf{a})\int_{\|\boldsymbol{\gamma}\|_\infty<P^\Delta}I(\boldsymbol{\gamma})\,\mathrm{d}\boldsymbol{\gamma}+O(P^{-1/2}),
\]
which tends to $\mathfrak{S}\mathfrak{I}$, by absolute convergence. In view of \eqref{eq:minor}, we conclude that
\[
\mathcal{N}(P)=(\mathfrak{S}\mathfrak{I}+o(1))P^{N-3r}.
\]
Since $\mathfrak{S}\mathfrak{I}>0$ and $N>3r$, the number $\mathcal{N}(P)$ tends to infinity with $P$, and so $\mathbf{G}$ has a non-trivial rational zero. This completes the proof of Theorem~\ref{thm:main}.

The non-singularity of the local zeros is used in this proof only to ensure that the singular series is positive. In a related setting, Brandes \cite[Theorem~1.1]{Bra2015} has shown that the singular series is positive whenever the codimension of the singular locus is at least the number of variables that ensures a non-trivial $p$-adic zero for every system of the same shape and every prime $p$.

\begin{proof}[Proof of Theorem~\ref{thm:cubicR3}]
Suppose that $n>30r^2$. When $r=1$ the conclusion follows from the theorem of Heath-Brown \cite{HB2007}, and so we may suppose that $r\geqslant 2$. By Corollary~\ref{cor:regularise} with $K=\mathbb{Q}$, it suffices to show that every semistable system $\mathbf{G}$ of $R$ cubic forms in $N$ variables with rational coefficients, where $1\leqslant R\leqslant r$ and $N\geqslant nR/r$, has a non-trivial rational zero. For such a system we have $N>30rR\geqslant 30R^2$, and since $30r-24R\geqslant 6r\geqslant 12$ we have also
\[
N>30rR\geqslant 24R^2+12R.
\]
Since invariants have integer coefficients, the system $\mathbf{G}$ is semistable also when it is regarded as a system over $\mathbb{Q}_p$, and Theorem~\ref{thm:local} provides a non-singular zero over $\mathbb{Q}_p$ for every prime $p$. Theorem~\ref{thm:main} therefore provides a non-trivial rational zero of $\mathbf{G}$.
\end{proof}

\section{Remarks and open problems}\label{sec:remarks}

\subsection{Artin's conjecture and linear bounds} The example of Li \cite{Li2026} shows that the inequality $V_p(r)\leqslant 9r$ fails when $p=2$ and $r\geqslant 3$, and we do not know what to expect in its place. In particular, we do not know whether $V(r)$ is bounded by a linear function of $r$. The quadratic growth of the bounds in Theorems~\ref{thm:cubicR3} and \ref{thm:local} has two sources. Lemma~\ref{lem:reduction} guarantees only that the non-zero forms in the pencil of the reduction modulo $p$ of a minimal model have $h$-invariant at least $N/(3r)$ over $\mathbb{F}_p$, while our local arguments require this lower bound to exceed a multiple of $r$. Likewise, Lemma~\ref{lem:except} controls the subspaces occurring there only in terms of $N/(3r)$, while the circle method requires a saving exceeding a multiple of $r$. We do not know whether there is an absolute constant $C$ such that every semistable system of $r$ cubic forms in $N\geqslant Cr$ variables with rational coefficients, possessing a non-singular zero over $\mathbb{Q}_p$ for every prime $p$, has a non-trivial rational zero. For $r=1$ this is so, by the theorem of Bonolis, Browning, Glas and Wang \cite{BBGW2026}. By Corollary~\ref{cor:regularise}, an affirmative answer in general would reduce the problem of obtaining a bound linear in $r$ in Theorem~\ref{thm:cubicR3} to the corresponding local problem for semistable systems.

\subsection{The example of Li}\label{sec:Li} The following example is due to Li \cite{Li2026}, and we claim no credit for it. We include a short verification only for the sake of completeness. For a triple $\mathbf{t}=(t_1,t_2,t_3)$ we put
\[
\Psi(\mathbf{t})=t_1^3+t_2^3+t_3^3+t_1^2t_2+t_1^2t_3+t_2^2t_3+t_1t_2t_3
\]
and
\[
\Xi(\mathbf{t})=t_1^2+t_2^2+t_3^2+t_1t_2+t_1t_3+t_2t_3.
\]
One checks that the integer $\Psi(\mathbf{t})$ is odd whenever $\mathbf{t}\in\mathbb{Z}^3$ is not congruent to $\mathbf{0}$ modulo $2$, and that the integer $\Xi(\mathbf{t})$ is then odd unless all three coordinates of $\mathbf{t}$ are odd. The system of Li involves a variable $u$ and nine triples $\mathbf{w},\mathbf{a},\mathbf{b},\mathbf{z},\mathbf{y}_1,\mathbf{y}_2,\mathbf{v}_1,\mathbf{v}_2,\mathbf{v}_3$ of variables. In terms of the forms
\begin{align*}
G_1&=\Psi(\mathbf{a})+uw_1w_2,\\
G_2&=\Psi(\mathbf{b})+w_3(\mathbf{a}\cdot\mathbf{b}+u^2),\\
H&=\Psi(\mathbf{a})+a_1a_2b_1+a_2a_3b_2+a_3a_1b_3+w_3\Xi(\mathbf{a})+\Psi(\mathbf{w})\\
&\quad+u(u^2+w_1^2+w_2^2+w_3^2+w_1w_3+w_2w_3),\\
G_3&=\Psi(\mathbf{z})+\sum_{i=1}^3a_ib_i(u+a_i+b_i)+2H,
\end{align*}
it consists of the forms
\[
C_j=G_j+2\Psi(\mathbf{y}_j)+4\Psi(\mathbf{v}_j)\quad(j=1,2)\quad\text{and}\quad C_3=G_3+4\Psi(\mathbf{v}_3)
\]
in $28$ variables. By homogeneity, it suffices to show that every common zero of $C_1,C_2,C_3$ in $\mathbb{Z}_2^{28}$ has all of its coordinates even. Consider such a zero, and write $\chi(\mathbf{t})$ for $0$ or $1$ according as the triple $\mathbf{t}$ is or is not congruent to $\mathbf{0}$ modulo $2$. Since $\Psi(\mathbf{t})\equiv\chi(\mathbf{t})$ and $a_ib_i(u+a_i+b_i)\equiv ua_ib_i$ modulo $2$, the reductions of $C_1,C_2,C_3$ give
\[
\chi(\mathbf{a})\equiv uw_1w_2,\quad \chi(\mathbf{b})\equiv w_3(\mathbf{a}\cdot\mathbf{b}+u),\quad \chi(\mathbf{z})\equiv u(\mathbf{a}\cdot\mathbf{b}).
\]
If $u$ is even, then the triples $\mathbf{a},\mathbf{b},\mathbf{z}$ are even, so that $H\equiv \Psi(\mathbf{w})\pmod 2$, and $C_3$ is congruent to $2\Psi(\mathbf{w})$ modulo $4$. Hence the triple $\mathbf{w}$ is also even.

Suppose next that $u$ is odd. If $\mathbf{a}\cdot\mathbf{b}$ were odd, then the second congruence would show that $\mathbf{b}$ is even, which is absurd. Hence $\mathbf{a}\cdot\mathbf{b}$ is even, the triple $\mathbf{z}$ is even, and the number $m$ of indices $i$ for which $a_i$ and $b_i$ are both odd is $0$ or $2$. A term $a_ib_i(u+a_i+b_i)$ is congruent to $-u$ modulo $4$ when $a_i$ and $b_i$ are odd, and to $0$ otherwise. Since $-mu\equiv m\pmod 4$, the form $C_3$ is therefore congruent to $2H+m$ modulo $4$. We claim that $H\equiv 1+m/2$ modulo $2$, so that $C_3$ is congruent to $2$ modulo $4$, which is a contradiction. When $w_3$ is even, the triple $\mathbf{b}$ is even, so that $m=0$, and $H$ is congruent modulo $2$ to $w_1w_2+\chi(\mathbf{w})+1+w_1+w_2$, which is odd. When $w_3$ is odd and $w_1w_2$ is even, the triple $\mathbf{a}$ is even, so that $m=0$ and $H\equiv\chi(\mathbf{w})\equiv 1\pmod 2$. Finally, when $w_1,w_2,w_3$ are all odd, the triples $\mathbf{a}$ and $\mathbf{b}$ are not congruent to $\mathbf{0}$ modulo $2$, and one has
\[
H\equiv a_1a_2b_1+a_2a_3b_2+a_3a_1b_3+\Xi(\mathbf{a})\pmod 2.
\]
If exactly one coordinate of $\mathbf{a}$ is odd, then $m=0$ and $H\equiv 1\pmod 2$. If all three are odd, then $m=2$ and $H\equiv b_1+b_2+b_3\equiv 0\pmod 2$. If exactly two are odd, say $a_1$ and $a_2$, then $b_1\equiv b_2\pmod 2$ and $H\equiv 1+b_1\equiv 1+m/2\pmod 2$, and the other two cases are similar. This proves the claim.

Hence $u$ is even, and so the variable $u$ and the triples $\mathbf{w},\mathbf{a},\mathbf{b},\mathbf{z}$ are all even. The forms $C_1,C_2,C_3$ are then congruent modulo $8$ to $2\Psi(\mathbf{y}_1)+4\Psi(\mathbf{v}_1)$, to $2\Psi(\mathbf{y}_2)+4\Psi(\mathbf{v}_2)$ and to $4\Psi(\mathbf{v}_3)$, and it follows in turn that the triples $\mathbf{y}_1,\mathbf{y}_2$ and $\mathbf{v}_1,\mathbf{v}_2,\mathbf{v}_3$ are even.

On taking direct sums of copies of this system and of cubic forms in $9$ variables having no non-trivial zero over $\mathbb{Q}_2$, one obtains the lower bound $V_2(r)\geqslant 9r+\lfloor r/3\rfloor$ for every $r\geqslant 3$.

\subsection{Other $p$-adic fields} We expect Theorem~\ref{thm:local} to extend to finite extensions of $\mathbb{Q}_p$. When the residue field has odd characteristic, the arguments of \S\S4.1--4.3 should apply with suitable modifications, with a uniformiser in place of $p$ in the reduction step. In a ramified extension $K$ of $\mathbb{Q}_2$ with residue field $\mathbb{F}_2$ and uniformiser $\pi$, one has $2\in\pi^2\mathcal{O}_K$, so that sums of Teichm\"uller representatives are congruent modulo $\pi^2$ to their residues. The second digit of a cubic form evaluated at Teichm\"uller representatives is then given by a polynomial of degree at most $3$, and the exponent $8r$ in Lemma~\ref{lem:mod4} should improve to $6r$, although the gain $2^{3M}$ would become $2^M$, so that the argument of Proposition~\ref{prop:two} would not by itself improve the constant $30$. We have not written out the details, and we have not examined residue fields of characteristic $2$ with more than two elements.

\subsection*{Statement on the use of artificial intelligence}
The authors used Claude (Anthropic) and ChatGPT (OpenAI) to prepare this paper. Old working notes and ideas of both authors were the starting point for the discussions with these systems. The strategy of the proofs was developed from them with their assistance, and Claude drafted the text and tested the identities and inequalities that occur in the proofs numerically for small parameters. The authors have checked the arguments of the proofs.

\bibliographystyle{amsbracket}

\end{document}